\pdfoutput=1
\PassOptionsToPackage{table,dvipsnames}{xcolor}
\documentclass[preprint,3p,times]{elsarticle}
\biboptions{sort&compress}

\usepackage[english]{babel}

\usepackage{amsmath,amssymb,amsfonts}
\usepackage{amsthm}
\usepackage{graphicx}
\usepackage[colorlinks=true, allcolors=blue]{hyperref}
\usepackage[dvipsnames]{xcolor}
\usepackage{tikz}
\usepackage{subcaption}
\usepackage{placeins}
\usepackage{booktabs}

\usepackage{algorithm}
\usepackage{algpseudocode}

\usepackage{mathsemantics}  

\theoremstyle{plain}

\theoremstyle{definition}

\theoremstyle{remark}

\newif\ifeqpersection
\eqpersectiontrue
\ifeqpersection
  \numberwithin{equation}{section}
\fi

\newcommand{\gradG}{\nabla_\Gamma}
\newcommand{\laplaceG}{\Delta_\Gamma}

\journal{Computer Methods in Applied Mechanics and Engineering}

\begin{document}

\begin{frontmatter}

\title{An adaptive cut finite element method for two-phase flow with surface tension and bending forces}

\author[1]{Nanna Berre\corref{cor}}
\ead{nanna.berre@ntnu.no}
\address[1]{Department of Mathematical Sciences, Norwegian University of Science and Technology, Trondheim, Norway}

\author[2]{Eric Neiva}
\ead{eric.neiva@upc.edu}
\address[2]{Departament de Mec\`anica de Fluids (MF), Escola d'Enginyeria Barcelona Est, Universitat Polit\`ecnica de Catalunya $\cdot$ BarcelonaTech (UPC), 08019 Barcelona, Spain}

\author[1]{Andr{\'e} Massing}
\ead{andre.massing@ntnu.no}

\cortext[cor]{Corresponding author}

\begin{abstract}
Cut finite element methods (CutFEM) for two-phase flow have mainly been developed
for interfaces with surface tension. We present an adaptive CutFEM for two-phase
Navier--Stokes flow that also covers bending forces, as in the Canham--Helfrich
model for vesicles.
The interface is described
by a level set function and can cut the background mesh arbitrarily, with ghost
penalties ensuring stability. To treat surface tension
and bending in a unified way, we discretize an evolution equation for the scalar
mean curvature directly on the cut background mesh. The bending force
follows from one further second-order equation, so that continuous finite
element spaces suffice and no surface mesh is needed. A Lagrange multiplier on
the interface enforces the local inextensibility of vesicle membranes.
All these unknowns are computed together with velocity and pressure from a single linear
system per time step. The octree meshes are refined
and coarsened dynamically, so that the finest elements follow the
moving interface. For a rising bubble benchmark, the errors on adaptive meshes are
comparable to those on uniform meshes with 4 to 15 times more unknowns.
We then simulate the dynamics of inextensible vesicles. In shear flow, the method
captures both tank-treading and tumbling, and the inextensibility constraint keeps
the membrane length almost unchanged. When passing through a
constricted channel, the vesicles deform strongly, in qualitative agreement with
results from the literature. In 3D, an initially biconcave
vesicle folds into a parachute as it is squeezed into a narrow duct.
\end{abstract}


\end{frontmatter}

\section{Introduction}
\label{sec:intro}

Many important flows in engineering, environmental science, and
biology can be modeled as complex fluid systems consisting of two or
more immiscible fluid phases that are separated by a deformable interface.
Important classical examples include emulsions, rising bubbles and droplets,
where the interface dynamics are governed by surface tension~\cite{GrossReusken2011,ClausKerfriden2019}.
In flows relevant for cell biology, on the other hand, the fluid-fluid
interface typically consists of a lipid membrane that resists
bending, where the resulting bending forces can then be derived from
a Canham--Helfrich energy~\cite{Canham1970,Helfrich1973}.
The resulting dynamics of single cells and lipid vesicles 
interacting with the interior and exterior aqueous environment is 
both complex and fascinating:
In shear flow, for instance, a
vesicle performs a tank-treading or a tumbling motion 
depending on the viscosity
contrast~\cite{LaadhariSaramitoMisbah2012,KimLai2012},
whereas red blood cells in a confined Poiseuille channel flow attain slipper- and croissant-like
shapes~\cite{AgarwalBiros2022}.

The simulation of incompressible two-phase flow with curvature-driven
interface dynamics encounters several computational challenges.
First, the interface evolution is a priori unknown and intrinsically
coupled to the flow dynamics, resulting in a highly nonlinear free-boundary
problem, where the pressure and the velocity
gradient are discontinuous across the moving interface.
Second, large deformations or even topological changes of the
interface geometry often occur naturally, for instance when droplets
coalesce or pinch off~\cite{GrossReusken2011}, or during fusion or budding of vesicles at
the cell membrane sites~\cite{BonifacinoGlick2004,Lipowsky2022}.
Third, the computation of interface-related forces is delicate as it
requires the careful evaluation of curvature-derived quantities on
typically only piecewise smooth interface geometry representations.
Finally, quantities such as bending forces or spatially varying
membrane tension enforcing inextensibility lead to partial differential
equations (PDEs) that need to be solved on the interface only,
resulting in mixed-dimensional coupled problems.

As a consequence, a plethora of computational methods
have been developed in the past to simulate two-phase flow with complex interface dynamics reliably. 
Focusing on finite-element-based approaches,
most of them can be roughly classified as \emph{interface-tracking} and \emph{interface-capturing} approaches~\cite{GrosReicheltReusken2006,QuirinyLambrechtsMoesEtAl2024}.
Typical examples of interface-tracking are Arbitrary Lagrangian--Eulerian (ALE)~\cite{DoneaHuertaPonthotEtAl2004}
methods where the mesh is fitted to the interface and moves with it,
so that jump conditions can be incorporated directly, 
and surface-bound quantities are computed directly on the 
lower-dimensional mesh associated with the interface.
ALE-based solution schemes have been devised for two-phase flow 
with surface tension~\cite{GanesanTobiska2009,GanesanTobiska2012,GanesanHahnSimonEtAl2017,Fu2020a} 
as well as for vesicle dynamics in viscous flows where
bending forces dominate~\cite{BonitoNochettoPauletti2011}.
However, large deformations or topological changes of the domain 
require the ability to handle shape-irregular or even degenerate
elements~\cite{QuirinyLambrechtsMoesEtAl2024}, as well as special mesh
treatment such as smoothing, repairing or (local)
regeneration~\cite{AnjosBorhaniMangiavacchiEtAl2014}, or marker
particle strategies~\cite{QuirinyLambrechtsHenryEtAl2026}.

To account for possibly large deformations or topological changes of the interface
geometry, interface-capturing approaches use a fixed background mesh
that does not fit the interface.  Instead, the interface is described
either implicitly via a scalar auxiliary function, or explicitly by
an independent surface mesh, allowing the interface to evolve
independently of the background mesh.
A widespread approach consists of \emph{diffuse interface methods}~\cite{DuFeng2020},
where a scalar phase-field function is introduced to
model the interface as a thin transition layer.
They have been applied to two-phase flow with surface tension~\cite{AndersonMcFaddenWheeler1998,YueFengLiuEtAl2004,AlandLowengrubVoigt2010a},
inextensible vesicles in Navier--Stokes
flow~\cite{AlandEgererLowengrub2014,ShenXuLinEtAl2022,ValizadehRabczuk2022}, multicomponent
vesicles~\cite{TangWiseLowengrubEtAl2026,WenValizadehRabczukEtAl2024} 
and have been combined with smooth
isogeometric spaces to discretize the fourth-order
operators~\cite{ValizadehRabczuk2022,WenValizadehRabczukEtAl2024} typically appearing in 
the evolution equation for the phase field.
While topological changes can be handled seamlessly, 
the transition layer has to be chosen sufficiently thin and needs to be
resolved by the mesh to guarantee accurate results.
\emph{Level set methods}~\cite{SussmanSmerekaOsher1994,SayeSethian2020}
on the other hand maintain a sharp interface by
representing it as the zero level set of a scalar function,
and have been combined with finite element discretizations
to simulate the dynamics  of bubbles, droplets~\cite{NagrathJansenLahey2005,GrosReicheltReusken2006,DoyeuxGuyotChabannesEtAl2013},
and vesicles~\cite{LaadhariSaramitoMisbah2014,LaadhariSaramitoMisbahEtAl2017}.

A common challenge for traditional level set methods is the accurate representation
of interface-related quantities including jumps of pressure and velocity gradients,
and interface forces~\cite{GrossReusken2007,ZahediKronbichlerKreiss2012}.
A possible cure is offered by \emph{unfitted finite element methods},
which also keep the mesh independent of the interface, 
but resolve discontinuities sharply inside the intersected elements. 
Classical extended finite element methods (XFEM) enrich the velocity~\cite{ChessaBelytschko2003} or the
pressure space~\cite{GrossReusken2007,BarrettGarckeNurnberg2013,KirchhartGrossReusken2016}, which can reduce spurious
velocities substantially.
But without further measures, small intersections between mesh
elements and fluid domains lead to ill-conditioning or instabilities. 
One remedy is to merge small cut elements with neighboring elements
that have a larger support. Such cell aggregation has successfully been 
proposed in combination with discontinuous Galerkin methods~\cite{JohanssonLarson2013,ToprakRieckmannKummer2025} as well
as $H^1$-conforming methods~\cite{BadiaVerdugoMartin2018}
and successfully employed to simulate incompressible two-phase flows~\cite{HeimannEngwerIppischEtAl2013,Saye2017a}.
As an alternative, \emph{cut finite element methods} (CutFEM) overcome the small cut element problem
by ghost penalty stabilization~\cite{Burman2010}, leading to provably robust discretizations
that are stable and well-conditioned irrespective of how
the interface cuts the mesh. 
The theory for incompressible flow problems covers
Stokes~\cite{BurmanHansbo2013,MassingLarsonLoggEtAl2013a,BurmanClausMassing2015,GuzmanOlshanskii2016,AretakiKaratzasKatsouleas2022}
and Oseen problems~\cite{MassingSchottWall2017,WinterSchottMassingEtAl2017}, Stokes
interface problems with surface tension~\cite{HansboLarsonZahedi2014a,OlshanskiiQuainiSun2021}, and flows on
moving domains with prescribed
motion~\cite{BurmanFreiMassing2022,vonWahlRichterLehrenfeld2022,NeilanOlshanskii2024}.
For two-phase Navier--Stokes flow with surface tension, CutFEMs were proposed
in~\cite{ClausKerfriden2019,FrachonZahedi2019} and extended to insoluble surfactants
in~\cite{FrachonZahedi2023} and viscous interfaces~\cite{OlshanskiiQuainiSun2022}.
In parallel, CutFEM and TraceFEM were developed for
PDEs on surfaces~\cite{BurmanHansboLarson2015a,BurmanHansboLarson2018,GrandeLehrenfeldReusken2018,BurmanHansboLarsonEtAl2020a}, partly motivated by the modeling of lipid membranes~\cite{OlshanskiiQuaini2025}.
For animal cells, TraceFEM for the viscous flow in the cell cortex was recently
combined with an aggregated unfitted method for the flow inside the
cell~\cite{NeivaTurlier2026}, where bending forces are neglected.
A different unfitted approach, due to Barrett, Garcke and
N\"urnberg~\cite{BarrettGarckeNurnberg2020}, couples the flow on a bulk mesh to an
independent parametric surface mesh.
Their approach has been successfully applied to complex two-phase flows
\cite{BarrettGarckeNurnberg2013,BarrettGarckeNurnberg2015,GarckeNurnbergZhao2023}
including the modeling of surfactants~\cite{BarrettGarckeNurnberg2015a}
and fluidic biomembranes~\cite{BarrettGarckeNurnberg2016,BarrettGarckeNurnberg2016a,BarrettGarckeNurnberg2017,GarckeNurnbergZhao2026}.
However, due to the additional surface mesh,
large deformations and topological changes require special treatment such as the application
of tangential mesh motion algorithms and mesh surgery~\cite{Kovacs2024}.

As mentioned above, curvature-related quantities are difficult to approximate on an interface
that is only element-wise smooth.
For surface tension, a widespread approach is therefore to
employ a weak formulation of the identity \(\bH = \laplaceG \mathrm{id}_\Gamma\) for the mean
curvature vector~\(\bH\) of the interface~\(\Gamma\), which is either inserted directly into the interface
force~\cite{GrosReicheltReusken2006,GrossReusken2011,Grande2015} or solved for a stabilized
discrete mean curvature
vector~\cite{HansboLarsonZahedi2015a,ClausKerfriden2019,FrachonZahedi2019}.
For bending forces, the situation is even more delicate, as the surface Laplacian of the
mean curvature is needed as well.
Evolution equations for the mean curvature have been exploited in the design and analysis of
parametric finite element methods for mean curvature flow~\cite{KovacsLiLubich2019} and
Willmore flow~\cite{KovacsLiLubich2021,GarckeNurnbergZhao2025}. For two-phase flow, such an equation was derived
in~\cite{OrlandoBarbanteBonaventura2023} and tested for surface tension in a conservative
level set method~\cite{OrlandoBarbanteBonaventura2024}, and recently used for the bending
force on a parametric surface mesh~\cite{GarckeNurnbergZhao2026}.
To the best of our knowledge, this approach has not been combined with CutFEM before.

Independently of how the interface is represented, the curvature and the
resulting interface forces require a much finer mesh close to the interface
than the flow does away from it, and many methods therefore refine the mesh
locally around the interface~\cite{AlandEgererLowengrub2014,LaadhariSaramitoMisbah2014}.
For a moving interface, refinement alone is not enough, since the refined region
would keep growing. The mesh also has to be coarsened again
where the interface has passed. Such dynamic mesh adaptation has been used in
level set and XFEM solvers~\cite{GrosReicheltReusken2006,GrossReusken2011},
for the bulk mesh in the parametric approach~\cite{BarrettGarckeNurnberg2015},
and in discontinuous Galerkin methods with cell merging~\cite{Saye2017a,SmudaKummer2022}.
In contrast, adaptive $H^1$-conforming methods based on cell
aggregation~\cite{BadiaMartinNeivaEtAl2021} and TraceFEM~\cite{HeisterOlshanskiiYushutin2023}
have been developed for stationary problems, where the mesh does not have to follow an interface. Methods with ghost penalty stabilization and
both refinement and coarsening have been employed in topology
optimization~\cite{SchmidtNoelWunschEtAl2024}, but we are not aware of
any such work for two-phase flow. In particular, the CutFEMs
in~\cite{ClausKerfriden2019,FrachonZahedi2019,FrachonZahedi2023} do not consider adaptive meshes. 
Even with adaptive meshes, two-phase simulations in 3D remain computationally demanding.
A coupled system has to be solved in every time step, and the mesh changes as the interface moves.
Parallel computations are therefore needed for realistic 3D problems.

\subsection{New contributions and outline of the paper}
To the best of our knowledge, CutFEMs for two-phase flow have so far been limited to
surface tension, while existing methods for bending-driven flows 
either regularize the interface or rely on an explicit mesh of it.
In this work, we close this gap and present an
adaptive, level set based CutFEM for two-phase Navier--Stokes flow with
interfaces driven by surface tension, bending, or both.
Our main contributions are as follows.

\begin{itemize}
    \setlength{\itemsep}{0pt}\setlength{\parskip}{0pt}
    \item We treat surface tension and bending in a unified way by discretizing an evolution
    equation for the \emph{scalar} mean curvature directly on the cut background mesh.
    A stabilized mean curvature vector is only used to initialize and, if needed,
    occasionally reset the curvature.
    The bending force follows from one
    further second-order equation, so that continuous finite element spaces on
    the background mesh suffice and neither \(C^1\)-elements nor a surface mesh are needed.
    The required Weingarten map is recovered from the level set
    function by a projection that involves first derivatives only.
    \item
    The formulation accommodates both global area preservation and local inextensibility of the
    membrane through a constant or spatially varying Lagrange multiplier on the interface.
    \item Velocity, pressure, curvature, bending force and surface multiplier are computed
    together from a single \emph{linear} system per time step.
    \item We combine CutFEM with octree meshes that are refined around the
    interface and coarsened again behind it, so that the finest mesh level follows the
    moving interface. All elements in the band around the interface are kept at this level,
    so that curvature and interface forces are computed on a locally uniform mesh.
    The implementation supports distributed-memory parallel computations.
    \item We assess the method for a rising bubble benchmark (where adaptive meshes
    reach an accuracy comparable to uniform ones with 4 to 15 times fewer unknowns), for Willmore flow in 3D, and
    for inextensible vesicles in shear flow and through constricted channels in 2D and 3D.
\end{itemize}
The remainder of the paper is structured as follows. Section~\ref{sec:models} introduces the
mathematical models for the two-phase Navier--Stokes flow problem
with the interface forces. The latter are shape derivatives of suitable surface energy functionals, and we briefly review how additional constraints
like area preservation or local inextensibility are taken into account.
The corresponding weak formulations and the employed evolution equation
for the mean curvature are then presented in Section~\ref{sec:weakforms}.
Afterwards, the fully discrete method is detailed in Section~\ref{sec:numerical-method},
explaining how we combine a CutFEM for the bulk two-phase Navier--Stokes problem
with suitable CutFEM/TraceFEM surface discretizations of 
the mean curvature evolution and the bending forces, and a recovery formulation for the Weingarten map on an interface band.
In Section~\ref{sec:examples},
we provide a number of numerical studies that demonstrate the
applicability of the proposed method,
including results for the classical two-phase rising bubble benchmark,
as well as vesicle dynamics in 2D and 3D constriction environments,
before we present our conclusion and outlook in Section~\ref{sec:conclusion-outlook}.

\section{Mathematical models}
\label{sec:models}
\subsection{Two-phase Navier--Stokes flow }
\label{ssec:two-phase-ns}
\begin{figure}[t]
    \centering
    \newcommand{\meshpanel}[4]{%
        \begin{subfigure}[b]{0.3\textwidth}
            \centering
            \begin{tikzpicture}
                \node[anchor=south west, inner sep=0] (img) at (0,0)
                    {\includegraphics[width=\linewidth]{#1}};
                \begin{scope}[x={(img.south east)}, y={(img.north west)}]
                    \node[fill=white, inner sep=1pt] at (#2) {\large $#3$};
                \end{scope}
            \end{tikzpicture}
            \caption{}
            \label{#4}
        \end{subfigure}}
    \begin{subfigure}[b]{0.3\textwidth}
        \centering
        \begin{tikzpicture}
            \node[anchor=south west, inner sep=0] (img) at (0,0)
                {\includegraphics[width=\linewidth]{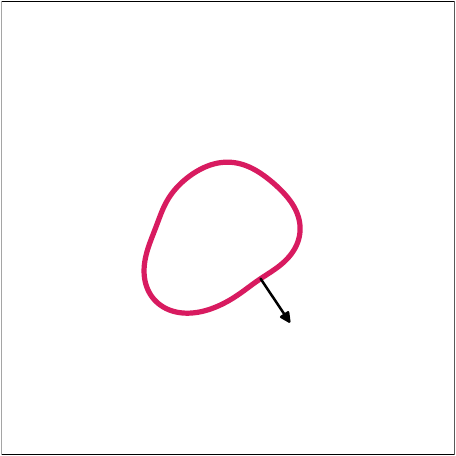}};
            \begin{scope}[x={(img.south east)}, y={(img.north west)}]
                \node at (0.48,0.48) {\large $\Omega_1$};
                \node at (0.83,0.83) {\large $\Omega_2$};
                \node at (0.25,0.42) {\large $\Gamma$};
                \node at (0.68,0.25) {\large $\bn$};
            \end{scope}
        \end{tikzpicture}
        \caption{}
        \label{fig:model_domains}
    \end{subfigure}\hfill
    \meshpanel{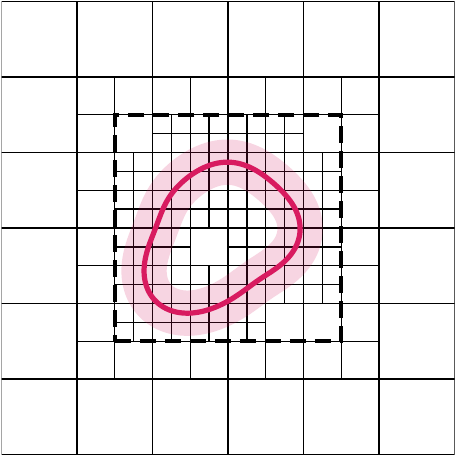}{0.917,0.917}{\widetilde{\cT}^n_h}{fig:CutFEM-set-background}\hfill
    \meshpanel{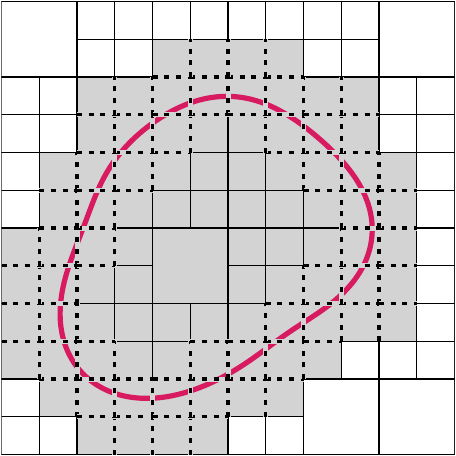}{0.917,0.917}{\cT_{h,1}^n}{fig:CutFEM-set-T1}\\[0.6em]
    \meshpanel{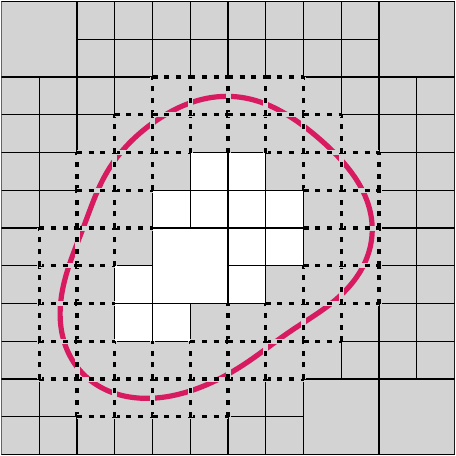}{0.917,0.917}{\cT_{h,2}^n}{fig:CutFEM-set-T2}\hfill
    \meshpanel{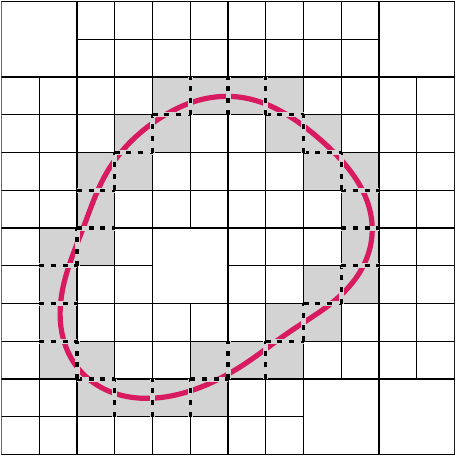}{0.917,0.917}{\cT_{h,\Gamma}^n}{fig:CutFEM-set-Tgamma}\hfill
    \meshpanel{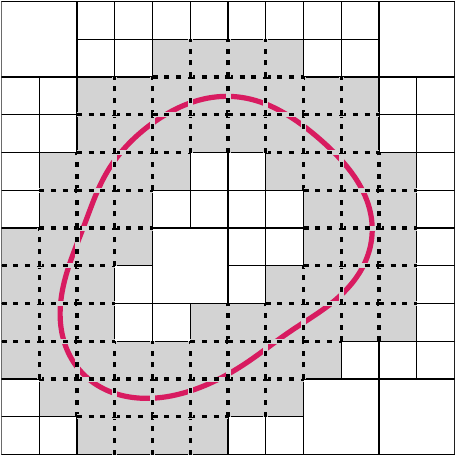}{0.917,0.917}{\cT_{h,\delta}^n}{fig:CutFEM-set-Tdelta}
    \caption{(a) Domains for the two-phase Navier--Stokes system. (b--f) Illustration of the mesh and domains presented in Section~\ref{sec:mesh} with the interface \(\Gamma^n\). (b) Background mesh \(\widetilde{\cT}^n_h\): elements intersecting the refinement set \(\{|\phi_h^n| < \delta_r\}\) (highlighted) are refined to level \(\ell_{\max} = 2\), and the mesh is 2:1 balanced. (c--f) Zoom of the dashed box in (b), showing the different active meshes (gray) and the corresponding ghost facets (dotted lines).}
    \label{fig:CutFEM-set}
\end{figure}
Let \(\Omega \subset \mathbb{R}^d\), \(d \in \{2,3\}\), be a fixed
open bounded domain containing a time-dependent closed interface
\(\Gamma(t)\), which encloses the inner subdomain \(\Omega_1(t)\),
with \(\Omega_2(t) = \Omega \setminus \overline{\Omega_1(t)}\) the
outer subdomain, so that \(\Gamma(t) = \partial \Omega_1(t)\). 
The dependence on \(t\) is omitted where no confusion arises. 
Within the domain $\Omega$, we consider a viscous, incompressible
fluid flow consisting of two immiscible fluid phases that are separated by
the interface $\Gamma$.
The fluid satisfies the incompressible Navier--Stokes equations in each phase, with velocity \(\bu\), pressure \(p\), and piecewise-constant density and dynamic viscosity
\(\rho|_{\Omega_i(t)} = \rho_i\), \(\mu|_{\Omega_i(t)} = \mu_i\),
\begin{subequations}
\label{eq:NavierStokesStrongForm}
\begin{align}
  \label{eq:NavierStokesStrongForm1}
    \rho \left( \frac{\partial \bu}{\partial t} + \bu \cdot \nabla \bu \right)
        - \nabla \cdot \bsigma(\bu, p) &= \boldsymbol{f}
            && \text{in } \Omega_1(t) \cup \Omega_2(t), \\
            \label{eq:divergence-free-condition}
    \nabla \cdot \bu &= 0
            && \text{in } \Omega_1(t) \cup \Omega_2(t), \\
    \label{eq:jump-condition-u}
    [\bu] &= \bnull && \text{on } \Gamma(t), \\
    V_\bn &= \bu \cdot \bn && \text{on } \Gamma(t), \label{eq:kinematic-condition} \\
    [\bsigma(\bu, p) \cdot \bn] &= \bf_\Gamma
            && \text{on } \Gamma(t),  \label{eq:NavierStokesStrongForm2} \\
    \bu &= \bg && \text{on } \partial\Omega_D, \\
    \bsigma(\bu, p) \cdot \bn &= \bnull && \text{on } \partial\Omega_N, \\
   \bu \cdot \bn = 0, \quad \bsigma(\bu, p) \cdot \bn - \bigl(\bn \cdot \bsigma(\bu, p) \cdot \bn\bigr) \bn &= \bnull && \text{on } \partial\Omega_S,
   \label{eq:two-phase-ns-bc-omega-s}
\end{align}
\end{subequations}
where \(\bsigma(\bu, p) = 2\mu \varepsilon(\bu) - p \bI\) is the fluid stress tensor, \(\bI\) the identity matrix,
 \(\varepsilon(\bu) = \tfrac{1}{2}(\nabla \bu + \nabla \bu^\top)\) the
strain rate, while \(\boldsymbol{f}\) and \(\bf_{\Gamma}\) refer to
the body force and the force acting on the interface, respectively.
By convention, the unit normal vector \(\bn\) points
from \(\Omega_1\) into \(\Omega_2\)
on the interface \(\Gamma\), 
see Figure~\ref{fig:CutFEM-set}(a), and outward on
\(\partial\Omega\).
More generally, in integrals over the boundary \(\partial U\) of a subdomain \(U \subseteq \Omega\), such as an element or a union of elements, \(\bn\) denotes the outward unit normal of \(U\).
The kinematic condition~\eqref{eq:kinematic-condition}, where
\(V_\bn\) denotes the normal velocity of the interface \(\Gamma(t)\) in the direction of \(\bn\),
expresses that the interface is transported with the fluid flow, i.e.\
that no mass is exchanged between the two immiscible phases, cf.~\cite{GrossReusken2011}.
On the interface \(\Gamma\),
the jump and (weighted) average of a double-valued field \(f\) are
defined as usual,
\begin{align}
    \label{eq:jump-mean-def}
    [f] = f|_{\Omega_1} - f|_{\Omega_2}, \qquad
    \{f\} =  \omega_1 f|_{\Omega_1} + \omega_2 f|_{\Omega_2}, \qquad
    \langle f\rangle =  \omega_2 f|_{\Omega_1} + \omega_1 f|_{\Omega_2},
\end{align}
with weights \(\omega_1, \omega_2 \geqslant 0\) satisfying \(\omega_1 + \omega_2 = 1\).

To take into account various boundary conditions, we assume that
the outer boundary is split into three disjoint parts,
\(\partial\Omega = \partial\Omega_D \cup \partial\Omega_N \cup
\partial\Omega_S\), with Dirichlet data \(\bg\) on
\(\partial\Omega_D\), stress-free conditions on \(\partial\Omega_N\), and
free-slip conditions on \(\partial\Omega_S\). In all our examples
\(\partial\Omega_D \neq \emptyset\), while \(\partial\Omega_N\) or
\(\partial\Omega_S\) may be empty.
If $\partial\Omega_N = \emptyset$, the pressure is only determined up to a constant, and we require that $\int_{\partial \Omega_D} \bg \cdot \bn = 0$ to ensure solvability, and impose the additional constraint
 \(\int_\Omega \mu^{-1} p = 0\) to fix the pressure level.

\paragraph{Interface representation}
We represent the interface by a level set function \(\phi(\cdot, t) \colon \Omega \to \mathbb{R}\), and define
\begin{align}
    \Gamma(t) = \{ \phi(\cdot, t) = 0 \}, \qquad
    \Omega_1(t) = \{ \phi(\cdot, t) < 0 \}, \qquad
    \Omega_2(t) = \{ \phi(\cdot, t) > 0 \}.
\end{align}
We assume \(\nabla\phi \neq \bnull\) in a neighborhood of \(\Gamma(t)\). A particular choice is the signed distance function, which satisfies \(|\nabla\phi| = 1\) in a neighborhood of \(\Gamma(t)\).

The normal is \(\bn = \nabla\phi / |\nabla\phi|\), and we write \(\bP = \bI - \bn \otimes \bn\) for the projection onto the tangent plane. For a scalar function \(v\) defined in a neighborhood of \(\Gamma\), the surface gradient is \(\gradG v = \bP \nabla v\), and for a vector field \(\bv\) it is \(\gradG \bv = (\nabla \bv) \bP\). The surface divergence is \(\gradG \cdot \bv = \operatorname{tr}(\gradG \bv)\), and for a tensor field it is taken row-wise. The Laplace--Beltrami operator is \(\laplaceG v = \gradG \cdot \gradG v\), and it is applied componentwise to vector fields. The Weingarten map and the mean curvature are given by the Hessian of \(\phi\),
\begin{align}
    \label{eq:weingarten-level-set}
    \gradG \bn = \frac{1}{|\nabla\phi|}\, \bP \,(\nabla\nabla\phi)\, \bP, \qquad
    \kappa = -\operatorname{tr}(\gradG \bn) = -\gradG \cdot \bn.
\end{align}
The projection from the left is redundant only if \(|\nabla\phi|\) is constant along \(\Gamma\).
Here, \(\kappa\) is the sum of the principal curvatures, and with this sign convention \(\kappa < 0\) on convex \(\Omega_1\).
For a signed distance function we have \((\nabla\nabla\phi)\nabla\phi = \bnull\), and on \(\Gamma\) this reduces to \(\bn = \nabla\phi\), \(\gradG\bn = \nabla\nabla\phi\) and \(\kappa = -\Delta\phi\).

For a signed distance function, the closest point projection onto \(\Gamma\) is
\begin{align}
    \label{eq:closest-point}
    \mathrm{cp}_\Gamma(x) = x - \phi(x)\, \nabla\phi(x),
\end{align}
which is well defined in a tubular neighborhood \(\{ |\phi| < \delta \}\) of \(\Gamma\) for \(\delta\) small enough. We extend a function \(v\) on \(\Gamma\) to this neighborhood by
\begin{align}
    \label{eq:extension}
    v^e(x) = v(\mathrm{cp}_\Gamma(x)),
\end{align}
which is constant in the normal direction.

The level set representing the interface is evolved by the transport equation
\begin{align}
    \label{eq:level-set-transport}
    \partial_t \phi + \bu \cdot \nabla\phi = 0 \quad \text{in } \Omega,
\end{align}
which is consistent with the kinematic condition~\eqref{eq:kinematic-condition}.

\subsection{Curvature-driven interface dynamics}
\label{ssec:interface-dynamics}
In the absence of additional constraints, the interface force
\(\bf_\Gamma\) depends only on the geometry of \(\Gamma\) and is given
by the negative shape derivative
\cite{ZolesioSokolowski1992,DelfourZolesio2011} of an interface
energy \(E\) with respect to the interface position,
\begin{align}
    \label{eq:shape-derivative}
    \bf_{\Gamma}
    = - \frac{\delta E}{\delta \Gamma}.
\end{align}
Here \(\delta E/\delta\Gamma\) denotes the \(L^2(\Gamma)\)-representative
of the shape derivative, i.e.\ \(dE(\Gamma;\boldsymbol{V}) =
(\frac{\delta E}{\delta\Gamma},\boldsymbol{V})_{L^2(\Gamma)}\) for
all sufficiently smooth velocity fields \(\boldsymbol{V}\).
For the classical two-phase flow with pure surface tension,
the interface energy and resulting interface force are given by
\begin{align}
    E_s = \sigma \int_{\Gamma(t)} \! dS, 
    \label{eq:energy-mean-curvature}
    \qquad
    \bf_\Gamma  = \sigma \kappa \bn
\end{align}
with a constant surface tension coefficient \(\sigma\) and
mean curvature \(\kappa\).
Recall that the mean curvature vector $\bH := \kappa \bn$ can be computed 
as
\(\bH = \kappa\bn = \laplaceG
\mathrm{id}_\Gamma = \gradG\cdot(\gradG \mathrm{id}_\Gamma) \), where \(\mathrm{id}_\Gamma\) is the identity map
on \(\Gamma\).

For a vesicle embedded in and filled with fluid, the
bending stiffness of the membrane interface is typically modeled
by a Canham--Helfrich energy~\cite{Canham1970,Helfrich1973} of the form
\begin{align}
    E_b = \frac{K_b}{2} \int_{\Gamma(t)} (\kappa-\kappa_0)^2 \, dS
    + K_g \int_{\Gamma(t)} K \, dS,
    \label{eq:canham-helfrich-energy-def}
\end{align}
with bending rigidity \(K_b\), Gaussian curvature $K$ and Gaussian bending rigidity $K_g$.
Thanks to the Gauss--Bonnet theorem~\cite{Lee2018k}, the surface
integral of the Gaussian curvature on a closed two-dimensional surface is a
topological invariant,
and thus the second term in~\eqref{eq:canham-helfrich-energy-def} does not affect the interface evolution as long as $K_g$ is assumed to be constant. 
Moreover, the value of the constant spontaneous curvature \(\kappa_0\) 
is often set to zero, which is the case for symmetric bilayer membranes.
In this work we therefore consider a Willmore energy, where the
interface energy and forces are determined by
\begin{align}
    E_b = \frac{K_b}{2} \int_{\Gamma(t)} \kappa^2 \, dS,
    \quad 
    \bf_\Gamma = f_\text{bend} \bn =  K_b \left( - \laplaceG \kappa - \kappa \, |\gradG \bn|^2 + \tfrac{1}{2} \kappa^3 \right) \bn, 
    \label{eq:force-bending}
\end{align}
with \( |\gradG \bn|\) being the Frobenius norm of the Weingarten map $\gradG \bn$.

Thanks to the divergence-free condition~\eqref{eq:divergence-free-condition} and the kinematic condition~\eqref{eq:kinematic-condition},
the volume of the vesicle is automatically preserved, since
\(\frac{{d}}{{d}t}|\Omega_1(t)| = \int_{\Gamma(t)} V_\bn = \int_{\Gamma(t)} \bu \cdot \bn  = \int_{\Omega_1(t)} \nabla \cdot \bu = 0\).
But depending on the vesicle model at hand, it is often desirable to also enforce either
global area preservation or even local inextensibility of the membrane interface. In the first case, we require that
\begin{align}
    0 =\dfrac{d}{dt} |\Gamma(t)| = 
    \int_{\Gamma(t)} \gradG \cdot \bu,
    \quad  \text{or} \quad
    0 = \gradG \cdot \bu  =  \gradG \cdot (\bP \bu) - \bu \cdot \kappa\bn,
\end{align}
while in the second, $\gradG \cdot \bu = 0 $ should hold pointwise on the interface.
This can be accomplished using a Lagrange multiplier, resulting in a
modified interface force,
\begin{align}
    \label{eq:vesicle-stress-jump}
    \bf_{\Gamma}
    = - \frac{\delta E}{\delta \Gamma}
    -\gradG \cdot \bigl(p_{\Gamma} \bP\bigr)
    = - \frac{\delta E}{\delta \Gamma}
    -\gradG p_{\Gamma}
    - p_{\Gamma} \bH,
\end{align}
where we used the identity \(\gradG \cdot \bP = \kappa \bn = \bH\).

The surface Lagrange multiplier 
\(p_{\Gamma}\) can be interpreted as a
global or local surface pressure
with associated membrane stress \(-p_{\Gamma} \bP\),
in analogy to the role of the fluid
pressure \(p\) in the stress \(-p\bI\) enforcing incompressibility.
Comparing with the pure surface tension force
\(\sigma \kappa \bn = \gradG \cdot (\sigma \bP)\)
for constant \(\sigma\), the multiplier $p_{\Gamma}$ contributes an additional, a priori unknown surface tension $\sigma := -p_{\Gamma}$.
Note that the multiplier is constant in space for a global area
constraint \(\frac{d}{dt}\int_{\Gamma(t)} 1  = \int_{\Gamma(t)} \gradG \cdot \bu  = 0\),
in which case \(\gradG \cdot (p_{\Gamma} \bP) = p_{\Gamma} \kappa \bn\) is a purely normal force.
In the case of a local inextensibility constraint
$\gradG \cdot \bu = 0$ on $\Gamma$, the multiplier \(p_{\Gamma}\)
is a spatially varying function on the interface, and the contribution
$-\gradG p_{\Gamma}$ can be seen as a tangential Marangoni force acting on
the interface~\cite[Remark 1.1.3]{GrossReusken2011}.

\paragraph{Relation to geometric gradient flows}
A frequently used simplification replaces the hydrodynamic coupling between
interface and fluid, i.e.\ \eqref{eq:NavierStokesStrongForm2} together with
\eqref{eq:kinematic-condition}, by a local drag law \(\zeta V_\bn \bn = \bf_\Gamma\) with a constant friction coefficient \(\zeta > 0\).
For the surface tension energy~\eqref{eq:energy-mean-curvature} and
bending energy~\eqref{eq:force-bending}, this leads to the purely geometric evolution laws, 
\begin{alignat}{2}
  \label{eq:mean-curvature-flow}
    \zeta V_\bn &= \sigma\kappa
  &&\quad \text{on } \Gamma(t),
    \\
  \label{eq:willmore-flow}
  \zeta V_\bn &= K_b \Bigl( -\laplaceG \kappa - \kappa |\gradG \bn|^2 + \tfrac12 \kappa^3 \Bigr)
  &&\quad \text{on } \Gamma(t),
\end{alignat}
known as mean curvature flow and Willmore flow.
Both can be interpreted as
\(L^2\) gradient flows of their respective energy functionals,
 satisfying \(\frac{d}{dt}E = -\zeta \int_{\Gamma(t)} V_\bn^2 \, dS \leqslant 0\),
see e.g.~\cite{BarrettGarckeNurnberg2020}.
We emphasize that~\eqref{eq:mean-curvature-flow} and~\eqref{eq:willmore-flow} are not limits of the coupled
model~\eqref{eq:NavierStokesStrongForm} but rather phenomenological closures.
In this work, the Willmore flow~\eqref{eq:willmore-flow} serves solely as a
benchmark to verify the discretization of the bending force in isolation
from the fluid coupling, cf.\ Section~\ref{sec:examples}.

\section{Weak formulation of the two-phase Navier--Stokes flow with curvature-driven interface dynamics}
\label{sec:weakforms}

\subsection{Two-phase Navier--Stokes flow }
Before presenting the full algorithmic details of our
cut finite element-based solution method for the 
curvature-driven two-phase flow problem in the next section,
we here introduce the weak formulations that lay the
foundation for the discretization of~\eqref{eq:NavierStokesStrongForm}
and~\eqref{eq:vesicle-stress-jump}.
For the two-phase Navier--Stokes
system~\eqref{eq:NavierStokesStrongForm}, we pick the
standard weak formulation as detailed in e.g.~\cite[Chapter
6]{GrossReusken2011}.  In this case, suitable 
trial and test function spaces for the velocity
are given by
\begin{align}
    \bV_\bg
    := \{ \bv \in [H^1(\Omega)]^d : \bv = \bg \text{ on } \partial\Omega_D,\;
        \bv \cdot \bn = 0 \text{ on } \partial\Omega_S \},
\end{align}
and \(\bV_0 := \bV_{\bnull}\), respectively.
The corresponding pressure space is then set to \(Q = L^2(\Omega)\) if
\(\partial\Omega_N \neq \emptyset\) and \(Q = \{ q \in L^2(\Omega) : \int_\Omega \mu^{-1} q = 0 \}\) otherwise.
The weak formulation of the two-phase Navier--Stokes system then reads:
find \((\bu, p) \in \bV_\bg \times Q\) such that for all \((\bv, q) \in \bV_0 \times Q\),
\begin{subequations}
\label{eq:weak-ns}
\begin{align}
    \label{eq:weak-ns-momentum}
    (\rho \partial_t \bu, \bv)_{\Omega} + c(\bu; \bu, \bv) + a(\bu, \bv)
    + b(p,\bv)
        &= (\bf, \bv)_{\Omega}  + \bigl(\bf_\Gamma, \bv \bigr)_{\Gamma(t)}, \\
    \label{eq:weak-ns-mass}
    b(q,\bu) &= 0,
\end{align}
\end{subequations}
where we use the shorthand notation
\begin{align}
    a(\bu, \bv) = \bigl(2\mu\, \varepsilon(\bu), \varepsilon(\bv)\bigr)_{\Omega},
    \qquad
     b(p,\bv) =  -\bigl(p, \nabla \cdot \bv\bigr)_{\Omega},
     \qquad
    c(\bu; \bu, \bv) =
     \bigl(\rho (\bu \cdot \nabla)\bu, \bv\bigr)_{\Omega}.
\end{align}

\subsection{Curvature-driven interface dynamics}
\label{ssec:con_interface_forces}
To compute accurate approximations of both surface tension and bending forces
in a unified manner, we propose an approach
which employs an  evolution equation for the (scalar) mean curvature,
inspired by~\cite{OrlandoBarbanteBonaventura2024,GarckeNurnbergZhao2026}.
More precisely,
on an evolving surface moving with normal velocity \(V_\bn\),
the mean curvature \(\kappa\) satisfies the evolution equation~\cite{BarrettGarckeNurnberg2020}
\begin{align}
   \label{eq:curvature-evolution}
   {\partial_t^{\circ} \kappa}  =  \laplaceG V_\bn + V_\bn |\gradG \bn|^2
        \quad \text{on } \Gamma(t).
\end{align}
Here, \(\partial_t^{\circ}\) denotes the normal time derivative\footnote{Note that there are conflicting notations for the normal time derivative and
we follow the convention used in~\cite{DziukElliott2013}.},
i.e.\ the time derivative measuring the temporal change of a surface quantity along
the direction normal to the interface. 
Recall that for any smooth extension \(\kappa^e\) of \(\kappa\) to a neighborhood of 
the space-time surface $\bigcup_{t\in (0, T)} \Gamma(t) \times \{t\}$,
the normal time derivative can be computed as
\begin{align}
    \label{eq:normal-time-derivative}
    \partial_t^{\circ} \kappa = \partial_t \kappa^e + V_\bn\, \partial_\bn \kappa^e
    \quad \text{on } \Gamma(t), \qquad \partial_\bn \kappa^e := \bn \cdot \nabla \kappa^e .
\end{align}
If \(\kappa^e\) is the closest point extension~\eqref{eq:extension}, then \(\partial_\bn \kappa^e = 0\) in a neighborhood of \(\Gamma(t)\), and the normal time derivative reduces to the ordinary time derivative of the extension.
This important observation will serve as a starting point for our
CutFEM-based discretization of the evolution equation~\eqref{eq:curvature-evolution} given in Section~\ref{sec:discrete-interface-forces}.

Now a weak formulation of the curvature evolution equation~\eqref{eq:curvature-evolution} 
amounts to finding $\kappa$ satisfying
\begin{align}
    ({\partial_t^{\circ} \kappa}, \psi)_{\Gamma(t)} + a_\Gamma(V_{\bn}, \psi) &= 0 \quad \forall \psi \in H^1(\Gamma(t)),
    \label{eq:curvature-evolution-weak}
\end{align}
where the bilinear form $a_{\Gamma}(\cdot, \cdot)$ 
realizes a weak form of the operator \(-\laplaceG - |\gradG \bn|^2\),
\begin{align}
    \label{eq:form-a-gamma}
    a_\Gamma(\kappa, \psi) := \bigl(\gradG \kappa, \gradG \psi\bigr)_{\Gamma(t)} - \bigl(\kappa\, |\gradG \bn|^2, \psi\bigr)_{\Gamma(t)},
\end{align}
defined for $\kappa, \psi \in Y:= H^1(\Gamma(t))$.
For purely surface-tension-driven two-phase flows, 
the mean curvature obtained from the numerical solution of~\eqref{eq:curvature-evolution-weak} will later be directly used to compute surface tension forces via~\eqref{eq:energy-mean-curvature}.
To compute bending forces 
$\bf_\Gamma = f_{\mathrm{bend}}\bn$
from $\kappa$ via~\eqref{eq:force-bending},
the curvature evolution equation~\eqref{eq:curvature-evolution-weak} 
is supplemented with an additional weak form,
where we seek $f_{\mathrm{bend}} \in Y$ such that
\begin{align}
    (f_\text{bend},  \chi )_{\Gamma(t)} &= K_b\, a_\Gamma(\kappa, \chi) + \tfrac{K_b}{2} \bigl(\kappa^3, \chi\bigr)_{\Gamma(t)} \quad \forall \chi \in Y.
\end{align}

\paragraph{Weak formulation of geometric gradient flows}
As explained in Section~\ref{ssec:interface-dynamics},
when the forces exerted by the surrounding fluid are described by a
drag force model $\zeta V_{\bn} = f_\Gamma$,
with \(\bf_\Gamma = f_{\Gamma} \bn\) as in \eqref{eq:shape-derivative},
the interface evolves by the \(L^2\) gradient flow of the interface 
energy \(E\), recovering mean curvature flow
for \eqref{eq:energy-mean-curvature} and Willmore flow for \eqref{eq:force-bending}.
Setting $\zeta = 1$ and \(K_b = 1\), the resulting system for Willmore flow then
reads: find \((V_{\bn}, \kappa) \in Y \times
Y\) such that for all \((\psi, \chi) \in Y
\times Y\),
\begin{subequations}
\label{eq:willmore-weak}
\begin{align}
    ({\partial_t^{\circ} \kappa}, \psi)_{\Gamma(t)} + a_\Gamma(V_{\bn}, \psi) &= 0, \\
    (V_\bn,  \chi )_{\Gamma(t)} -  a_\Gamma(\kappa, \chi) - \tfrac{1}{2} \bigl(\kappa^3, \chi\bigr)_{\Gamma(t)} &= 0.
\end{align}
\end{subequations}
For zero spontaneous curvature and a purely normal velocity, the same system underlies the
energy-stable parametric finite element method for Willmore flow in~\cite{GarckeNurnbergZhao2025},
where it is supplemented by equations for the tangential motion of the surface mesh.
In the related approach of~\cite{KovacsLiLubich2021}, the normal vector is
evolved together with the mean curvature.

\subsection{Additional constraints and weak formulation of the coupled system}
As discussed in Section~\ref{ssec:interface-dynamics}, typical 
constraints in the vesicle model such as
global surface area preservation or local inextensibility 
can be realized via a Lagrange multiplier.
For instance, the local inextensibility constraint \(\gradG \cdot \bu = 0\) on \(\Gamma(t)\)
is formulated weakly by requiring that
\begin{align}
    \label{eq:vesicle-inext}
    b_\Gamma(q_{\Gamma}, \bu) :=
    -\bigl(q_{\Gamma},  \gradG \cdot \bu\bigr)_{\Gamma(t)} = 
    0 \qquad \forall q_{\Gamma} \in M :=L^2(\Gamma(t)).
\end{align}
The system is then closed by
introducing a spatially varying
Lagrange multiplier \(p_{\Gamma}\) defined on the interface
which enters through the form
\begin{align}
    \label{eq:form-b-gamma}
    b_\Gamma(p_{\Gamma}, \bv)
    =-\bigl(p_{\Gamma},\,  \gradG \cdot \bv\bigr)_{\Gamma(t)}
    =
    \bigl(\gradG \cdot (p_{\Gamma} \bP),\, \bv\bigr)_{\Gamma(t)}
    =
    \bigl(\gradG p_{\Gamma} + p_{\Gamma}\bH, \bv \bigr)_{\Gamma(t)}.
\end{align}
Here and in the following, we assume that \(\Gamma(t)\) is sufficiently smooth and that the traces of \(\bu\) and \(\bv\) on \(\Gamma(t)\) are in \([H^1(\Gamma(t))]^d\), since this does not follow from \(\bu, \bv \in [H^1(\Omega)]^d\). The last two expressions in \eqref{eq:form-b-gamma} hold for sufficiently smooth \(p_{\Gamma}\).
Note that in the case of global surface area preservation, 
the multiplier trial and test spaces collapse to $M = \mathbb{R}$, thus reducing 
\eqref{eq:vesicle-inext} and~\eqref{eq:form-b-gamma} to
\begin{equation}
   0 = b_\Gamma(1, \bu) = -\int_{\Gamma(t)} \gradG\cdot \bu,
   \quad 
   p_{\Gamma} b_\Gamma(1, \bv) 
   =
   \bigl(p_{\Gamma}\bH, \bv \bigr)_{\Gamma(t)}.
\end{equation}
In both cases, the bilinear form $b_\Gamma$
can be seen as the surface counterpart of the pressure form \(-(p, \nabla \cdot \bv)_{\Omega}\) in \eqref{eq:weak-ns-momentum}, since \(p_{\Gamma}\) is a 
(local or global) surface pressure.
Hence, when the weak form \eqref{eq:weak-ns} is derived with the stress jump
\eqref{eq:vesicle-stress-jump} in place of \eqref{eq:NavierStokesStrongForm2}, the interface
term \((\bf_\Gamma, \bv)_{\Gamma(t)}\) is replaced by
\((f_\text{bend}, \bv \cdot \bn)_{\Gamma(t)} - b_\Gamma(p_{\Gamma}, \bv)\).
The bending force \(f_\text{bend}\) and the curvature \(\kappa\) are given by
the weak forms of Section~\ref{ssec:con_interface_forces}.

For completeness, we write down the full formal weak problem for the   
two-phase Navier--Stokes flow with vesicle dynamics and a
local inextensibility constraint for the vesicle membrane.
The resulting weak formulation reads: find
\((\bu, p, p_{\Gamma}, \kappa, f_{\text{bend}}) \in \bV_\bg \times Q \times M \times Y \times Y\)
such that for all
\((\bv, q, q_{\Gamma}, \psi, \chi) \in \bV_0 \times Q \times M \times Y \times Y\),
\begin{subequations}
\label{eq:full-weak-system}
\begin{align}
    (\rho \partial_t \bu, \bv)_{\Omega}
    + c(\bu; \bu, \bv) + a(\bu, \bv) + b(p,\bv) + b_{\Gamma}(p_{\Gamma}, \bv)
    - (f_{\mathrm{bend}}, \bv\cdot \bn)_{\Gamma(t)}   &= (\bf,\bv)_{\Omega},
    \label{eq:fws-momentum}
    \\
    b(q,\bu)  &= 0,
    \label{eq:incompressibility}
    \\
    b_{\Gamma}(q_{\Gamma},\bu) &= 0,
    \label{eq:inextensibility}
    \\
    ({\partial_t^{\circ} \kappa}, \psi)_{\Gamma(t)} + a_\Gamma(\bu \cdot \bn, \psi) &= 0,
    \label{eq:fws-curvature}
    \\
    (f_{\text{bend}},  \chi )_{\Gamma(t)} -  K_b a_\Gamma(\kappa, \chi) - \tfrac{K_b}{2} \bigl(\kappa^3, \chi\bigr)_{\Gamma(t)} &= 0.
    \label{eq:fws-bending}
\end{align}
\end{subequations}
The system \eqref{eq:full-weak-system} can be read as an extension of the classical two-phase flow with pure surface tension.
For that model, the only unknowns are \((\bu, p, \kappa) \in \bV_\bg \times Q \times Y\), determined by the momentum equation \eqref{eq:fws-momentum}, the incompressibility constraint \eqref{eq:incompressibility} and the curvature evolution equation \eqref{eq:fws-curvature}. In the momentum equation \eqref{eq:fws-momentum}, the multiplier term \(b_{\Gamma}(p_{\Gamma}, \bv)\) is then absent, and \(\sigma \kappa\) stands in place of \(f_{\mathrm{bend}}\), since by \eqref{eq:energy-mean-curvature} the interface force is given directly by the curvature.

The level set function is evolved by the weak form of the transport equation \eqref{eq:level-set-transport}: find \(\phi \in H^1(\Omega)\) such that
\begin{align}
    \label{eq:fws-transport}
    (\partial_t \phi + \bu \cdot \nabla\phi, \vartheta)_{\Omega} = 0 \qquad \forall \vartheta \in H^1(\Omega).
\end{align}
For Willmore flow, \(\bu\) is replaced by the extension \((V_\bn \bn)^e\) of the normal velocity, defined by \eqref{eq:extension}.

\section{Numerical method}
\label{sec:numerical-method}
In this section, we lay out the details of our cut finite element based discretization of the 
system~\eqref{eq:full-weak-system}.
Evolving quantities will be advanced in time using suitable
time discretizations with time step \(\Delta t\) and time levels \(t^n = n\Delta t\), \(n = 0, \dots, N\), where \(t^N = T\) is the final time, and we will
use the convention that superscript \((\cdot)^n\) designates a
quantity at \(t^n\). 
Let \(\phi_h^n\) be a
continuous and piecewise polynomial approximation of the level set function \( \phi(\cdot,
t^n)\) at time \(t^n\) and define 
\begin{align}
\Gamma^n = \{ \phi_h^n = 0 \}, \qquad
\Omega_1^n = \{ \phi_h^n < 0 \}, \qquad
\Omega_2^n = \{ \phi_h^n > 0 \}, \qquad
\Omega^n = \Omega_1^n \cup \Omega_2^n.
\end{align}
We will assume \(\phi_h^n\) is close to the signed distance function associated with the discrete surface $\Gamma^n$.
On \(\Gamma^n\), we use the normal \(\bn = \nabla\phi_h^n/|\nabla\phi_h^n|\), which is defined element-wise wherever \(\nabla\phi_h^n \neq \bnull\). 
The projection \(\bP\) and the surface operators are defined as in Section~\ref{ssec:two-phase-ns}, with this normal. The Weingarten map, in contrast, is not computed by inserting \(\phi_h^n\) in \eqref{eq:weingarten-level-set}, as this typically provides too crude an approximation.
Instead, we will recover it from a weak formulation as described in Section~\ref{sec:weingarten}.

\subsection{Meshes and computational domains}
\label{sec:mesh}

We use octree meshes, in which cells of an initial Cartesian mesh are recursively subdivided into \(2^d\) children, creating a hierarchy of cells with locally varying sizes. This structure supports efficient distributed-memory adaptive mesh refinement and coarsening, as well as dynamic load balancing~\cite{BursteddeWilcoxGhattas2011}.

Let \(\widetilde{\cT}_h\) be a Cartesian mesh of \(\overline{\Omega}\), consisting of quadrilaterals or hexahedra of size \(h_0\). The level \(\ell(T)\) of an element \(T\) is the number of subdivisions it has undergone from \(\widetilde{\cT}_h\). An element of level \(\ell(T)\) has size
\begin{align}
    h_T = h_0\, 2^{-\ell(T)}.
\end{align}
We prescribe a maximum level \(\ell_{\max}\) and a refinement half-width \(\delta_r\). Because \(\phi_h^n\) is close to a signed distance function, the set \(\{x\in\Omega:|\phi_h^n(x)|<\delta_r\}\) is approximately a tubular neighborhood of the interface of half-width \(\delta_r\).

We require the octree mesh to be 2:1 balanced: elements sharing a vertex differ in level by at most one. At time step \(n\), \(\widetilde{\cT}_h^n\) is a 2:1-balanced refinement of \(\widetilde{\cT}_h\) in which every element intersecting the refinement region is at level \(\ell_{\max}\). We construct the initial mesh by repeatedly refining elements that intersect this region and then enforcing balance. At subsequent steps, we update the region using \(\phi_h^n\), refine elements within it by one level up to \(\ell_{\max}\), and coarsen elements outside it by one level, down to the background size \(h_0\), where balance permits; we then enforce balance again. This lets the finest mesh region follow the interface while coarsening as much as possible away from it.

For time step \( n\), we require for $i=1,2$ that the computational mesh \(\cT_{h,i}^n\)
is a submesh of  \(\widetilde{\cT}^n_h\) that covers \(\Omega_i^n\) as well as \(\Omega_i^{n+1}\), 
so that a function \(\bu^{n+1}_{h,i}\) obtained from numerical computations
on \(\Omega_i^n\) can also be evaluated on \(\Omega_i^{n+1}\) in the next time step,
i.e.
\begin{align} 
   \overline{\Omega_i^{n}} \cup \overline{\Omega_i^{n+1}} \subset \bigcup_{T \in \cT^n_{h,i}} T, \qquad i = 1,2.
\end{align}
We achieve this by extending the minimal active mesh for each domain defined by 
\begin{equation}
    \cT_{h,i}^{n,\rm{min}} = \{ T \in \widetilde{\cT}_h^n \mid T \cap \Omega_i^n \neq \emptyset \}, \quad i = 1,2,
\end{equation}
to include an additional band of half-width \(\delta\) around the interface \(\Gamma^n\), ensuring that the mesh covers the region where the interface may move to in the next time step.
More precisely, we
introduce the mesh 
\begin{align}
    \cT_h^n(a,b) = \{ T \in \widetilde{\cT}^n_h : T \cap \{ a < \phi_h^n < b \} \neq \emptyset \}
\end{align}
for an interval \(\left(a,b\right)\), and then define the active meshes for the inner domain \(\cT^n_{h,1} = \cT_h^n(-\infty,\delta) \), 
for the outer domain \(\cT^n_{h,2} = \cT_h^n(-\delta,\infty) \),
and for the band \(\cT^n_{h,\delta} = \cT_h^n(-\delta,\delta) \).
Here, \(\delta\) is chosen at least as large as the distance the interface can travel within one time step, i.e.
\begin{align}
\delta \geqslant c_\delta\, U_\infty\, \Delta t, \qquad |\bu| \leqslant U_\infty \text{ in } \Omega \times (0,T),
\end{align}
with \(c_\delta \geqslant 1\).
In addition, we define \(\cT_{h,\Gamma}^n\) as the collection of elements in \(\widetilde{\cT}^n_h\) that are cut by the interface \(\Gamma^n\),
\begin{align}
    \cT_{h,\Gamma}^n = \{ T \in \widetilde{\cT}^n_h : T \cap \Gamma^n \neq \emptyset \}.
\end{align}
All domains are illustrated in Figure~\ref{fig:CutFEM-set}. 
Finally, we define the interior facets of a collection of elements \(\cT\) as 
\begin{align}
    \cF(\cT) = \{ F = T^+ \cap T^{-} :   T^+, T^{-} \in \cT \wedge 0 < |F|_{d-1} < \infty \},
\end{align}
where $|F|_{d-1}$ denotes the $(d-1)$-dimensional Hausdorff measure.
Then the so-called ghost penalty facets associated with \(\cT^n_{h,i}\) 
consist of the interior facets \(\cF(\cT^n_{h,i})\)
with at least one neighboring element that is not contained in \(\Omega_i^n\),
\begin{align}
    \cF^{g,n}_{h,1} &= \bigl\{ F = T^+ \cap T^- \in \cF(\cT^n_{h,1}) : T^+ \in \cT_h^n(0,\delta),\ T^- \in \cT^n_{h,1} \bigr\}, \\
    \cF^{g,n}_{h,2} &= \bigl\{ F = T^+ \cap T^- \in \cF(\cT^n_{h,2}) : T^+ \in \cT_h^n(-\delta,0),\ T^- \in \cT^n_{h,2} \bigr\}.
\end{align}
These ghost penalty facets will be used later in
Section~\ref{sec:cutfem-ns} to define suitable ghost penalty
stabilizations for the cut finite element formulation of the two-phase
Navier--Stokes flow.

\subsection{Cut finite element spaces}
\label{sec:cut-fem-spaces}
For a collection of elements \(\cT \subset \widetilde{\cT}^n_h\) we define the discrete base function space to be
\begin{equation*}
    X^{k}_h(\cT) \coloneqq \bbQ_c^k(\cT) = \bbQ^k(\cT) \cap C^0(\cT), \quad\text{where}\quad \bbQ^k(\cT) \coloneqq \bigoplus_{T\in \cT} \bbQ^k(T),
\end{equation*}
where \(\bbQ^k(T)\) is the space of polynomials of degree at most \(k\) in each variable on $T$ and \(k \geqslant 1\). 
To streamline the notation, we introduce the abbreviations
\(X^{k,n}_{h,i} = X^k_h(\cT^n_{h,i})\), \(X^{k,n}_{h,\Gamma} =
X^k_h(\cT^n_{h,\Gamma})\), \(X^{k,n}_{h,\delta} =
X^k_h(\cT^n_{h,\delta})\) and \(X^{k,n}_{h} =
X^k_h(\widetilde{\cT}^n_h)\).

Since the background mesh changes between time steps, variables need to be transferred between meshes. Let \(\cT^{n}\) be an active mesh and \(\cT^{n+1}\) its counterpart on the next time step.
On an octree mesh, a node of an element is a hanging node if it lies on a facet or edge shared with a coarser element, without being a node of the coarser element. For a function to be continuous, its value at a hanging node has to be the value of the coarser element's polynomial at that node. A function in \(X^k_h\) is therefore determined by its values at the other nodes, which we call unconstrained nodes.
Given a discrete function \(v_h^{n+1} \in X^k_h(\cT^{n})\), 
we transfer it to \(X^k_h(\cT^{n+1})\) by nodal interpolation, defined by its values at the unconstrained Lagrange nodes \(x_j\) of \(X^k_h(\cT^{n+1})\),
\begin{align}
    \mathcal{I}^{n+1} v_h^{n+1} \in X^k_h(\cT^{n+1}), \qquad
(\mathcal{I}^{n+1} v_h^{n+1})(x_j) = \begin{cases} v_h^{n+1}(x_j) & \text{if } x_j \in \bigcup_{T \in \cT^{n}} T, \\ 0 & \text{otherwise}. \end{cases}
\end{align}
This determines \(\mathcal{I}^{n+1} v_h^{n+1}\) at the hanging nodes as well. In particular, in regions where the active mesh has not changed, \(\mathcal{I}^{n+1} v_h^{n+1}\) is equal to \(v_h^{n+1}\).
Here, all the nodes where \((\mathcal{I}^{n+1} v_h^{n+1})(x_j)\) is zero by construction belong to elements outside of the integration domain \(\Omega_i^{n+1}\), since \(\cT^{n}\) is large enough to cover it. 

\subsection{Cut finite element formulation for Navier--Stokes}
\label{sec:cutfem-ns}
We now give the stabilized CutFEM formulation of the two-phase
Navier--Stokes system \eqref{eq:weak-ns}, similar to
\cite{ClausKerfriden2019,FrachonZahedi2019}. On the active meshes, we define the velocity space \(\bV^{n}_h = [X_{h,1}^{k+1,n}]^d \times [X_{h,2}^{k+1,n}]^d\) and the pressure space \(Q_h^{n} = X_{h,1}^{k,n} \times X_{h,2}^{k,n}\), with components \(\bu_{h,i}\) and \(p_{h,i}\) on the active meshes \(\cT^n_{h,i}\), and denote by 
\(\bu_h\) and \(p_h\) the functions on \(\Omega^n\) that are given by \(\bu_h = \bu_{h,i}\) and \(p_h = p_{h,i}\) on \(\Omega^n_i\).
A first-order backward Euler method serves as the time-stepping scheme 
for the fluid: the time derivative in
\(m_h^{n}(\partial_t \bu_h, \bv_h)\) is replaced by
\(m_h^{n}\bigl((\bu_h^{n+1}-\bu_h^{n})/\Delta t,\, \bv_h\bigr)\), and
the convective term is linearized around the previous step as
\(c_h^{n}(\bu_h^{n};\, \bu_h^{n+1}, \bv_h)\), with \(m_h^{n}\) and \(c_h^{n}\) defined below. The stabilized weak form is then:
find \((\bu_h^{n+1}, p_h^{n+1}) \in \bV_h^{n} \times Q_h^{n}\) such that for all
\((\bv_h, q_h) \in \bV_h^{n} \times Q_h^{n}\),
\begin{subequations}
\label{eq:discrete-ns}
\begin{align}
    \label{eq:discrete-ns-momentum}
     &m_h^{n}\bigl(\bu_h^{n+1}/\Delta t, \bv_h\bigr) + c_h^{n}(\bu_h^{n};\, \bu_h^{n+1}, \bv_h) + a_h^{n}(\bu_h^{n+1}, \bv_h)
        + b_h^{n}(p_h^{n+1}, \bv_h) + g_{u,h}^{n}(\bu_h^{n+1}, \bv_h) \nonumber \\
     &\qquad = l_h^{n}(\bv_h, 0) + \bigl(f_\Gamma, \langle \bv_h \rangle \cdot \bn \bigr)_{\Gamma^n} + m_h^{n}\bigl( \bu_h^{n}/\Delta t, \bv_h\bigr), \\
    \label{eq:discrete-ns-mass}
     &b_h^{n}(q_h, \bu_h^{n+1}) - g_{p,h}^{n}(p_h^{n+1}, q_h) = l_h^{n}(\bnull, q_h).
\end{align}
\end{subequations}
The forms in~\eqref{eq:discrete-ns} are
\begin{align}
    m_h^{n}(\bu_h, \bv_h) &= (\rho \bu_h, \bv_h)_{\Omega^n}, \\
    c_h^{n}(\bw_h;\, \bu_h, \bv_h) &= \bigl(\rho (\bw_h \cdot \nabla)\bu_h, \bv_h\bigr)_{\Omega^n}, \\
    a_h^{n}(\bu_h, \bv_h) &= \bigl(2\mu\, \varepsilon(\bu_h), \varepsilon(\bv_h)\bigr)_{\Omega^n}
        - \bigl(\{2\mu\, \varepsilon(\bu_h) \bn\}, [\bv_h]\bigr)_{\Gamma^n} \nonumber  - \bigl([\bu_h], \{2\mu\, \varepsilon(\bv_h) \bn\}\bigr)_{\Gamma^n}  \\
        &\quad + \gamma_{\Gamma}\bigl(\tfrac{\{\mu\}}{h_T}[\bu_h], [\bv_h]\bigr)_{\Gamma^n} \nonumber
        - \bigl(2\mu\, \varepsilon(\bu_h) \bn, \bv_h\bigr)_{\partial\Omega_D}
        - \bigl(\bu_h, 2\mu\, \varepsilon(\bv_h) \bn\bigr)_{\partial\Omega_D}\\
        &\quad + \gamma_D\bigl(\tfrac{\mu}{h_T}\bu_h, \bv_h\bigr)_{\partial\Omega_D} \nonumber
        - \bigl(\bn \cdot 2\mu\, \varepsilon(\bu_h) \bn, \bv_h \cdot \bn\bigr)_{\partial\Omega_S}\\
        &\quad - \bigl(\bu_h \cdot \bn, \bn \cdot 2\mu\, \varepsilon(\bv_h) \bn\bigr)_{\partial\Omega_S}
        + \gamma_S\bigl(\tfrac{\mu}{h_T}\bu_h \cdot \bn, \bv_h \cdot \bn\bigr)_{\partial\Omega_S},\\
    b_h^{n}(p_h, \bv_h) &= -\bigl(p_h, \nabla \cdot \bv_h\bigr)_{\Omega^n}
        + \bigl(\{p_h\}, [\bv_h \cdot \bn]\bigr)_{\Gamma^n}
        + (p_h, \bv_h \cdot \bn)_{\partial\Omega_D \cup \partial\Omega_S}, \\
    l_h^{n}(\bv_h, q_h) &= (\bf, \bv_h)_{\Omega^n}
        - \bigl(\bg, 2\mu\, \varepsilon(\bv_h) \bn\bigr)_{\partial\Omega_D}
        + \gamma_D\bigl(\tfrac{\mu}{h_T}\bg, \bv_h\bigr)_{\partial\Omega_D}
        + (q_h, \bg \cdot \bn)_{\partial\Omega_D}.
\end{align}
The interface condition, the Dirichlet and the free-slip conditions are imposed by Nitsche's method, where \( \gamma_\Gamma, \gamma_D, \gamma_S\) are the corresponding parameters, which must be chosen large enough for coercivity. On the stress-free boundary \(\partial\Omega_N\) no boundary terms appear. 
If \(\partial\Omega_N = \emptyset\), the pressure is only determined up to a constant, and we fix it by imposing \((\mu^{-1} p_h^{n+1}, 1)_{\Omega^n} = 0\) with a scalar Lagrange multiplier. In the system above, \(f_\Gamma\) is assumed to be given to present the fluid problem on its own, while we will later solve for it monolithically together with the Navier--Stokes system. 
In the
weighted averages $\{\cdot\}$ and $\langle \cdot \rangle$ defined in \eqref{eq:jump-mean-def}, 
the harmonic weights from~\cite{BurmanZunino2006} are used:
\begin{align}
    \omega_1 = \frac{\mu_2}{\mu_1 + \mu_2}, \quad \omega_2 = \frac{\mu_1}{\mu_1 + \mu_2}.
\end{align}
In this work, the ghost penalty \(g^{k,n}_{h,i}\) is realized by the classical face-based version \cite{Burman2010,MassingLarsonLoggEtAl2013a},
\begin{align}
    \label{eq:ghost-penalty}
    g^{k,n}_{h,i}(v, w) =\sum_{F \in \cF^{g,n}_{h,i}} \sum_{j=1}^{k} h_F^{2j-1} \bigl( [\partial^j_{\bn_F} v], [\partial^j_{\bn_F} w] \bigr)_F,
\end{align}
where the superscript \(k\) refers to the polynomial degree of the
space the arguments belong to, \(\bn_F\) is a unit normal to the facet
\(F\), and \(\partial^j_{\bn_F}\) denotes the \(j\)-th derivative in
the direction \(\bn_F\). The facet size is \(h_F = \max(h_{T^+}, h_{T^-})\) for \(F = T^+ \cap T^-\). For the velocity and pressure we use
\begin{align}
    g_{u,h}^{n}(\bu_h,\bv_h) &= \gamma_u \bigl( \varphi_{F,1}\, g^{k+1,n}_{h,1}(\bu_{h,1},\bv_{h,1}) + \varphi_{F,2}\, g^{k+1,n}_{h,2}(\bu_{h,2},\bv_{h,2}) \bigr), \\
    g_{p,h}^{n}(p_h,q_h) &= \gamma_p \bigl( h_F^2 \varphi_{F,1}^{-1}\, g^{k,n}_{h,1}(p_{h,1},q_{h,1}) + h_F^2 \varphi_{F,2}^{-1}\, g^{k,n}_{h,2}(p_{h,2},q_{h,2}) \bigr),
\end{align}
with ghost penalty parameters \(\gamma_u, \gamma_p > 0\) and
\begin{align}
    \label{eq:varphi}
     \varphi_{F,i} &= (\mu_i + \rho_i h_F^2/\Delta t),
\end{align}
where coefficients depending on \(h_F\) are understood facet-wise, inside the sum over facets in \eqref{eq:ghost-penalty}.
We note that the exact choice of ghost penalty is not essential here,
see e.g.\ \cite{dePrenterVerhooselvanBrummelen2023} for alternatives. 

\subsection{Interface forces}
\label{sec:discrete-interface-forces}
The curvature and the bending force are both approximated in the finite element space
\begin{align}
    Y_h^{n} = X^{k+1,n}_{h,\delta},
\end{align}
defined on the active mesh \(\cT^n_{h,\delta}\).
On \(\Gamma^n\) we use the discrete counterpart of \eqref{eq:form-a-gamma},
\begin{align}
    \label{eq:form-a-gamma-h}
    a_{\Gamma,h}^{n}(\kappa_h, \psi_h) := \bigl(\gradG \kappa_h, \gradG \psi_h\bigr)_{\Gamma^n} - \bigl(\kappa_h\, |\bW^n_h|^2, \psi_h\bigr)_{\Gamma^n},
\end{align}
where \(\bW^n_h\) is the discrete Weingarten map computed in Section~\ref{sec:weingarten}.
Note that this and other bilinear forms used to 
compute the discrete curvature and bending force only invoke surface integrals of relevant quantities 
and their tangential gradients,
while their finite element representations
are defined on the whole band \(\cT^n_{h,\delta}\).
Consequently, as is common for CutFEM/TraceFEM discretizations for surface PDEs~\cite{BurmanHansboLarson2018,GrandeLehrenfeldReusken2018},
we also need to control their variation in the normal direction
to ensure that we arrive at a well-posed and well-conditioned discretization problem.
For this we employ the normal gradient stabilization
from~\cite{BurmanHansboLarson2018,GrandeLehrenfeldReusken2018}, which
for a collection of elements \(\cT\) is defined as
\begin{align}
    \label{eq:stab-normal-derivative}
    s_{\cT}(v, w) := \bigl( \bn \cdot \nabla v,\, \bn \cdot \nabla w \bigr)_{\cT},
\end{align}
with \(\bn\) being the extended normal computed from the level set function on the whole band.
For the curvature and the bending force we set
\begin{align}
    \label{eq:stab-curvature}
    s_{\kappa,h}^{n}(v, w) = \gamma_\kappa \sum_{T \in \cT^n_{h,\delta}} h_T \bigl( \bn \cdot \nabla v,\, \bn \cdot \nabla w \bigr)_{T},
\end{align}
with a stabilization parameter \(\gamma_\kappa > 0\).
The stabilization \eqref{eq:stab-curvature} enforces \(\partial_\bn \kappa_h \approx 0\) on the band, i.e.\ \(\kappa_h\) is approximately constant in the normal direction.
Hence \(\kappa_h\) plays the role of the extension \(\kappa^e\) in \eqref{eq:normal-time-derivative}, and the normal time derivative reduces to the ordinary time derivative of \(\kappa_h\).
Approximating the latter by a backward Euler step gives
\begin{align}
    \partial_t^{\circ} \kappa \approx \partial_t \kappa_h \approx \frac{\kappa_h^{n+1} - \kappa_h^{n}}{\Delta t}
    \quad \text{on } \Gamma^n.
\end{align}
The discrete weak formulations of the curvature evolution equation and of the bending force then read:
find \(\kappa_h^{n+1} \in Y_h^{n}\) and \(f^{n+1}_{\text{bend},h} \in Y_h^{n}\) such that for all
\(\psi_h, \chi_h \in Y_h^{n}\),
\begin{subequations}
\label{eq:discrete-curvature-bending}
\begin{align}
    \label{eq:discrete-curvature-evolution}
      \frac{1}{\Delta t} (\kappa_h^{n+1}, \psi_h)_{\Gamma^n} + a_{\Gamma,h}^{n}(V^{n+1}_{\bn,h}, \psi_h) +  \frac{1}{\Delta t} s_{\kappa,h}^{n}(\kappa_h^{n+1},\psi_h) &=   \frac{1}{\Delta t}(\kappa_h^{n}, \psi_h)_{\Gamma^n}, \\
    \label{eq:discrete-bending-force}
    (f^{n+1}_{\text{bend},h}, \chi_h)_{\Gamma^n} - K_b a_{\Gamma,h}^{n}(\kappa_h^{n+1}, \chi_h) - \frac{K_b}{2} (\kappa_h^{n+1}(\kappa_h^{n})^2,  \chi_h)_{\Gamma^n} + s_{\kappa,h}^{n}(f^{n+1}_{\text{bend},h}, \chi_h) &= 0,
\end{align}
\end{subequations}
where \(V^{n+1}_{\bn,h}\) is the discrete normal velocity, given by the Willmore velocity for pure Willmore flow as described in \eqref{eq:willmore-weak}, or by \(\langle \bu^{n+1}_h \rangle \cdot \bn\) in the coupled case.
In the latter, since \(\bu_h\) is double-valued on \(\Gamma^n\), we use the weighted average \(\langle \cdot \rangle\), with which the interface force is also tested in \eqref{eq:discrete-ns-momentum}; the curvature is thus transported by the same interface velocity through which the bending force does work on the fluid.
The surface gradient of \(\langle \bu^{n+1}_h \rangle \cdot \bn\) is evaluated by the product rule, 
\begin{align}
    \label{eq:grad-normal-velocity}
    \gradG \bigl(\langle \bu_h \rangle \cdot \bn\bigr)
    := \bigl(\gradG \langle \bu_h \rangle\bigr)^{\!\top} \bn
     + \bP\, \bW^n_h\, \langle \bu_h \rangle,
\end{align}
where the derivative of the normal is replaced by the discrete Weingarten map, which will be discussed in Section \ref{sec:weingarten}.
The cubic term \(\kappa^3\) is treated semi-implicitly
and approximated by  \(\kappa^3\approx \kappa_h^{n+1} (\kappa_h^{n})^2\),
and the stabilization \(s_{\kappa,h}^{n}\) is added to both the curvature evolution equation \eqref{eq:discrete-curvature-evolution} and the bending force equation \eqref{eq:discrete-bending-force}.

The curvature \(\kappa^{n}_h\) can either be taken from the previous time step or computed by solving for the stabilized mean curvature vector of the surface \(\Gamma^n\):
find \(\bH_h^{n} \in [X^{k+1,n}_{h,\Gamma}]^d\) such that for all \(\bpsi_h \in [X^{k+1,n}_{h,\Gamma}]^d\),
\begin{align}
    \label{eq:discrete-curvature-vector}
    (\bH_h^{n}, \bpsi_h)_{\Gamma^n} + s_{\bH,h}^{n}(\bH_h^{n}, \bpsi_h)
        &= -(\gradG \mathrm{id}_{\Gamma^n}, \gradG \bpsi_h)_{\Gamma^n},
\end{align}
and setting \(\kappa_h^n = \bH_h^n \cdot \bn\).
For stabilization here we use the higher-order stabilization proposed in~\cite{LarsonZahedi2020},
\begin{align}
    \label{eq:stab-larson-zahedi}
    s_{\bH,h}^{n}(\bv,\bw) = \sum_{j=1}^{k+1} c_{F,j} \sum_{F \in \cF(\cT^n_{h,\Gamma})} \bigl( h_F^{2(j-1)} [\partial^j_{\bn_F} \bv], [\partial^j_{\bn_F} \bw] \bigr)_{F} + \sum_{j=1}^{k+1} c_{\Gamma,j}\, \bigl( h_T^{2(j-1)}\, \partial^j_{\bn} \bv, \partial^j_{\bn} \bw \bigr)_{\Gamma^n},
\end{align}
with constants \(c_{F,j}, c_{\Gamma,j} > 0\), where \(h_F\) and \(h_T\) are understood facet-wise and element-wise as in \eqref{eq:ghost-penalty}.

\subsection{Inextensibility multiplier for vesicles}
In the case of the local inextensibility constraint, the discrete space for the corresponding 
multiplier is defined on the elements intersected by the interface, 
\begin{align}
    M^{n}_h = X^{k,n}_{h,\Gamma},
\end{align}
where we use a Taylor--Hood-type pair for the multiplier and the velocity combined with
the discrete counterpart of \eqref{eq:form-b-gamma},
\begin{align}
    \label{eq:form-b-gamma-h}
    b_{\Gamma,h}^{n}(p_{\Gamma,h}, \bv_h) := -\bigl(p_{\Gamma,h},\, \gradG \cdot \bv_h\bigr)_{\Gamma^n}.
\end{align}
The multiplier plays the role of a surface pressure, and its stabilization uses the normal gradient \eqref{eq:stab-normal-derivative} on the cut elements \(\cT^n_{h,\Gamma}\), scaled with \(\varphi^{-1}\) as the pressure ghost penalty,
\begin{align}
    \label{eq:stab-multiplier}
    s_{\lambda,h}^{n}(v, w) = \gamma_\lambda\, \bigl(\omega_1^2 \varphi_{T,2}^{-1} + \omega_2^2 \varphi_{T,1}^{-1}\bigr)\, s_{\cT^n_{h,\Gamma}}(v, w),
\end{align}
where \(\gamma_\lambda > 0\) is the stabilization parameter, and \(\varphi_{T,i} = \mu_i + \rho_i h_T^2/\Delta t\) is the element-wise counterpart of \eqref{eq:varphi}, understood element-wise inside the integral over \(\cT^n_{h,\Gamma}\).
Compared to the curvature stabilization \eqref{eq:stab-curvature}, the factor \(h_T\) is dropped, since the multiplier is tested against the trace of the bulk velocity on \(\Gamma^n\). 
We also use the weighted average for the velocity, matching the interface-force term and the Nitsche weighting. The multiplier enters the momentum equation of \eqref{eq:discrete-ns} through the term \(b_{\Gamma,h}^{n}(p^{n+1}_{\Gamma,h}, \langle \bv_h \rangle)\), and the constraint reads:
find \(p^{n+1}_{\Gamma,h} \in M^n_h\) such that for all \(q_{\Gamma, h} \in M^n_h\),
\begin{align}
    \label{eq:inextensibility-discrete}
    b_{\Gamma,h}^{n}(q_{\Gamma, h}, \langle \bu_h^{n+1} \rangle) - s_{\lambda,h}^{n}(p^{n+1}_{\Gamma,h}, q_{\Gamma, h}) = 0.
\end{align}

\subsection{Weingarten map}
\label{sec:weingarten}
The curvature evolution equations require, through the form
\(a_{\Gamma,h}^{n}\) in \eqref{eq:form-a-gamma-h}, a sufficiently smooth
and accurate approximation of the Weingarten map \(\gradG \bn\).
Simply differentiating the discrete normal \(\bn\) yields a discontinuous
approximation of insufficient accuracy for the intended usage~\cite{BarrettGarckeNurnberg2020}.
Instead, we use a recovery procedure on a band of elements around the interface,
\begin{align}
    \cT^n_{h,L} = \cT^n_h(-\delta_L, \delta_L), \qquad \delta_L = c_L\, h_0 2^{-\ell_{\max}},
\end{align}
with \(c_L > 0\).
 On this band we use the space of symmetric tensor fields
\begin{align}
    \bbS^n_h = [X^{k+1,n}_{h,L}]^{d\times d}_{\mathrm{sym}}, \qquad X^{k+1,n}_{h,L} = X^{k+1}_h(\cT^{n}_{h,L}),
\end{align}
and compute the Weingarten map by first recovering the Hessian of the level set function \(\phi^n_h\) as its \(L^2\) projection onto \(\bbS^n_h\), with the Hessian integrated by parts once, similar to \cite{PicassoAlauzetBorouchaki2011,LakkisPryer2011}. This gives the weak formulation:
find \(\bS^n_h \in \bbS^n_h\) such that for all \(\bPsi_h\in\bbS^n_h\),
\begin{align}
  ( \bS^n_h ,\bPsi_h)_{\Omega^n_L}
  \;=\;
  - ( \nabla\phi^n_h , (\nabla\!\cdot\bPsi_h))_{\Omega^n_L}
  \;+\;
  ( \nabla\phi^n_h , (\bPsi_h\,\bn))_{\partial\Omega^n_L},
\end{align}
where \(\Omega^n_L = \bigcup_{T \in \cT^n_{h,L}} T\).
In our numerical experiments, we observe that the boundary term reduces the accuracy of the recovery in the elements adjacent to \(\partial\Omega^n_L\). The width \(\delta_L\) is therefore chosen so that the cut elements, where \(\bW^n_h\) is evaluated, are separated from \(\partial\Omega^n_L\) by at least one layer of elements. 
Replacing the Hessian \(\nabla\nabla\phi\) in \eqref{eq:weingarten-level-set} by its recovery \(\bS^n_h\), we then compute the Weingarten map as
\begin{align}
    \bW^n_h = \frac{1}{|\nabla \phi^n_h|}\, \bP\,\bS^n_h\, \bP,
\end{align}
which is symmetric by construction.

\subsection{Interface transport}
\label{sec:transport}
The transport equation \eqref{eq:level-set-transport} is discretized in a standard fashion, see~\cite{ClausKerfriden2019} and~\cite[Section~7.2]{GrossReusken2011}, combining a Crank--Nicolson scheme in time with a streamline upwind Petrov--Galerkin (SUPG) stabilization in space. The resulting discrete weak problem is to seek \(\phi^{n+1}_h \in X_{h}^{k+1,n}\) such that for all \(\vartheta_h \in X_{h}^{k+1,n}\),
\begin{align}
    \label{eq:level-set-discrete}
    & \Bigl(\frac{\phi^{n+1}_h}{\Delta t} + \frac{1}{2} \bu^{n+1}_h \cdot \nabla \phi^{n+1}_h,\ \vartheta_h + \tau_{SD}\, \bu^{n+1}_h \cdot \nabla\vartheta_h\Bigr)_{\Omega^n} 
     = \Bigl(\frac{\phi^{n}_h}{\Delta t} - \frac{1}{2} \bu^{n}_h \cdot \nabla \phi^{n}_h,\ \vartheta_h + \tau_{SD}\, \bu^{n+1}_h \cdot \nabla\vartheta_h\Bigr)_{\Omega^n},
\end{align}
with the SUPG parameter
\begin{align}
    \tau_{SD} = 2 \Biggl( \frac{1}{\Delta t^2} + \frac{|\bu^{n+1}_h|^2}{h_T^2} \Biggr)^{-1/2}.
\end{align}
To keep the level set close to a signed distance function, reinitialization is typically needed after
a number of time steps have been performed. 
There are several methods in the literature, for instance Hamilton--Jacobi-based reinitialization \cite{SussmanSmerekaOsher1994} and fast marching schemes \cite{Sethian1996}. We use the higher-order closest point projection algorithm from \cite{Saye2014}, which takes as input the values of a level set function \(\phi_h\) with zero set \(\Gamma_h\) at the nodes of the degree \(k+1\) space on the uniform refinement of \(\widetilde{\cT}_h\) to level \(\ell_{\max}\). These values are interpolated by a cubic polynomial on each cell, and we write \(\mathrm{cp}_{\Gamma_h}(x)\) for the closest point on the zero set of this interpolant to a point \(x\). The level set is
then replaced by the function in \(X^{k+1,n}_h\) whose value at each interpolation node \(x_j\) of \(\widetilde{\cT}^n_h\) is the signed distance \(\pm |x_j -\mathrm{cp}_{\Gamma_h}(x_j)|\), with the sign of \(\phi_h(x_j)\). In Algorithm~\ref{alg:timestep}, this is applied to \(\phi_h^{n+1}\) after the transport step.
No boundary condition is imposed on the level set function at the inflow boundary. Since the interface remains away from \(\partial\Omega\) and the level set function is regularly reinitialized from \(\Gamma_h\), its values near the inlet do not influence the evolution of the interface.
We advect the level set on the whole \(\Omega\), and remark that this
could be restricted to a narrow band around the interface
\cite{OlshanskiiReuskenSchwering2025}. Since the interface-driven
refinement already concentrates most mesh elements in what would
constitute the narrow band, and since the cost of the Navier--Stokes
solve clearly dominates the total computation time, we expect only modest
savings from a narrow-band restriction and leave it for future work.

\subsection{Fully discrete problems and solution algorithm}
\label{sec:full-discrete-system}
Collecting the discrete Navier--Stokes system \eqref{eq:discrete-ns}, the curvature evolution and bending force equations \eqref{eq:discrete-curvature-evolution}--\eqref{eq:discrete-bending-force}, and the inextensibility constraint \eqref{eq:inextensibility-discrete}, the fully discrete vesicle problem is solved as a single linear block system in each time step. The unknowns at step \(n+1\) are computed on the geometry of step \(n\), so that \(\Omega^n\) and \(\Gamma^n\) are frozen during the solve and then moved by the level set transport of Section~\ref{sec:transport}. The complete time loop is summarized in Algorithm~\ref{alg:timestep}. In the algorithm, \(\cN_\phi, \cN_\kappa \subset \{0, \dots, N-1\}\) are the sets of time steps at which the level set is reinitialized and the curvature is recomputed, respectively, and \(\cN_\kappa = \emptyset\) when no curvature reset is used.
With \(V^{n+1}_{\bn,h} = \langle \bu_h^{n+1} \rangle \cdot \bn\) the vesicle problem reads: find
\((\bu^{n+1}_h, p^{n+1}_h, p^{n+1}_{\Gamma,h}, \kappa^{n+1}_h, f_{\text{bend},h}^{n+1}) \in \bV_h^{n} \times Q_h^{n} \times M_h^{n} \times Y_h^{n} \times Y_h^{n}\)
such that for all
\((\bv_h, q_h, q_{\Gamma, h}, \psi_h, \chi_h) \in \bV_h^{n} \times Q_h^{n} \times M_h^{n} \times Y_h^{n} \times Y_h^{n}\),
\begin{subequations}
\label{eq:full-discrete-system}
\begin{align}
    \label{eq:fds-momentum}
    & m_h^{n}\bigl(\bu_h^{n+1}/\Delta t, \bv_h\bigr) + c_h^{n}(\bu_h^{n};\, \bu_h^{n+1}, \bv_h) + a_h^{n}(\bu_h^{n+1}, \bv_h)
        + b_h^{n}(p_h^{n+1}, \bv_h) + g_{u,h}^{n}(\bu_h^{n+1}, \bv_h) \nonumber \\
    & \qquad + b_{\Gamma,h}^{n}(p^{n+1}_{\Gamma,h}, \langle \bv_h \rangle)
        - \bigl(f^{n+1}_{\text{bend},h}, \langle \bv_h \rangle \cdot \bn\bigr)_{\Gamma^n}
        = l_h^{n}(\bv_h, 0) + m_h^{n}\bigl(\bu_h^{n}/\Delta t, \bv_h\bigr), \\
    \label{eq:fds-mass}
    & b_h^{n}(q_h, \bu_h^{n+1}) - g_{p,h}^{n}(p_h^{n+1}, q_h) = l_h^{n}(\bnull, q_h), \\
    \label{eq:fds-inext}
    & b_{\Gamma,h}^{n}(q_{\Gamma, h}, \langle \bu_h^{n+1} \rangle) - s_{\lambda,h}^{n}(p^{n+1}_{\Gamma,h}, q_{\Gamma, h}) = 0, \\
    \label{eq:fds-curvature}
    & \tfrac{1}{\Delta t} (\kappa_h^{n+1}, \psi_h)_{\Gamma^n} + a_{\Gamma,h}^{n}(\langle \bu_h^{n+1} \rangle \cdot \bn, \psi_h) + \tfrac{1}{\Delta t} s_{\kappa,h}^{n}(\kappa_h^{n+1}, \psi_h) = \tfrac{1}{\Delta t}(\kappa_h^{n}, \psi_h)_{\Gamma^n}, \\
    \label{eq:fds-bending}
    & (f^{n+1}_{\text{bend},h}, \chi_h)_{\Gamma^n} - K_b a_{\Gamma,h}^{n}(\kappa_h^{n+1}, \chi_h) - \tfrac{K_b}{2} \bigl(\kappa_h^{n+1}(\kappa_h^{n})^2, \chi_h\bigr)_{\Gamma^n} + s_{\kappa,h}^{n}(f^{n+1}_{\text{bend},h}, \chi_h) = 0.
\end{align}
\end{subequations}

For two-phase flow with surface tension, the inextensibility constraint \eqref{eq:fds-inext} and the bending force equation \eqref{eq:fds-bending} are dropped from \eqref{eq:full-discrete-system}.
In equation \eqref{eq:fds-momentum}, the multiplier term \(b_{\Gamma,h}^{n}(p^{n+1}_{\Gamma,h}, \langle \bv_h \rangle)\) is dropped as well, and \(f^{n+1}_{\text{bend},h}\) is replaced by \(\sigma \kappa^{n+1}_h\).
If we are only interested in computing Willmore flow,
 the fluid velocity is replaced by
 the normal velocity \(V^{n+1}_{\bn,h}\)
 as the unknown, and the bending force is proportional to the velocity itself, as in the continuous system of Section~\ref{ssec:con_interface_forces}: find
\((V^{n+1}_{\bn,h}, \kappa^{n+1}_h) \in Y_h^{n} \times Y_h^{n}\)
such that for all
\((\chi_h, \psi_h) \in Y_h^{n} \times Y_h^{n}\),
\begin{subequations}
\label{eq:full-discrete-willmore}
\begin{align}
    \frac{1}{\Delta t} (\kappa_h^{n+1}, \psi_h)_{\Gamma^n} + a_{\Gamma,h}^{n}(V^{n+1}_{\bn,h}, \psi_h) + \frac{1}{\Delta t} s_{\kappa,h}^{n}(\kappa_h^{n+1}, \psi_h) &= \frac{1}{\Delta t}(\kappa_h^{n}, \psi_h)_{\Gamma^n}, \\
    (V^{n+1}_{\bn,h}, \chi_h)_{\Gamma^n} - a_{\Gamma,h}^{n}(\kappa_h^{n+1}, \chi_h) - \frac{1}{2} \bigl(\kappa_h^{n+1}(\kappa_h^{n})^2, \chi_h\bigr)_{\Gamma^n} + s_{\kappa,h}^{n}(V^{n+1}_{\bn,h}, \chi_h) &= 0.
\end{align}
\end{subequations}
Our method defines the level set on the whole background mesh, while the velocity from the Willmore flow is defined only on the band. We extend \(V^{n+1}_{\bn,h}\) in the normal direction with the closest point projection defined in Section~\ref{sec:transport}. For each node \(x_j\) of \([X^{k+1,n}_h]^d\) we compute
the closest point \(y_j = \mathrm{cp}_{\Gamma^n}(x_j)\)
and set
\begin{align}
    \bu^{n+1}_{\mathrm{ext}}(x_j) = V^{n+1}_{\bn,h}(y_j)\, \bn(y_j).
\end{align}
The extended velocities \(\bu^{n}_{\mathrm{ext}}\) and \(\bu^{n+1}_{\mathrm{ext}}\) replace \(\bu^{n}_h\) and \(\bu^{n+1}_h\) in the level set transport \eqref{eq:level-set-discrete}. In the first time step there is no previous velocity, and we set \(\bu^{0}_{\mathrm{ext}} = \bu^{1}_{\mathrm{ext}}\).

\begin{algorithm}[t]
\caption{Solution algorithm.}
\label{alg:timestep}
\begin{algorithmic}[1]
\Require $\phi^0$, $\kappa^0_h$ if given, and $\bu^0_h$ for the problems with fluid.
\State Refine $\widetilde{\cT}_h$ toward the interface, using the interpolant of \(\phi^0\) on each intermediate mesh (Section~\ref{sec:mesh}).
\State Interpolate \(\phi^0\) into \(X^{k+1,0}_h\) on the refined mesh to obtain \(\phi^0_h\), and reinitialize \(\phi^0_h\) if required.
\For{$n = 0, 1, \dots, N-1$}
  \State Adapt the mesh to $\phi^n_h$ to obtain $\widetilde{\cT}^n_h$ (Section~\ref{sec:mesh}).
  \State Transfer $\phi^n_h$ and the unknowns of the previous step onto $\widetilde{\cT}^n_h$ (Section~\ref{sec:cut-fem-spaces}).
  \State Build $\Gamma^n$, $\Omega^n_i$, the active meshes and the facet sets from $\phi^n_h$ (Section~\ref{sec:mesh}).
  \State Compute the Weingarten map $\bW^n_h$ (Section~\ref{sec:weingarten}).
  \If{$n \in \cN_\kappa$, or $n = 0$ and $\kappa^0_h$ is not given}
    \State Recompute $\kappa^n_h$ from \eqref{eq:discrete-curvature-vector}.
  \EndIf
  \State Solve \eqref{eq:full-discrete-system}, or \eqref{eq:full-discrete-willmore} for Willmore flow.
  \If{Willmore flow}
    \State Compute the extended velocity $\bu^{n+1}_{\mathrm{ext}}$ from $V^{n+1}_{\bn,h}$ (Section~\ref{sec:full-discrete-system}).
  \EndIf
  \State Advect $\phi^n_h \to \phi^{n+1}_h$ by \eqref{eq:level-set-discrete}.
  \If{$n \in \cN_\phi$}
    \State Reinitialize $\phi^{n+1}_h$ to a signed distance function (Section~\ref{sec:transport}).
  \EndIf
\EndFor
\end{algorithmic}
\end{algorithm}

\section{Numerical examples}
\label{sec:examples}
In this section, we first compare the two-phase solver and the interface-driven refinement against benchmark values, and then test the solver for pure Willmore flow. Next, we run experiments for the coupled vesicle solver with shear flow and parabolic flow in 2D, and finally we present a simulation of a vesicle in 3D. 

All simulations are performed with the finite element library
\texttt{Gridap.jl}~\cite{BadiaVerdugo2020,VerdugoBadia2022}, written in Julia,
and its extension packages \texttt{GridapEmbedded.jl}, \texttt{GridapP4est.jl},
\texttt{GridapDistributed.jl}~\cite{BadiaMartinVerdugo2022} and
\texttt{GridapPETSc.jl}. \texttt{GridapEmbedded.jl} provides the cut finite
element discretization. Through the C++ library \texttt{algoim}~\cite{algoim}
and its Julia wrapper~\cite{algoimwrapper}, it computes quadrature rules on
domains implicitly defined by multivariate polynomials~\cite{Saye2022} and
closest point projections onto implicit surfaces~\cite{Saye2014}. The adaptive
octree meshes of Section~\ref{sec:mesh} are generated by
\texttt{GridapP4est.jl}, which uses \texttt{p4est}~\cite{BursteddeWilcoxGhattas2011}
for refinement, coarsening and 2:1 balancing, and
\texttt{GridapDistributed.jl} handles the distributed-memory parallelization. The coupled linear systems are solved with GMRES (relative tolerance
$10^{-10}$), right-preconditioned by the block low-rank factorization of
MUMPS~\cite{MUMPS:1,MUMPS:2} with threshold $10^{-6}$, accessed
through PETSc~\cite{petsc-web-page,petsc-user-ref,petsc-efficient} via
the Julia module
\texttt{GridapPETSc.jl}. For a representative time step of the
three-dimensional simulation in Section \ref{sec:Vesicle3D}, the solution agrees with that of a full-rank
factorization to a relative difference below $2\cdot10^{-9}$. The level set
advection and the Hessian recovery are solved with Jacobi-preconditioned GMRES
and CG, respectively, to a relative tolerance of $10^{-12}$.

Unless stated otherwise, the following discretization parameters are used. We use \(k = 1\), so that the velocity, the curvature, the bending force and the level set are approximated with \(\bbQ^2\) elements, and the pressure and the inextensibility multiplier with \(\bbQ^1\) elements. We write \(h = h_0 2^{-\ell_{\max}}\) for the size of the finest elements. The width of the active-mesh band is \(\delta = c_\delta U_\infty \Delta t\) with \(c_\delta = 1.5\), where \(U_\infty\) is an estimate of the maximal velocity. The Weingarten band uses \(c_L = 2\), and the refinement width is \(\delta_r = \max(\delta, c_L h)\). For Willmore flow, the estimate \(U_\infty\) is updated during the simulation. The Nitsche parameters are \(\gamma_\Gamma = \gamma_D = \gamma_S = 40\). The ghost penalty parameters are \(\gamma_u = 0.1\) and \(\gamma_p = 0.1\), and the stabilization parameters for the curvature and the multiplier are \(\gamma_\kappa = 0.1\) and \(\gamma_\lambda = 0.1\). The constants in the stabilization \eqref{eq:stab-larson-zahedi} of the curvature vector are \(c_{F,j} = c_{\Gamma,j} = 10^{-3}\) for \(j = 1, 2\). The level set is reinitialized every fifth time step. 

\subsection{Rising bubble with interface-driven mesh refinement}
\begin{figure}[htbp]
\centering
\begin{minipage}[c]{0.33\textwidth}
  (a) mesh and \(|\bu|\) at \(t=3\)\\[2pt]
  \includegraphics[width=\linewidth,trim=90 39 180 7,clip]{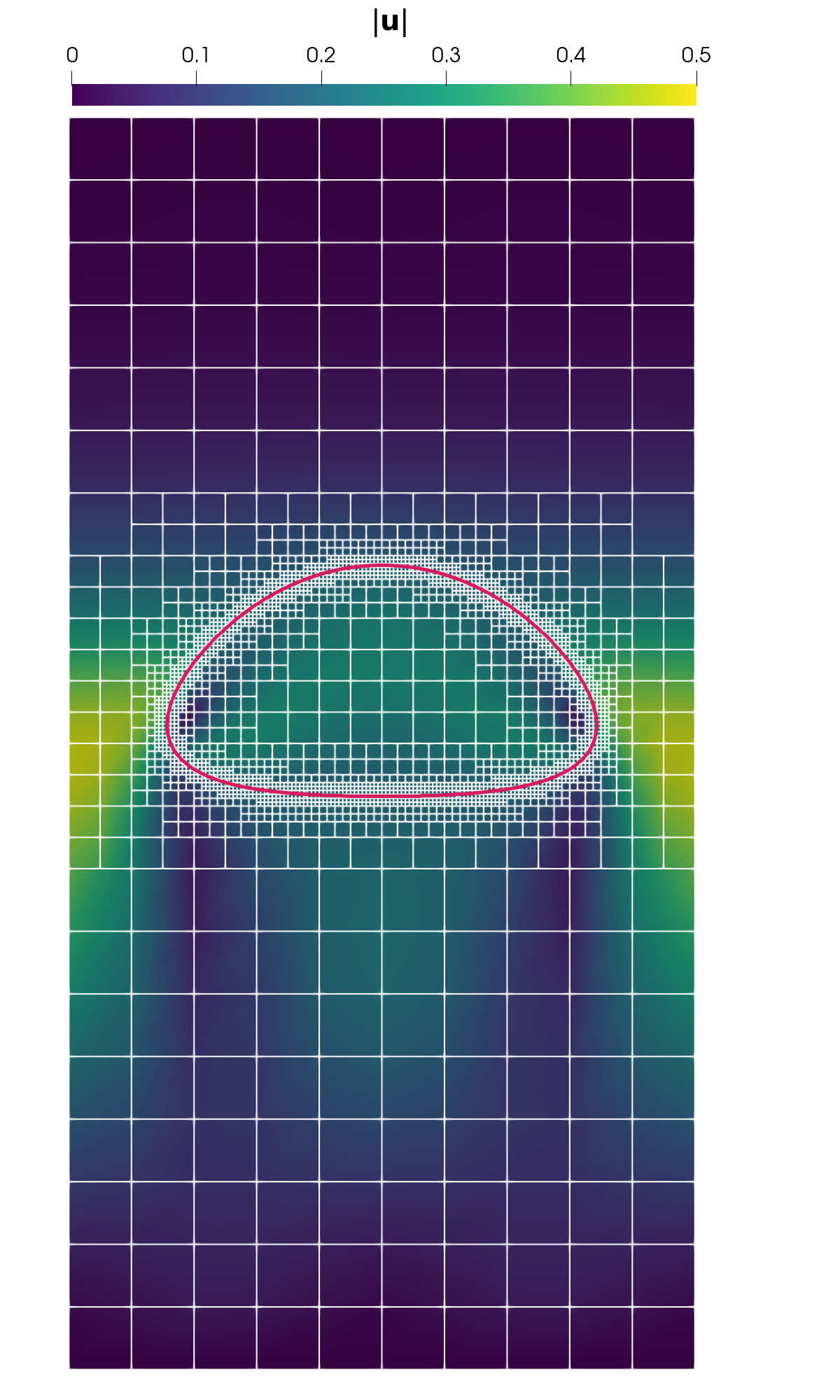}
\end{minipage}\hfill
\begin{minipage}[c]{0.65\textwidth}
  \centering
  \includegraphics{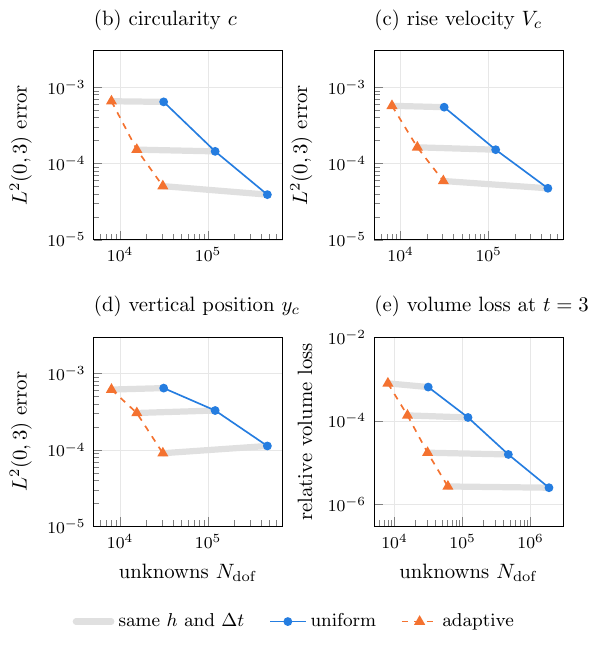}
\end{minipage}
\caption{(a) Adaptive mesh with \(\ell_{\max}=4\) and velocity magnitude \(|\bu|\) at \(t=3\).
(b--e) Errors against the time-averaged number of unknowns \(N_{\mathrm{dof}}\):
(b--d) \(L^2(0,3)\) difference from the uniform \(h=1/320\) solution, shown for all but the finest run of
each family; (e) relative volume loss at \(t=3\).}
\label{fig:accuracy}
\end{figure}

We validate the two-phase solver, in which the curvature is given by the curvature evolution equation~\eqref{eq:fds-curvature}, on the first test case of the rising bubble benchmark of Hysing et al.~\cite{HysingTurekKuzmin2009}, and use the same case to compare the interface-driven refinement of Section~\ref{sec:mesh} with uniform meshes. The domain is \(\Omega = (0,1)\times(0,2)\) and the initial interface is a circle with radius \(0.25\) centered at \((0.5,0.5)\). The fluid parameters are \(\rho_1 = 100\), \(\rho_2 = 1000\), \(\mu_1 = 1\), \(\mu_2 = 10\) and \(\sigma = 24.5\), with the gravity force \(\boldsymbol f = \rho\,(0, -0.98)\). On the top and bottom walls the no-slip condition is imposed, while the left and right walls have free-slip conditions. The fluid is initially at rest, and the simulation runs to \(T=3\). Space and time are refined together, \(\Delta t = 0.08\,h\). The uniform meshes have \(h=1/40,1/80,1/160,1/320\). The adaptive meshes start from \(h_0=0.1\) and are refined toward the interface up to level \(\ell_{\max}=2,3,4,5\), so that the cells at the interface have the same size \(h=h_0 2^{-\ell_{\max}}\) as the corresponding uniform mesh; they use the same \(\Delta t\) as that mesh. The adaptive mesh for \(\ell_{\max}=4\) at \(t=3\) is shown in Figure~\ref{fig:accuracy}(a). The curvature is recomputed from \eqref{eq:discrete-curvature-vector} at \(t = 0.5, 1, 1.5, 2, 2.5\), that is, \(\cN_\kappa\) in Algorithm~\ref{alg:timestep} contains the corresponding time steps.

As in~\cite{HysingTurekKuzmin2009}, we measure the circularity \(c = 2\sqrt{\pi|\Omega_1|}/|\Gamma|\), which is the perimeter of a circle with the same area as the bubble divided by the perimeter of the bubble, the rise velocity \(V_c = |\Omega_1|^{-1}\int_{\Omega_1} \bu\cdot\boldsymbol e_y\) and the vertical position of the center of mass \(y_c = |\Omega_1|^{-1}\int_{\Omega_1} y\), where \(\boldsymbol e_y = (0,1)\) and \(y\) is the vertical coordinate. The benchmark quantities are the minimum circularity \(c_{\min}\), the maximum rise velocity \(V_{c,\max}\) and the final position \(y_c(3)\). We take the uniform solution with \(h=1/320\) as the reference solution \(\xi_{\mathrm{ref}}\), and compare the time series \(\xi\in\{c,V_c,y_c\}\) in the norm
\[
  \|\xi_h-\xi_{\mathrm{ref}}\|_{L^2(0,3)}=\Big(\Delta t\sum_{n=1}^{N} |\xi_h(t^n)-\xi_{\mathrm{ref}}(t^n)|^2\Big)^{1/2}.
\]
We also report the relative volume loss \(\big||\Omega_1^N|-|\Omega_1^0|\big|/|\Omega_1^0|\), where \(t^N = T\).

\begin{figure}[htbp]
\centering
\includegraphics{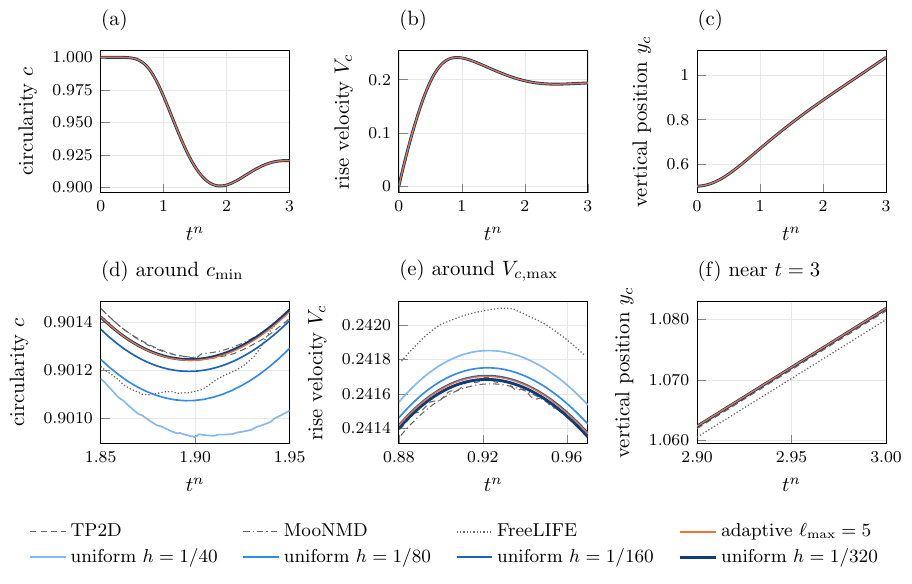}
\caption{Circularity \(c\), rise velocity \(V_c\) and vertical position \(y_c\) of the center of mass for the uniform mesh with \(h=1/320\) and the adaptive mesh with
\(\ell_{\max}=5\), with the benchmark solutions of~\cite{HysingTurekKuzmin2009}: (a--c) over the whole interval,
(d--f) enlarged around \(c_{\min}\), \(V_{c,\max}\) and \(t=3\); (d,~e) also show the coarser uniform runs.}
\label{fig:curves}
\end{figure}

Hysing et al.~\cite{HysingTurekKuzmin2009} give benchmark solutions computed with the three codes TP2D, FreeLIFE and MooNMD. For \(h \leqslant 1/80\), that is \(\ell_{\max} \geqslant 3\) on the adaptive meshes, our values of \(c_{\min}\), \(V_{c,\max}\) and \(y_c(3)\), rounded to four digits, lie within the range of the values of these three codes, see Table~\ref{tab:benchmark}. Figure~\ref{fig:curves} compares the whole time series. TP2D and MooNMD agree much better with each other than with FreeLIFE, see Figure~\ref{fig:curves}(d--f). For \(h \leqslant 1/160\), our curves differ from TP2D and MooNMD by at most \(1.5\) times the difference between these two codes, measured in \(L^2(0,3)\) for each of \(c\), \(V_c\) and \(y_c\).

\begin{table}[htbp]
\centering
\caption{Benchmark quantities on the uniform and adaptive meshes, and for the three codes in~\cite{HysingTurekKuzmin2009}, computed from their published time series. \(N_{\mathrm{dof}}\) is the number of unknowns averaged over the time steps, and \(t_{c_{\min}}\) and \(t_{V_{c,\max}}\) are the times at which \(c_{\min}\) and \(V_{c,\max}\) are attained.}
\label{tab:benchmark}
\begin{tabular}{llrccccc}
\toprule
\(h\) & mesh & \(N_{\mathrm{dof}}\) & \(c_{\min}\) & \(t_{c_{\min}}\) & \(V_{c,\max}\) & \(t_{V_{c,\max}}\) & \(y_c(3)\) \\
\midrule
\(1/40\) & uniform & 31\,254 & 0.90092 & 1.9000 & 0.24185 & 0.9220 & 1.08164 \\
\(1/40\) & \(\ell_{\max}=2\) & 7\,983 & 0.90093 & 1.9000 & 0.24187 & 0.9220 & 1.08171 \\
\addlinespace[2pt]
\(1/80\) & uniform & 120\,125 & 0.90107 & 1.8950 & 0.24175 & 0.9220 & 1.08157 \\
\(1/80\) & \(\ell_{\max}=3\) & 15\,491 & 0.90107 & 1.8950 & 0.24177 & 0.9220 & 1.08159 \\
\addlinespace[2pt]
\(1/160\) & uniform & 470\,656 & 0.90119 & 1.8970 & 0.24171 & 0.9220 & 1.08166 \\
\(1/160\) & \(\ell_{\max}=4\) & 30\,593 & 0.90119 & 1.8975 & 0.24172 & 0.9220 & 1.08168 \\
\addlinespace[2pt]
\(1/320\) & uniform & 1\,862\,899 & 0.90124 & 1.8973 & 0.24168 & 0.9217 & 1.08172 \\
\(1/320\) & \(\ell_{\max}=5\) & 60\,837 & 0.90124 & 1.8978 & 0.24170 & 0.9217 & 1.08174 \\
\midrule
\multicolumn{3}{l}{TP2D} & 0.90125 & 1.9041 & 0.24170 & 0.9213 & 1.08132 \\
\multicolumn{3}{l}{FreeLIFE} & 0.90110 & 1.8750 & 0.24210 & 0.9313 & 1.07987 \\
\multicolumn{3}{l}{MooNMD} & 0.90125 & 1.8999 & 0.24166 & 0.9239 & 1.08175 \\
\bottomrule
\end{tabular}
\end{table}

Figure~\ref{fig:accuracy}(b--e) shows the errors against the number of unknowns. From the uniform mesh with \(h=1/40\) to \(h=1/80\), the error in \(c\) decreases with an order of about two, the error in \(V_c\) with an order of about \(1.9\), and the error in \(y_c\) with an order of about one. The volume loss decreases with an order between \(2.4\) and \(3\) on both mesh families. For \(\ell_{\max}=2,3,4\) the errors on the adaptive meshes are comparable to those on the uniform mesh with the same \(h\), while the adaptive meshes use \(4\) to \(15\) times fewer unknowns. The gray bars in Figure~\ref{fig:accuracy} connect these pairs of runs.

\subsection{Willmore flow in 3D}
Next, we consider two experiments for Willmore flow: a prolate ellipsoid evolving toward a sphere and a perturbed torus evolving toward the Clifford torus, which is a torus of revolution where the major radius is \(\sqrt2\) times the minor radius.
In both cases we monitor the discrete bending energy
\begin{align}
E_h^{n} = \frac{1}{2} \int_{\Gamma^{n}} (\kappa_h^{n})^2 \, dS .
\end{align}
In both experiments no mesh adaptivity is used, i.e.\ \(\ell_{\max} = 0\), and the initial curvature \(\kappa^0_h\) is computed from \eqref{eq:discrete-curvature-vector} in the first time step, after reinitializing \(\phi^0_h \in X^{k+1,0}_h\) to a signed distance function.

\begin{figure}[tbp]
    \centering
    \newcommand{\willmorepanel}[4][]{%
        \begin{subfigure}[b]{0.31\textwidth}
            \centering
            \includegraphics[width=\linewidth,#1]{#2}
            \caption{#4}
            \label{#3}
        \end{subfigure}}
    \newcommand{\spherepanel}[3]{\willmorepanel[trim=354 618 514 618,clip]{#1}{#2}{#3}}
    \newcommand{\toruspanel}[3]{\willmorepanel[trim=0 41 0 279,clip]{#1}{#2}{#3}}
    \newcommand{\energypanel}[3]{%
        \begin{subfigure}[b]{0.38\textwidth}
            \centering
            {\small #3}\\[0.3em]
            \includegraphics[width=\linewidth]{#1}
            \caption{}
            \label{#2}
        \end{subfigure}}
    \spherepanel{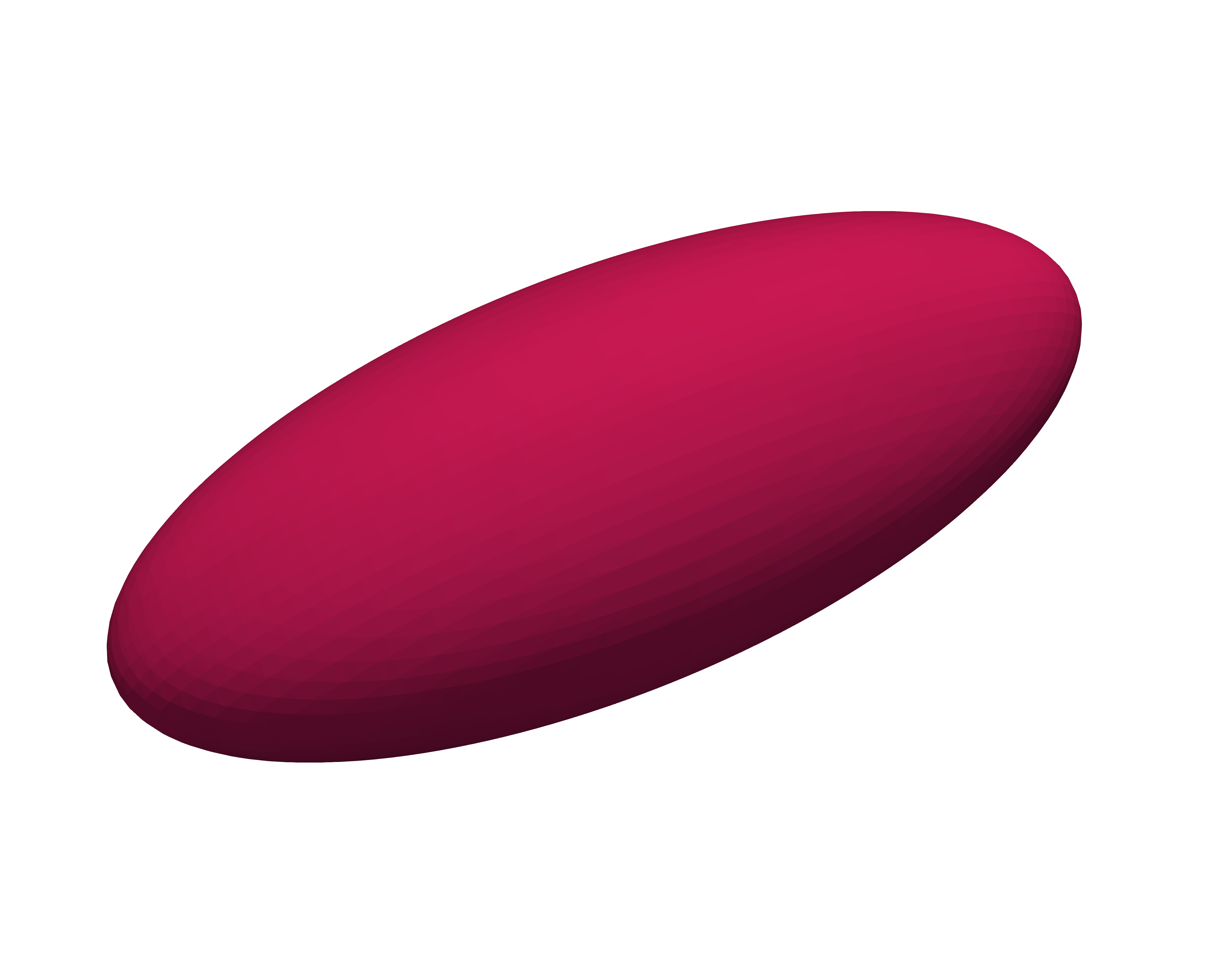}{fig:willmore-sphere-initial}{\(t = 0\)}\hfill
    \spherepanel{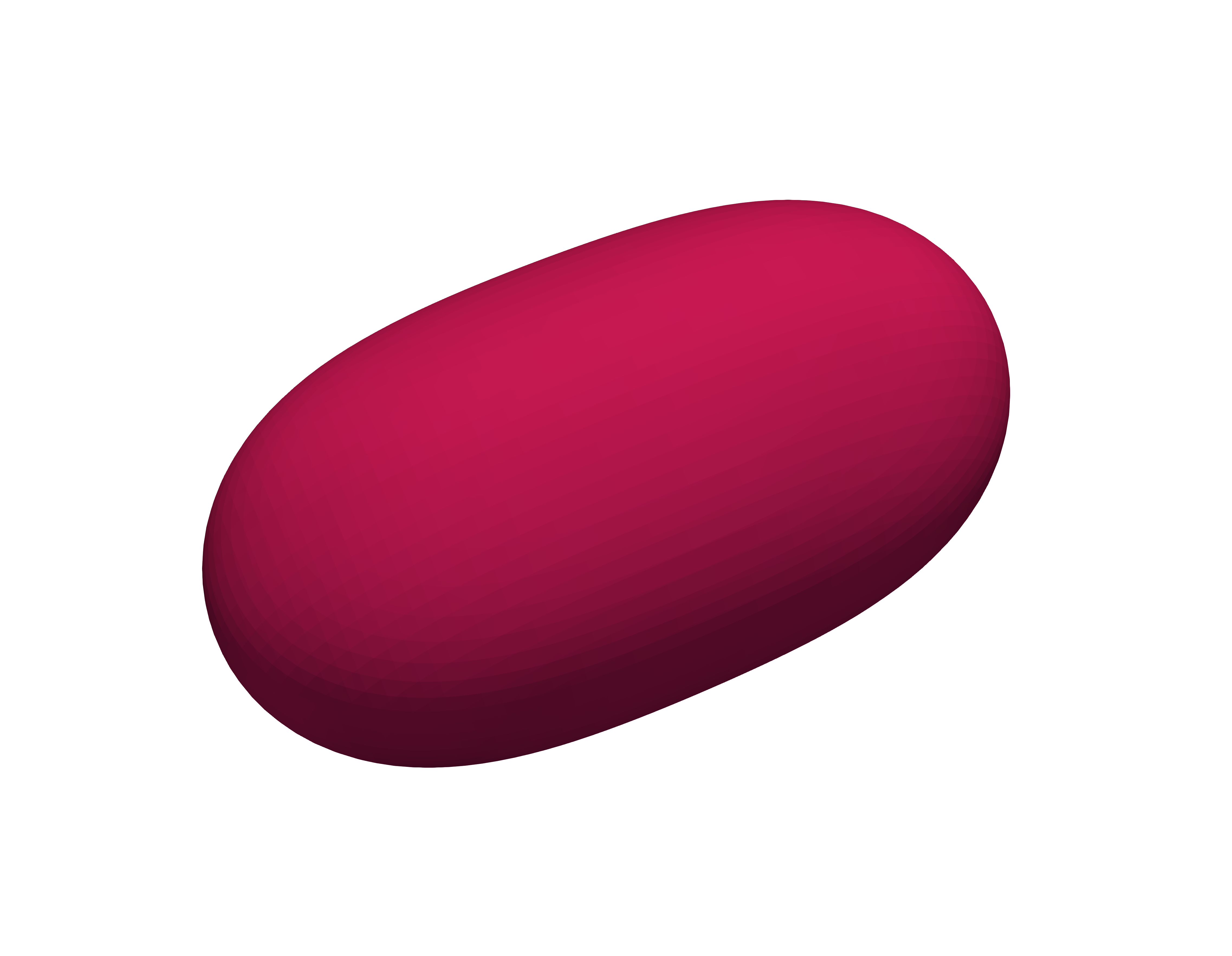}{fig:willmore-sphere-mid}{\(t = 0.02\)}\hfill
    \spherepanel{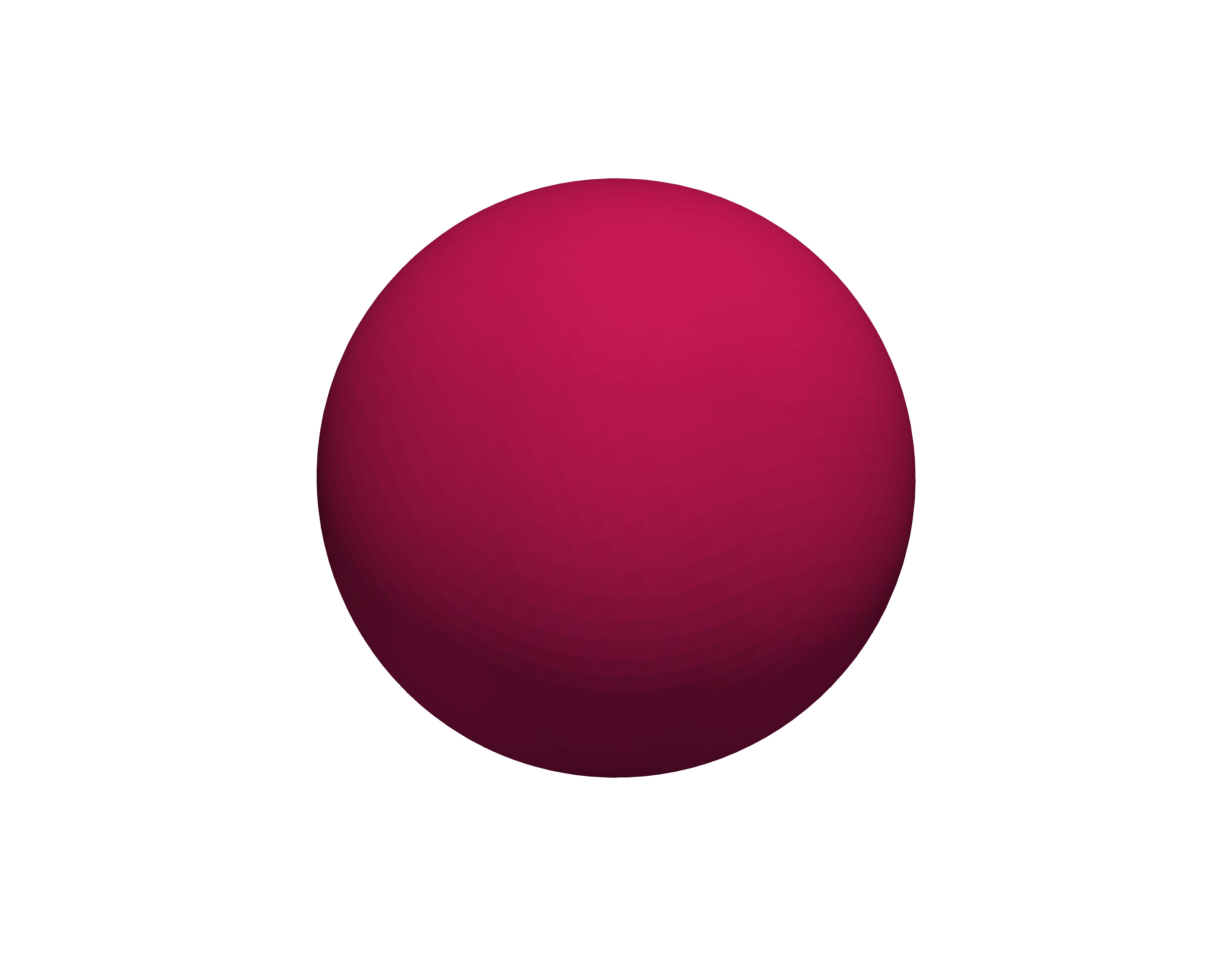}{fig:willmore-sphere-final}{\(t = 0.5\)}\\[0.5em]
    \toruspanel{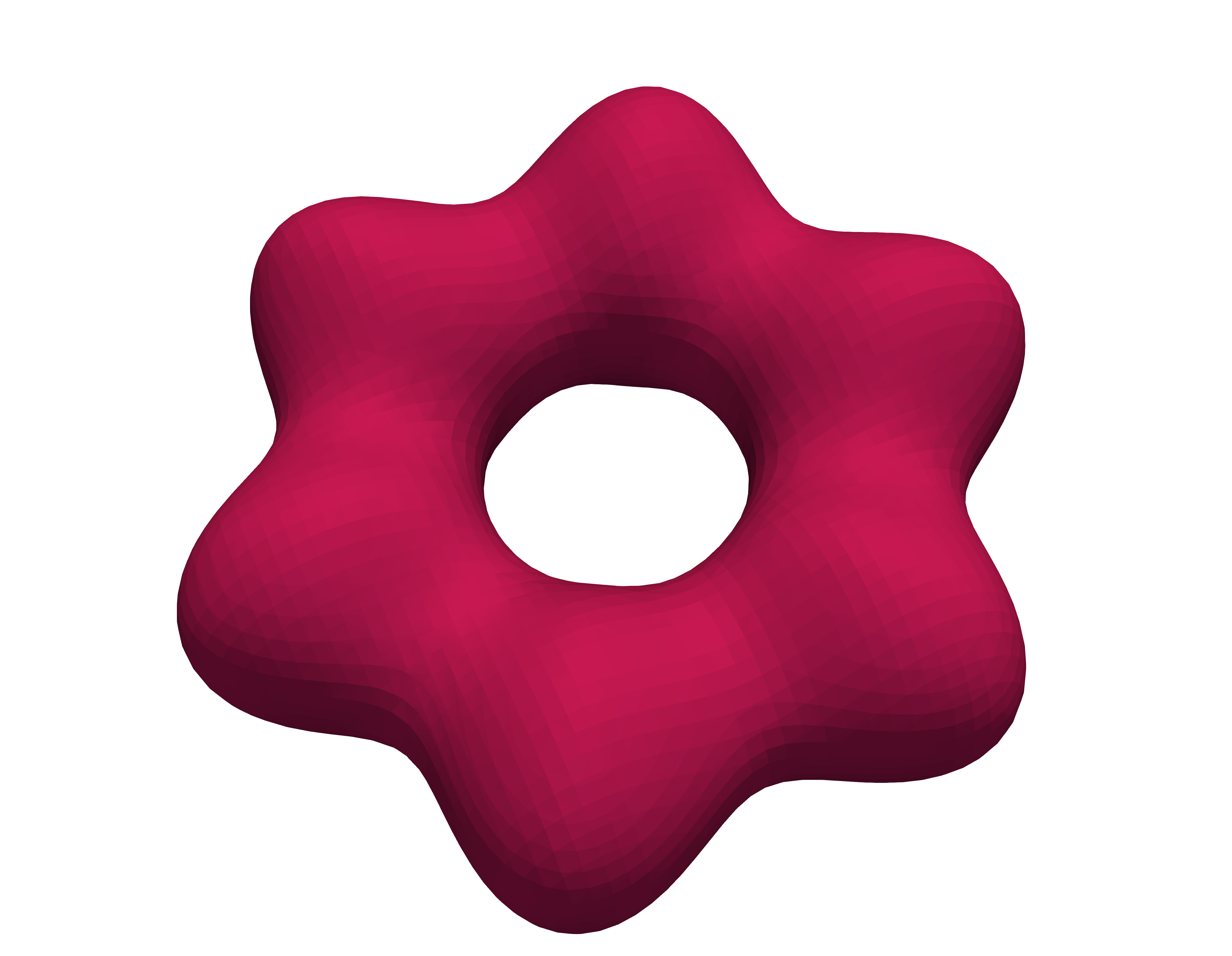}{fig:willmore-torus-initial}{\(t = 0\)}\hfill
    \toruspanel{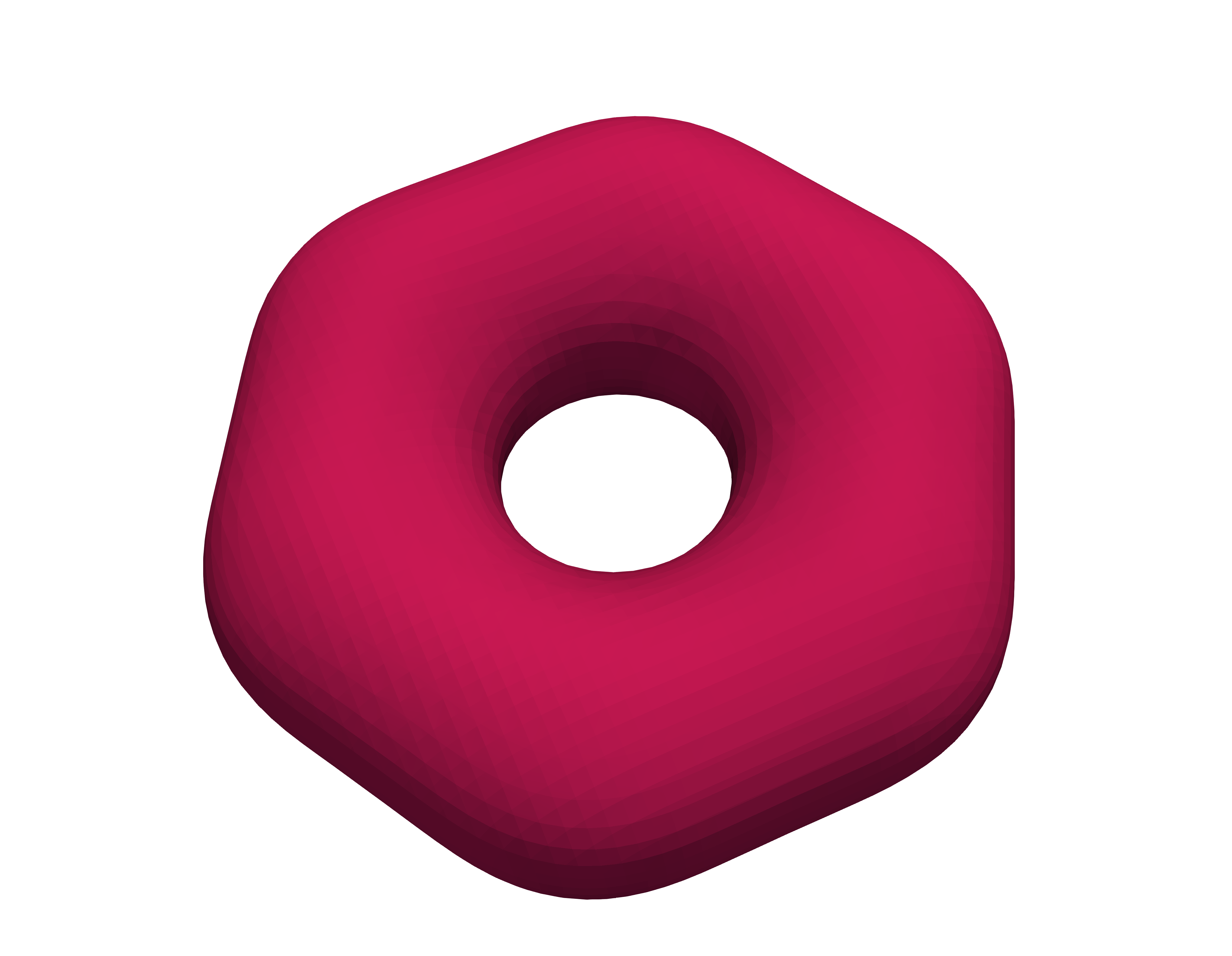}{fig:willmore-torus-mid}{\(t = 0.005\)}\hfill
    \toruspanel{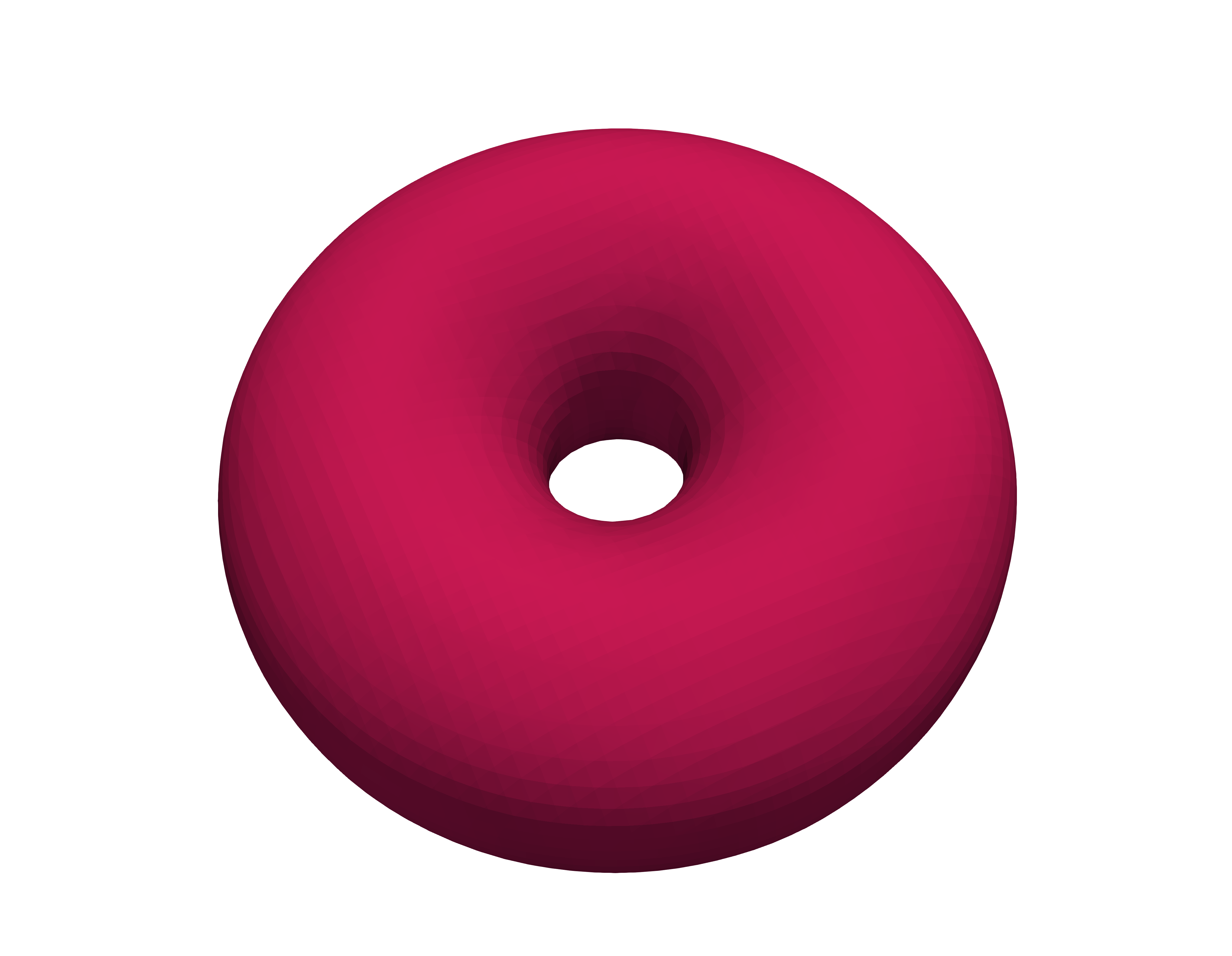}{fig:willmore-torus-final}{\(t = 0.5\)}\\[0.5em]
    \energypanel{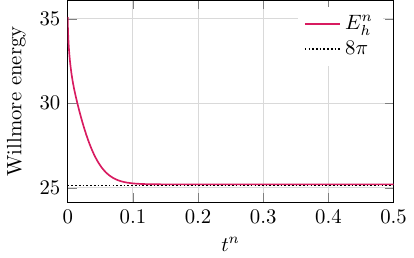}{fig:willmore-sphere-energy}{Ellipsoid}\hspace{3em}
    \energypanel{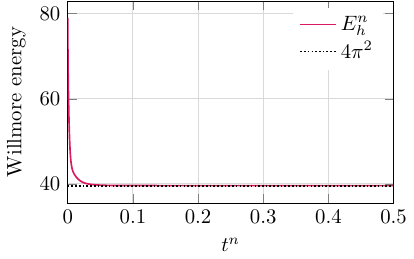}{fig:willmore-torus-energy}{Torus}
    \caption{Willmore flow of the prolate ellipsoid (a--c) and the perturbed torus (d--f), and the discrete energy \(E_h^n\) over time for the ellipsoid (g) and the torus (h). The dotted lines mark the values \(8\pi\) for a sphere and \(4\pi^2\) for a Clifford torus.}
    \label{fig:willmore}
\end{figure}

For the prolate ellipsoid, the initial level set is the approximate signed distance function
\begin{equation}
    \phi^0(x, y, z) = \frac{\bigl(f(x, y, z) - 0.65\bigr)\, f(x, y, z)}{\sqrt{(x/6.25)^2 + y^2 + z^2}} ,
    \qquad f(x, y, z) = \sqrt{(x/2.5)^2 + y^2 + z^2},
\end{equation}
whose zero set is the ellipsoid with semi-axes \((1.625, 0.65, 0.65)\). We use a uniform mesh on \(\Omega = [-2.4,2.4]\times[-1.2,1.2]^2\) with \(100 \times 50 \times 50\) cells, i.e.\ \(h = 0.048\). The time step is \(\Delta t = 2.5 \cdot 10^{-5}\) until \(t=0.01\) and \(\Delta t = 5 \cdot 10^{-4}\) thereafter, up to the final time \(T = 0.5\). The initial, an intermediate, and the final surface are shown in Figure~\ref{fig:willmore}(a--c), together with the evolution of \(E_h^n\) in (g). For a sphere of any radius, the Willmore energy equals \(8 \pi\), which the discrete energy approaches.

For the perturbed torus, the initial level set is
\begin{equation}
    \phi^0(x, y, z) = \sqrt{(\varrho - 1)^2 + z^2} - r(\theta, \eta),
    \qquad
    r(\theta, \eta) = \frac{1}{2} \Bigl( 1 + 0.4 \cos(6\theta)\, \frac{1 + \cos\eta}{2} \Bigr),
\end{equation}
where \(\varrho = \sqrt{x^2 + y^2}\), \(\theta = \operatorname{atan2}(y, x)\) and \(\eta = \operatorname{atan2}(z, \varrho - 1)\). This is a torus with major radius \(1\) and minor radius \(1/2\), with a six-fold perturbation of the tube radius concentrated on its outer side. We use a uniform mesh on \(\Omega = [-2,2]^2\times[-1,1]\) with \(60 \times 60 \times 30\) cells. The time step is \(\Delta t = 5 \cdot 10^{-5}\) until \(t=0.01\) and \(\Delta t = 5 \cdot 10^{-4}\) thereafter, up to the final time \(T = 0.5\). The results are shown in Figure~\ref{fig:willmore}(d--f) and (h). For the Clifford torus, the Willmore energy equals \(4\pi^2\), which the discrete energy approaches.

\subsection{Vesicle in shear flow}
\begin{figure}[tbp]
    \centering
    \includegraphics[width=0.65\textwidth]{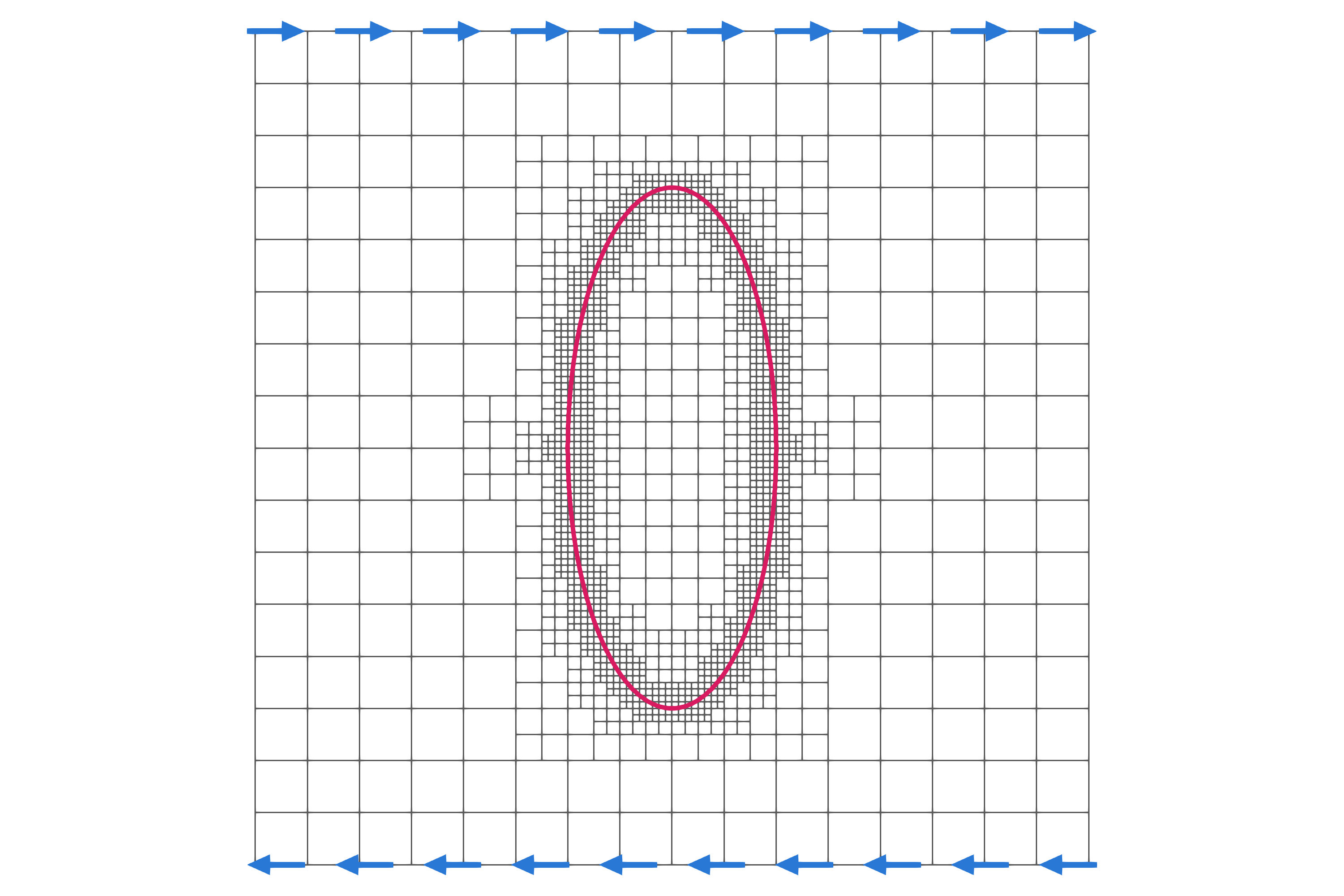}
    \caption{Setup of the vesicle in shear flow: initial interface, initial adaptive mesh, and the imposed wall velocities \(\bu = (2, 0)\) on the top and \(\bu = (-2, 0)\) on the bottom boundary.}
    \label{fig:vesicle-shear-setup}
\end{figure}

\begin{figure}[tbp]
    \centering
    \newcommand{\shearpanel}[5][]{%
        \begin{subfigure}[b]{#2}
            \centering
            \includegraphics[width=\linewidth,#1]{#3}
            \caption{#5}
            \label{#4}
        \end{subfigure}}
    \newcommand{\snappanel}[3]{\shearpanel[trim=54 16 280 19,clip]{0.31\linewidth}{#1}{#2}{#3}}
    \newcommand{\anglepanel}[3]{\shearpanel{0.48\textwidth}{#1}{#2}{#3}}
    \begin{minipage}[c]{0.88\textwidth}
        \snappanel{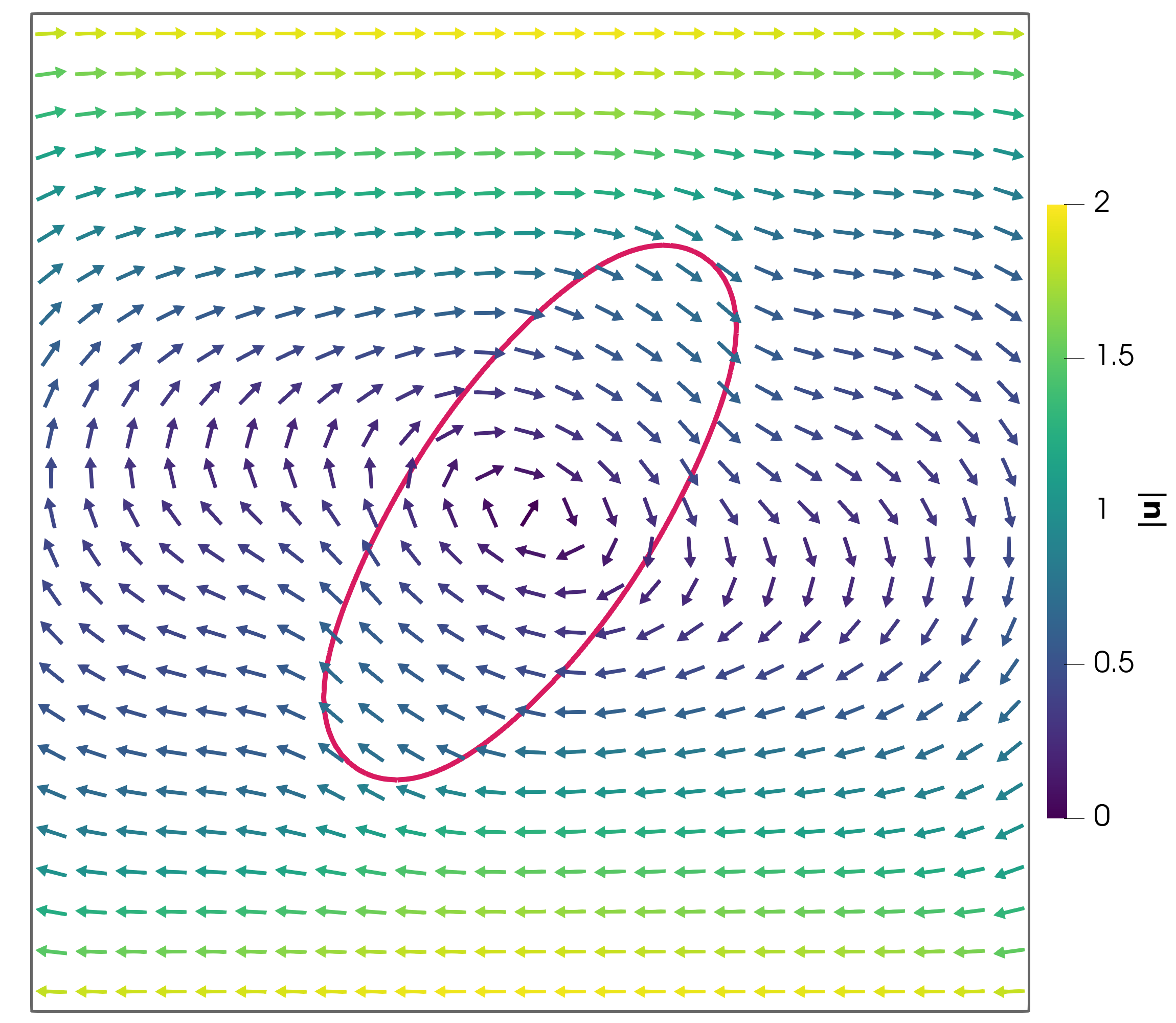}{fig:vesicle-shear-tanktread-1}{tank-treading, \(t = 1\)}\hfill
        \snappanel{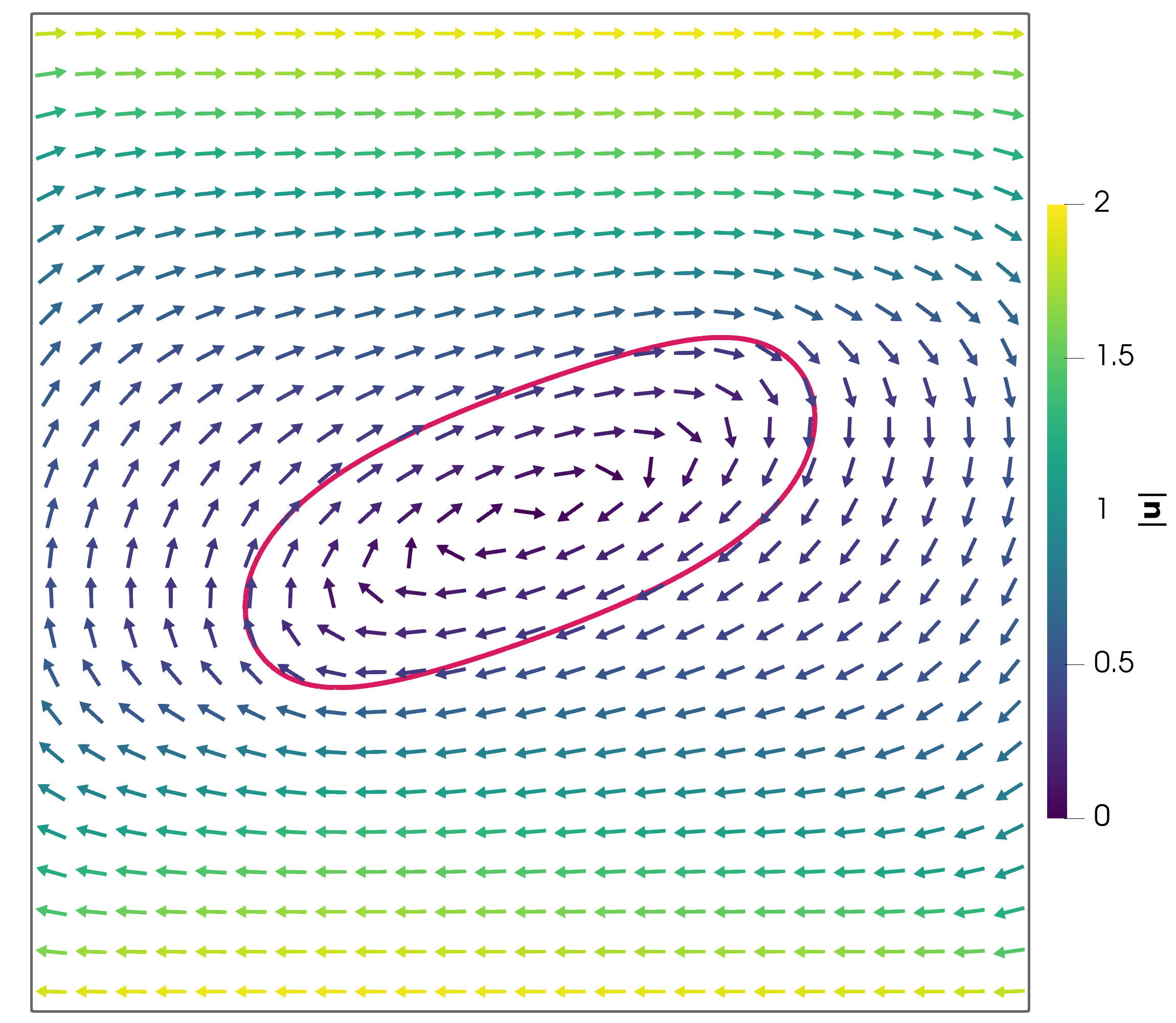}{fig:vesicle-shear-tanktread-3}{tank-treading, \(t = 3\)}\hfill
        \snappanel{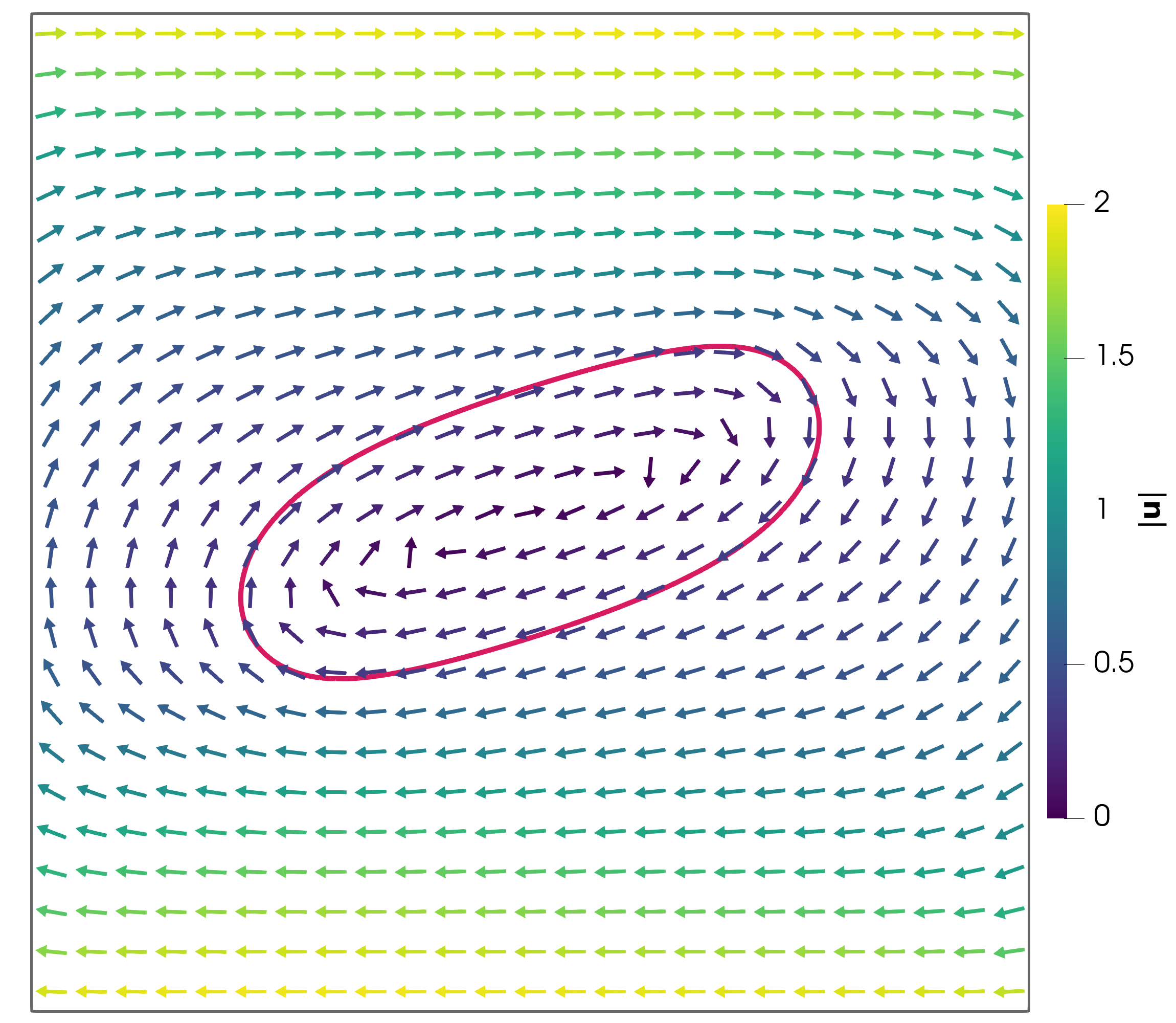}{fig:vesicle-shear-tanktread-6}{tank-treading, \(t = 6\)}\\[0.6em]
        \snappanel{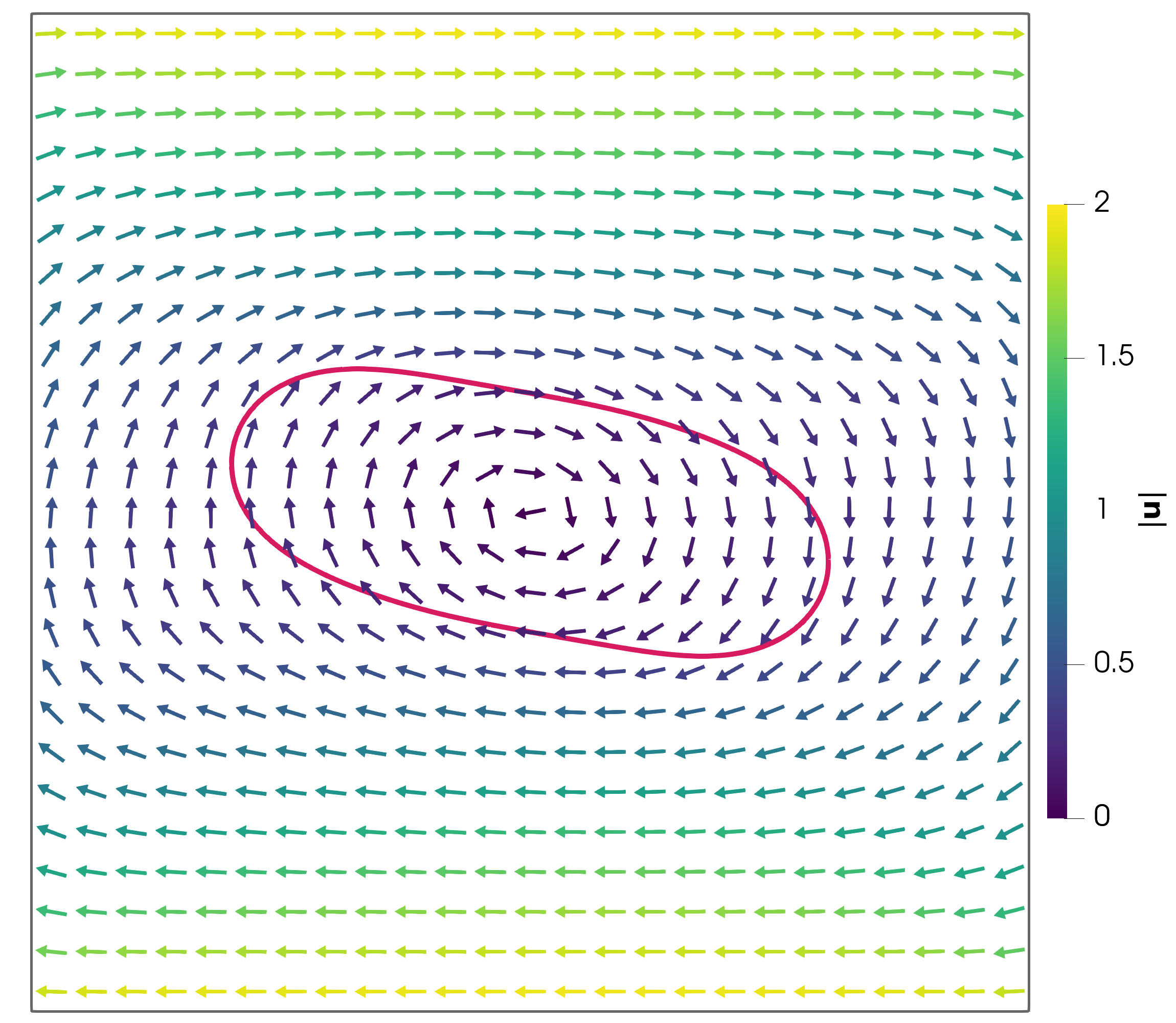}{fig:vesicle-shear-tumbling-6}{tumbling, \(t = 6\)}\hfill
        \snappanel{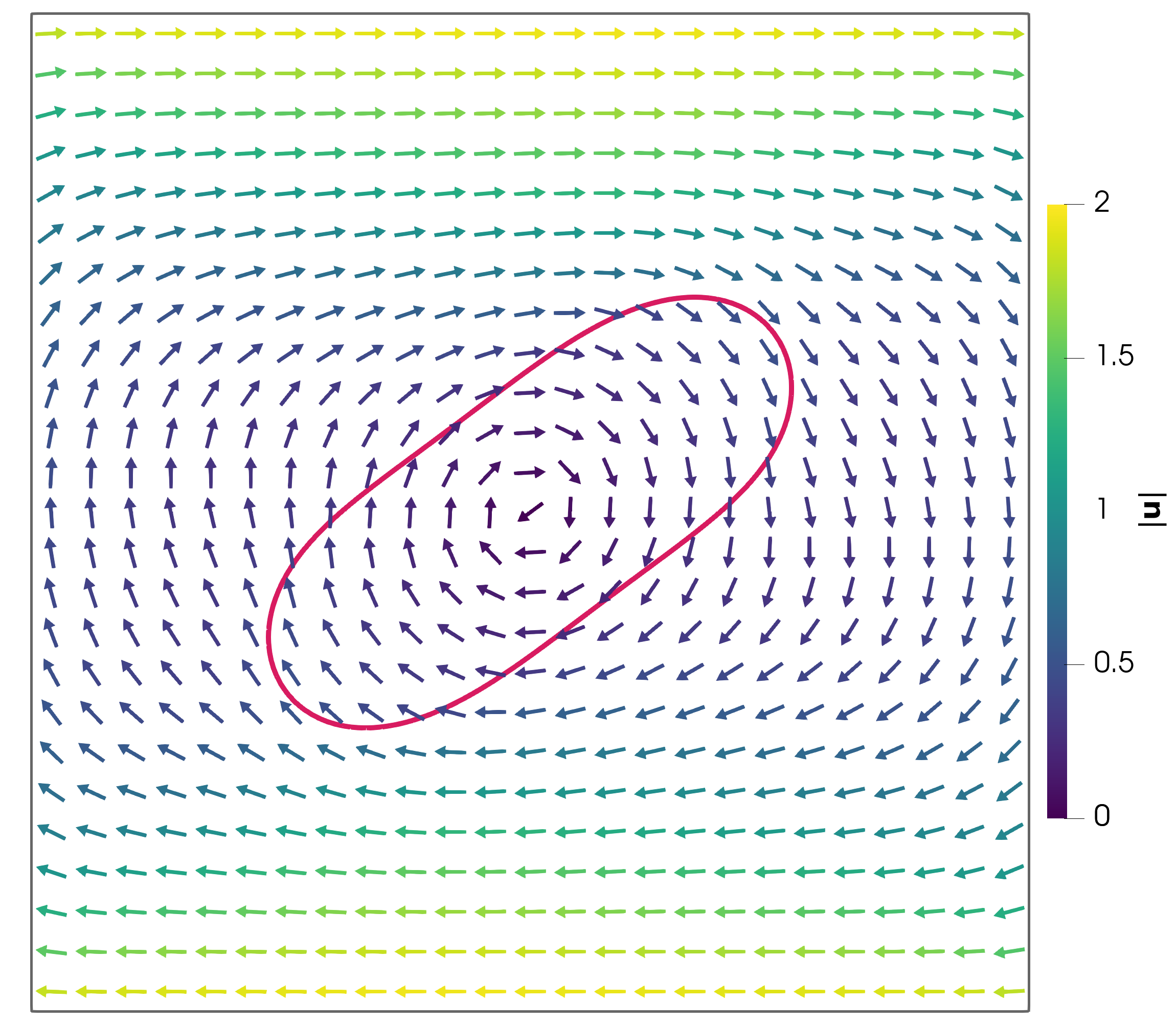}{fig:vesicle-shear-tumbling-10}{tumbling, \(t = 10\)}\hfill
        \snappanel{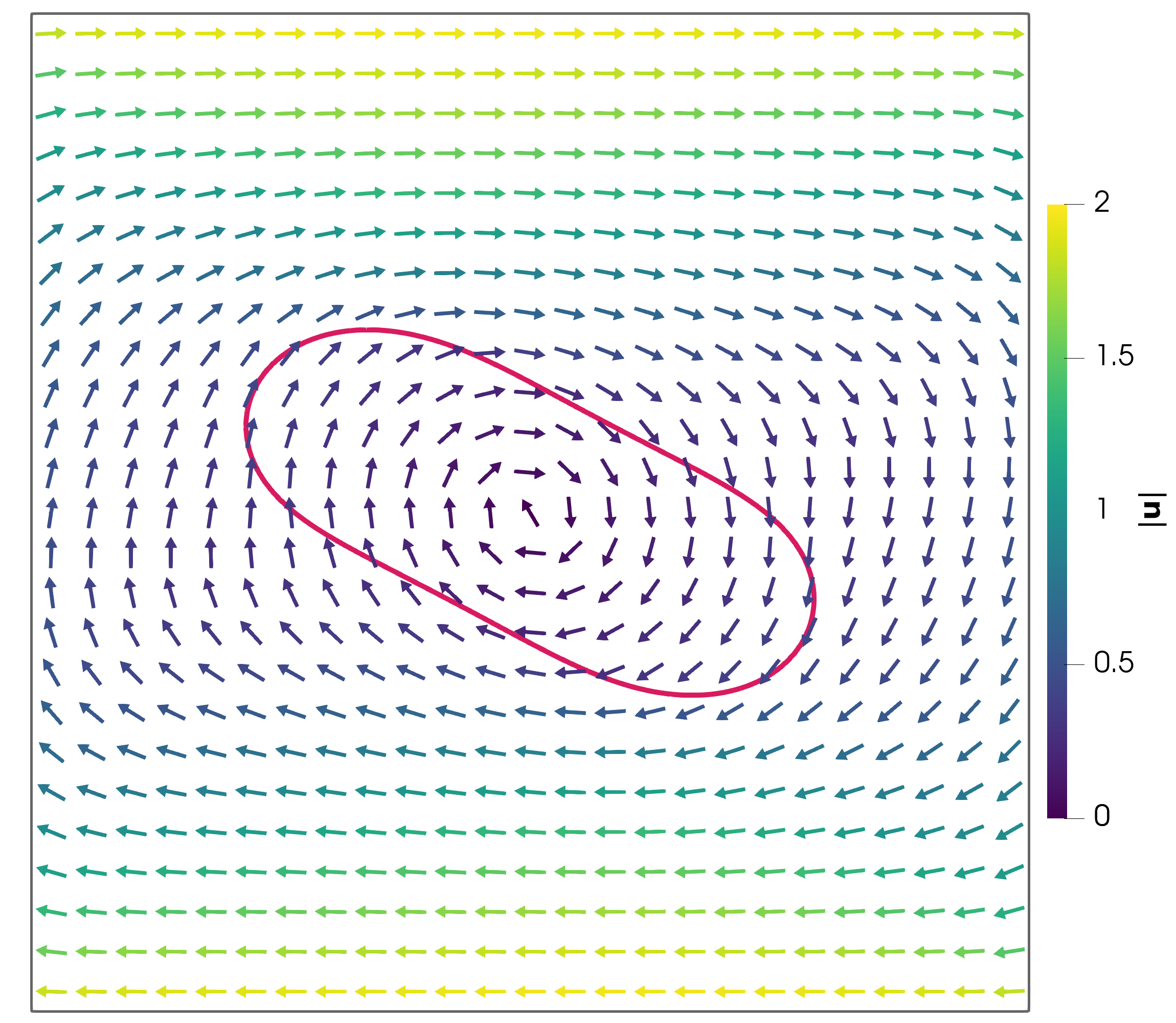}{fig:vesicle-shear-tumbling-15}{tumbling, \(t = 15\)}
    \end{minipage}\hfill
    \begin{minipage}[c]{0.1\textwidth}
        \centering
        \includegraphics{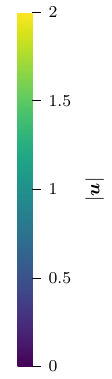}
    \end{minipage}\\[0.6em]
    \anglepanel{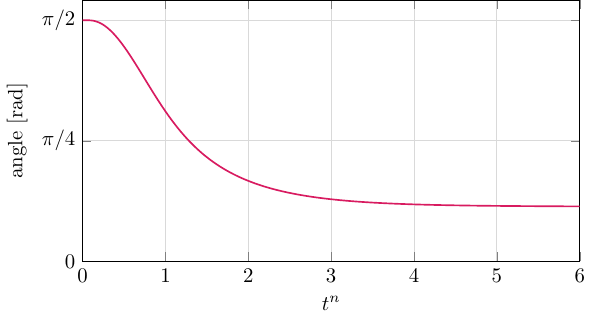}{fig:vesicle-shear-tanktread-angle}{tank-treading, inclination angle}\hfill
    \anglepanel{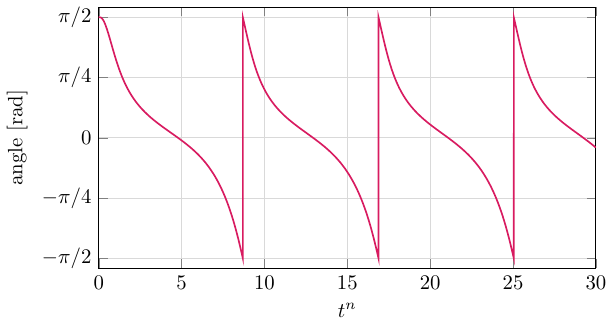}{fig:vesicle-shear-tumbling-angle}{tumbling, inclination angle}\\[0.6em]
    \anglepanel{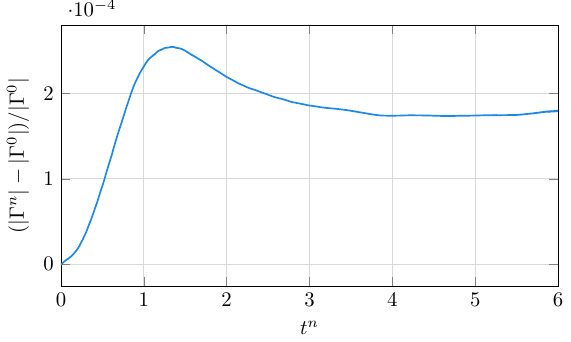}{fig:vesicle-shear-tanktread-area}{tank-treading, relative length error}\hfill
    \anglepanel{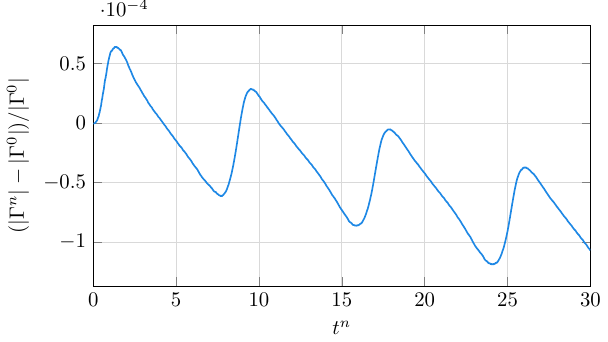}{fig:vesicle-shear-tumbling-area}{tumbling, relative length error}
    \caption{Vesicle in shear flow, with \(\mu_1 = \mu_2 = 1\) in the tank-treading regime and \(\mu_1 = 10,\, \mu_2 = 1\) in the tumbling regime. In (a--f) the arrows show the direction of the velocity field; they are normalized to unit length, and the magnitude \(|\bu|\) is indicated by the color. In (g) and (h) the inclination angle is taken in the range \((-\pi/2, \pi/2]\), and in (i) and (j) the length error is relative to the initial interface \(\Gamma^0\).} 
    \label{fig:vesicle-shear}
\end{figure}

To test the full implementation of the vesicle model, we consider a vesicle in shear flow. We use a setup and parameters similar to those in \cite{GarckeNurnbergZhao2026}, noting that we have not included the surface Navier--Stokes equations in our model.
The domain is \(\Omega = [0, 4] \times [0, 4]\) and the initial interface is given by an ellipse with semi-axes \(a = 0.5\) and \(b = 1.25\) centered at \((2.0, 2.0)\). 
The densities are set to \(\rho_1 = \rho_2 = 1\), and the bending rigidity is \(K_b = 0.05\).
The shear flow is driven by inhomogeneous Dirichlet conditions for the velocity, \(\bu = (2.0, 0)\) on the top boundary and \(\bu = (-2.0, 0)\) on the bottom boundary. On the left and right boundaries, stress-free conditions, \(\bsigma \cdot \bn = 0\), are imposed. The fluid is initially at rest, \(\bu^0 = \mathbf{0}\).
The background mesh consists of \(16\times16\) elements and is refined up to level \(\ell_{\max} = 3\). 
The setup, together with the initial adaptive mesh, is shown in Figure~\ref{fig:vesicle-shear-setup}.
The time step is \(\Delta t = 0.001\), and no curvature reset is applied.
We test two different regimes, one with viscosity \(\mu_1 = \mu_2 = 1\) and one with a viscosity contrast \(\mu_1 = 10,\, \mu_2 = 1\), i.e.\ the fluid inside the vesicle is ten times more viscous than the fluid outside. The final time is \(T = 6\) in the first case and \(T = 30\) in the second. The results are shown in Figure~\ref{fig:vesicle-shear}. In the first case, the vesicle reaches a steady shape and inclination angle (the angle between the long axis of the vesicle and the flow direction) and exhibits tank-treading motion. In the second case, the vesicle exhibits tumbling motion. Both results are similar to those in \cite{GarckeNurnbergZhao2026}. For equal viscosities, the membrane and the inner fluid circulate with the shear flow, and the vesicle keeps a fixed inclination angle. A more viscous inner fluid resists this circulation, and the vesicle rotates as a whole, like a rigid body. In both cases, the relative error in the length of the membrane stays below \(3 \cdot 10^{-4}\), see Figure~\ref{fig:vesicle-shear}(i,~j).

\subsection{Vesicle in parabolic flow in 2D}
We include two experiments for a vesicle flowing through a constriction in 2D. In the first, which is similar to the experiment in \cite{BarrettGarckeNurnberg2016}, the viscous forces from the flow are comparable to the bending forces, and bending plays a major role. In the second, which is inspired by \cite{ValizadehRabczuk2022}, the viscosity is much higher and the bending rigidity is lower, so the viscous forces dominate and the shape is mostly determined by the flow acting on the inextensible membrane.

In both experiments the domain is a rectangular channel from which two blocks are removed, forming a constriction of half the channel height. On the left boundary a parabolic inflow is imposed, on the right boundary we use stress-free conditions, \(\bsigma \cdot \bn = 0\), and on all other boundaries, including the walls of the constriction, we impose no-slip conditions \(\bu = \mathbf{0}\). The fluid is initially at rest. We start from a uniform mesh of the rectangular channel; since the boundaries of the removed blocks coincide with element edges, the background mesh of \(\Omega\) is obtained by removing the elements contained in the blocks.

\begin{figure}[tbp]
    \centering
    \includegraphics[width=\textwidth]{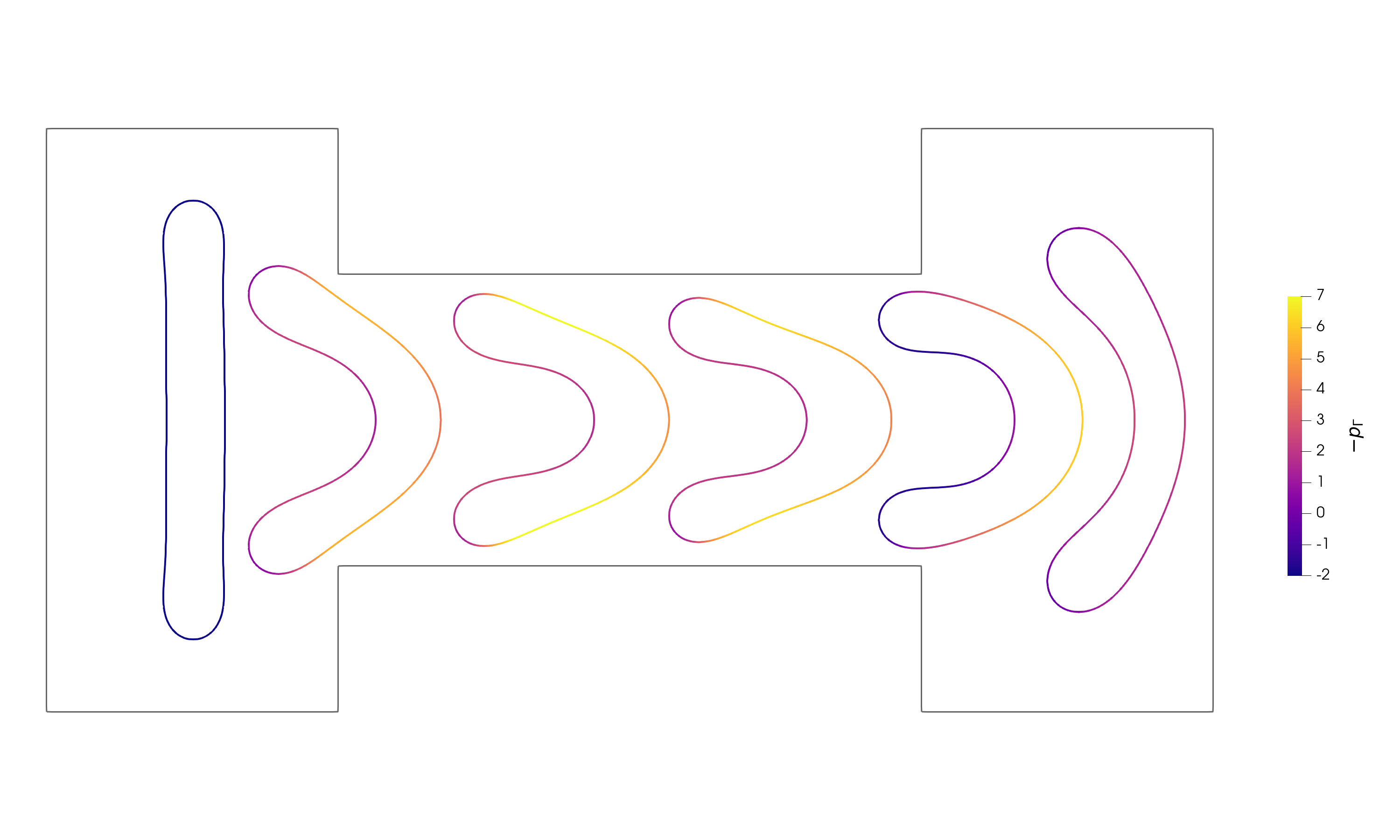}
    \caption{Vesicle in parabolic flow through a constricted channel, first experiment: snapshots of the interface at \(t = \Delta t, 0.5, 1, 1.5, 2, 2.5\), from left to right, colored by the surface tension \(-p_{\Gamma}\). The setup and parameters are described in the text.}
    \label{fig:vesicle-parabolic-bgn-2d}
\end{figure}

In the first experiment the domain is
\begin{equation}
    \Omega = (-2, 2) \times (-1, 1) \setminus \bigl( [-1, 1] \times [-1, -0.5] \,\cup\, [-1, 1] \times [0.5, 1] \bigr),
\end{equation}
and the initial shape is a capsule of width \(0.2\) and length \(1.5\), given by
\begin{equation}
    \phi^0(x, y) = \sqrt{(x + 1.5)^2 + (y - \bar{y})^2} - 0.1, \qquad \bar{y} = \max(-0.65, \min(y, 0.65)).
\end{equation}
The densities are set to \(\rho_1 = \rho_2 = 0.01\), the viscosities to \(\mu_1 = \mu_2 = 1\), and the bending rigidity is \(K_b = 0.1\). The inflow is \(\bu = (1 - y^2, 0)\). The background mesh consists of \(32\times 16\) elements covering the box \((-2,2)\times(-1,1)\), and is refined up to level \(\ell_{\max} = 4\). The time step is \(\Delta t = 10^{-3}\), the simulation is run until the final time \(T = 2.5\), and a curvature reset is done every 250th time step. The interface at \(t = \Delta t, 0.5, 1, 1.5, 2, 2.5\) is shown in Figure~\ref{fig:vesicle-parabolic-bgn-2d}. The vesicle undergoes a large deformation as it passes the constriction, and the results agree qualitatively with those in \cite{BarrettGarckeNurnberg2016}.

\begin{figure}[tbp]
    \centering
    \includegraphics[width=\textwidth]{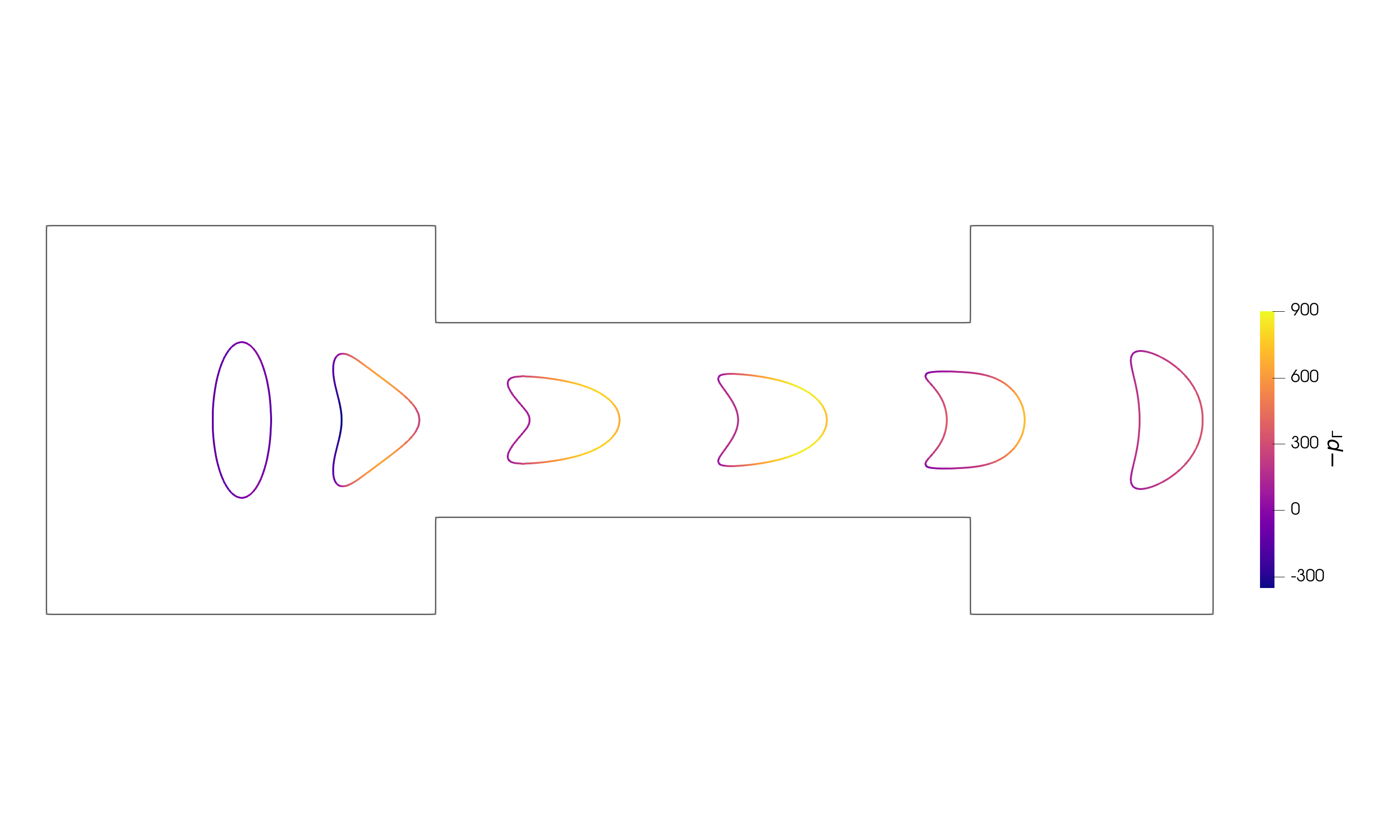}
    \caption{Vesicle in parabolic flow through a constricted channel, second experiment: snapshots of the interface at \(t = \Delta t, 0.3, 0.6, 0.9, 1.2, 1.6\), from left to right, colored by the surface tension \(-p_{\Gamma}\). The setup and parameters are described in the text.}
    \label{fig:vesicle-parabolic-vr-2d}
\end{figure}

In the second experiment the domain is
\begin{equation}
    \Omega = (0, 12) \times (0, 4) \setminus \bigl( [4, 9.5] \times [0, 1] \,\cup\, [4, 9.5] \times [3, 4] \bigr),
\end{equation}
and the initial shape is the ellipse with semi-axes \(a = 0.3\) and \(b = 0.8\) centered at \((x_c, y_c) = (2, 2)\), with its long axis across the channel, given by
\begin{equation}
    \phi^0(x, y) = \frac{\sqrt{(x - x_c)^2 / a^2 + (y - y_c)^2 / b^2} - 1}{\sqrt{1 / a^2 + 1 / b^2}}.
\end{equation}
The densities are set to \(\rho_1 = \rho_2 = 1\), the viscosities to \(\mu_1 = \mu_2 = 100\), and the bending rigidity is \(K_b = 0.019\). The inflow is \(\bu = (y(4 - y), 0)\). The background mesh consists of \(48\times 16\) elements covering the box \((0,12)\times(0,4)\), and is refined up to level \(\ell_{\max} = 5\). The time step is \(\Delta t = 2.5\cdot 10^{-4}\), the simulation is run until the final time \(T = 1.6\), and a curvature reset is done every 500th time step. The interface at \(t = \Delta t, 0.3, 0.6, 0.9, 1.2, 1.6\) is shown in Figure~\ref{fig:vesicle-parabolic-vr-2d}. The ellipse flattens at the rear as it approaches the entrance and folds into a parachute inside the constriction, and the rear is pushed in further as the front slows down in the widening channel after the exit. The shape evolution resembles that reported in \cite{ValizadehRabczuk2022}.

\subsection{Vesicle in parabolic flow in 3D}
\label{sec:Vesicle3D}
\begin{figure}[tbp]
    \centering
    \newcommand{\ductrow}[5]{%
        \begin{subfigure}[b]{\textwidth}
            \centering
            \raisebox{-0.5\height}{\includegraphics[width=0.63\textwidth,trim=#3,clip]{#4}}\hfill
            \raisebox{-0.5\height}{\includegraphics[width=0.33\textwidth,trim=#1,clip]{#2}}
            \caption{}
            \label{#5}
        \end{subfigure}}
    \ductrow{94 758 216 153}{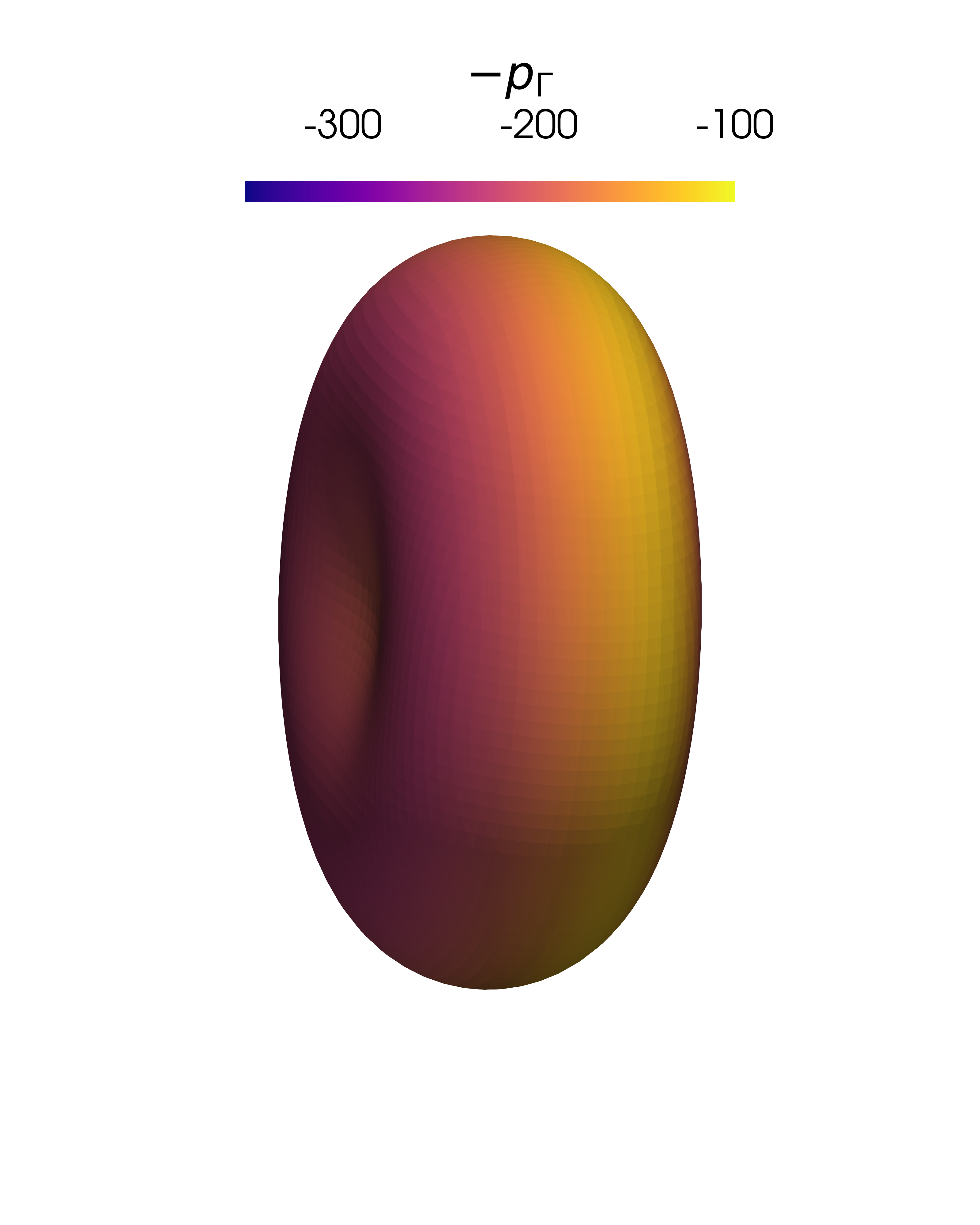}{340 105 112 140}{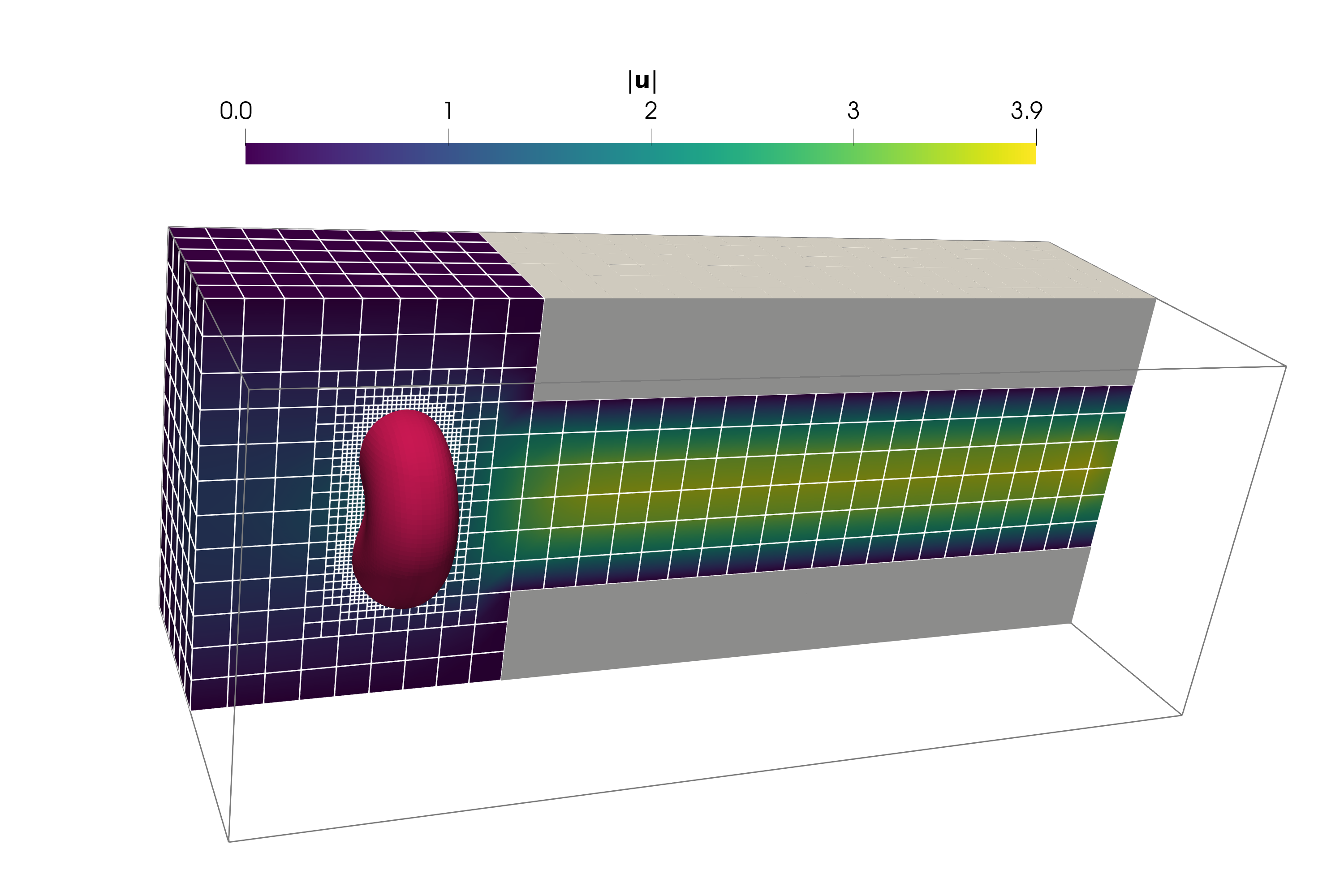}{fig:vesicle-parabolic-3d-0}\\[0.3em]
    \ductrow{94 1234 216 593}{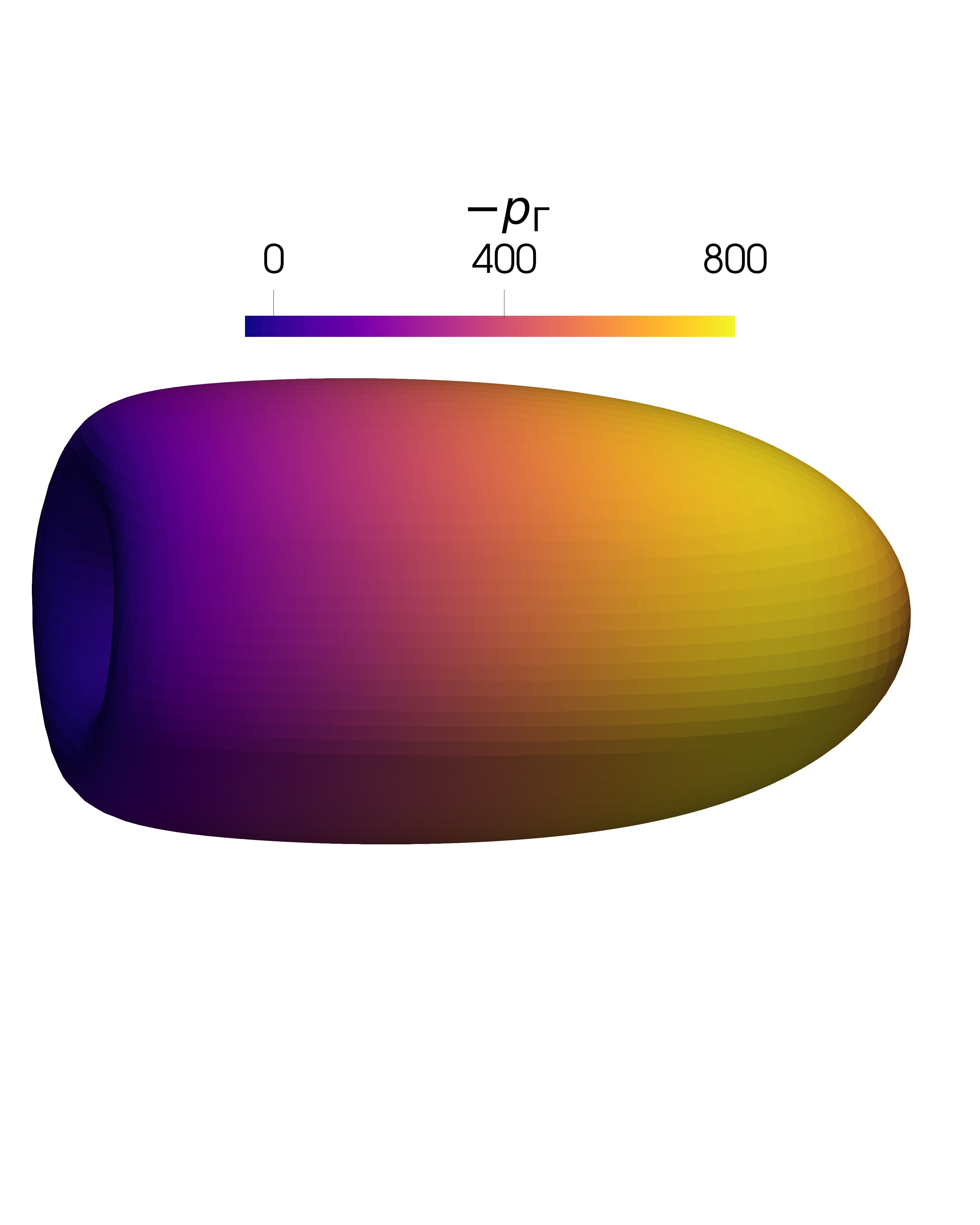}{340 105 112 490}{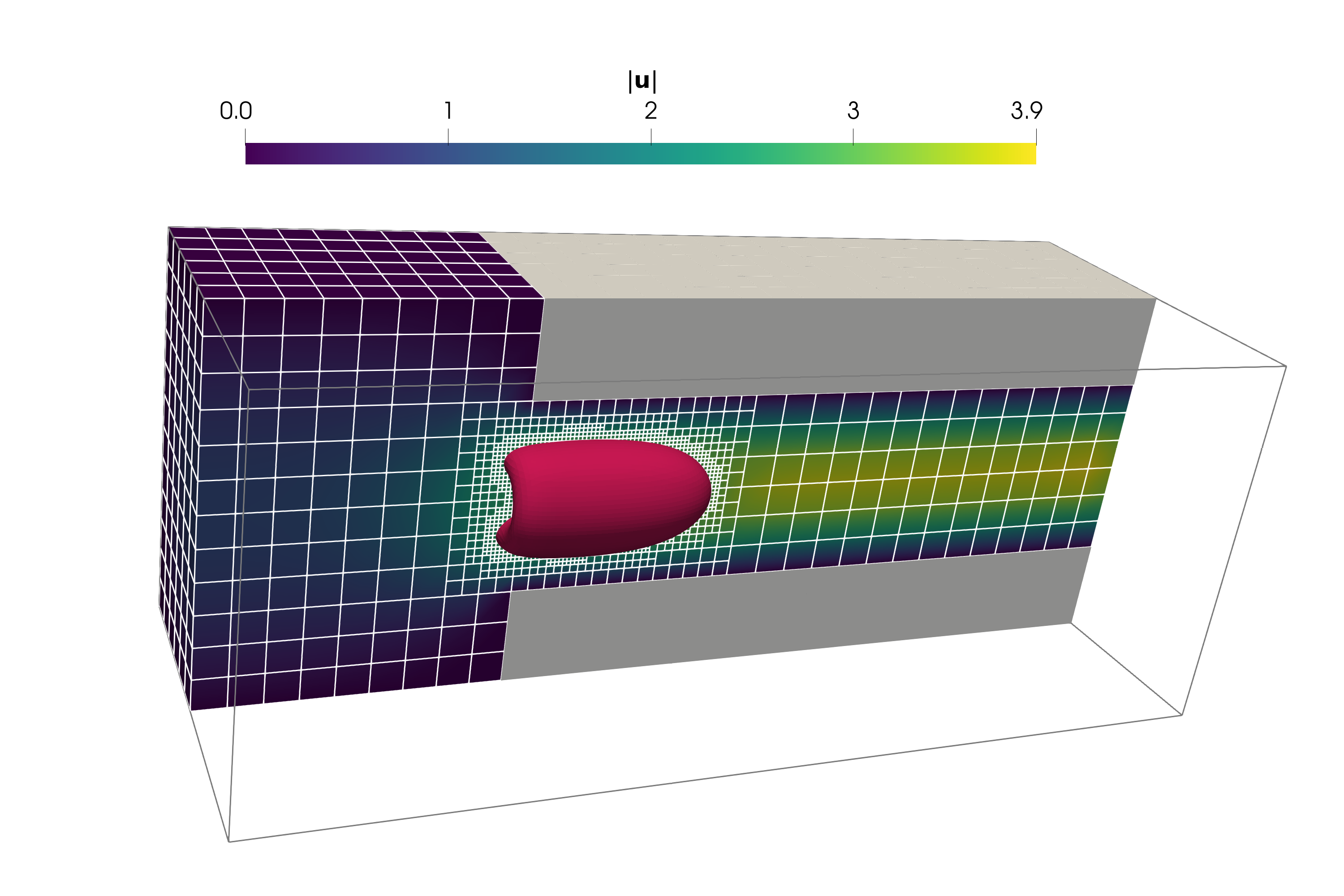}{fig:vesicle-parabolic-3d-200}\\[0.3em]
    \ductrow{94 1180 216 553}{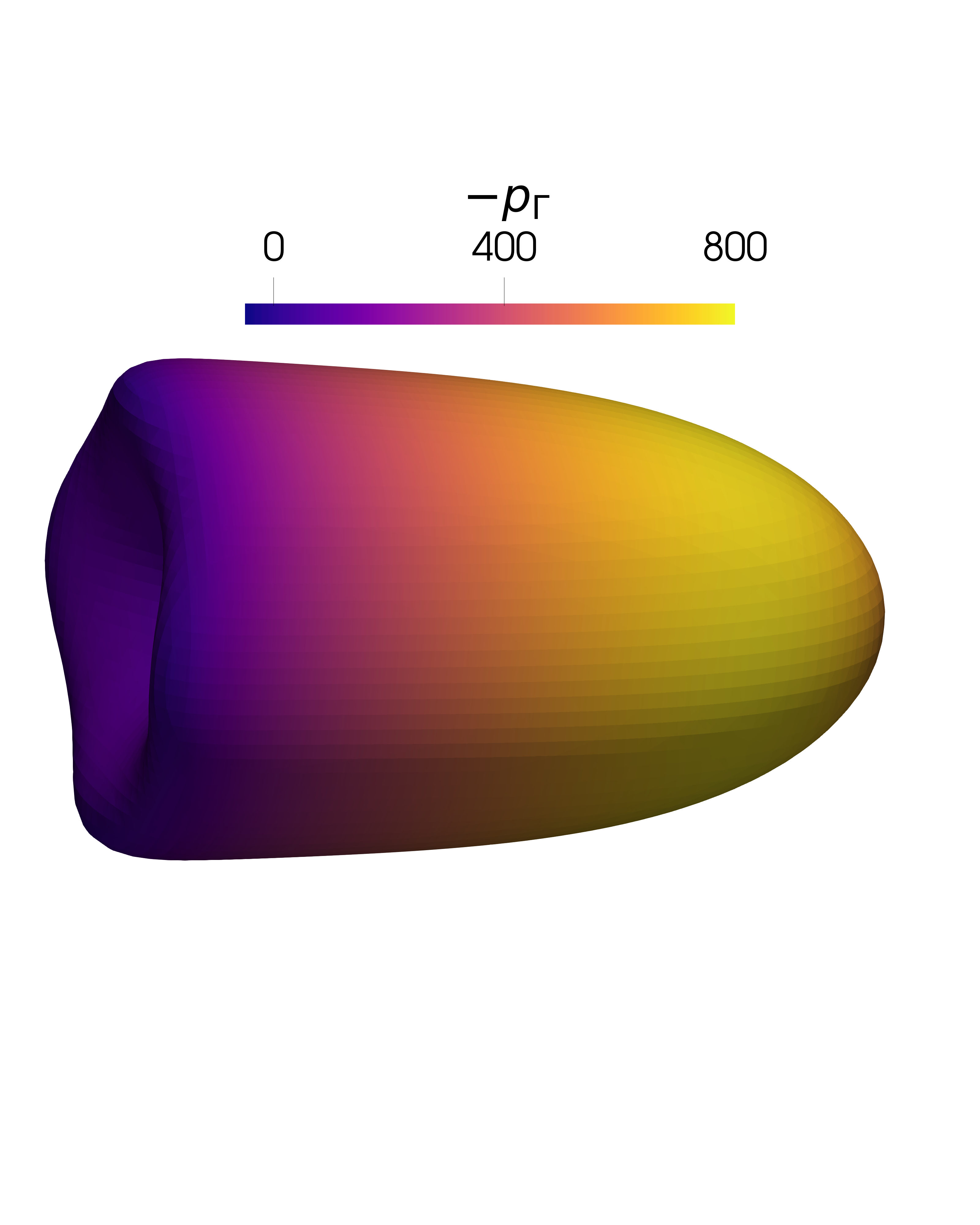}{340 105 112 490}{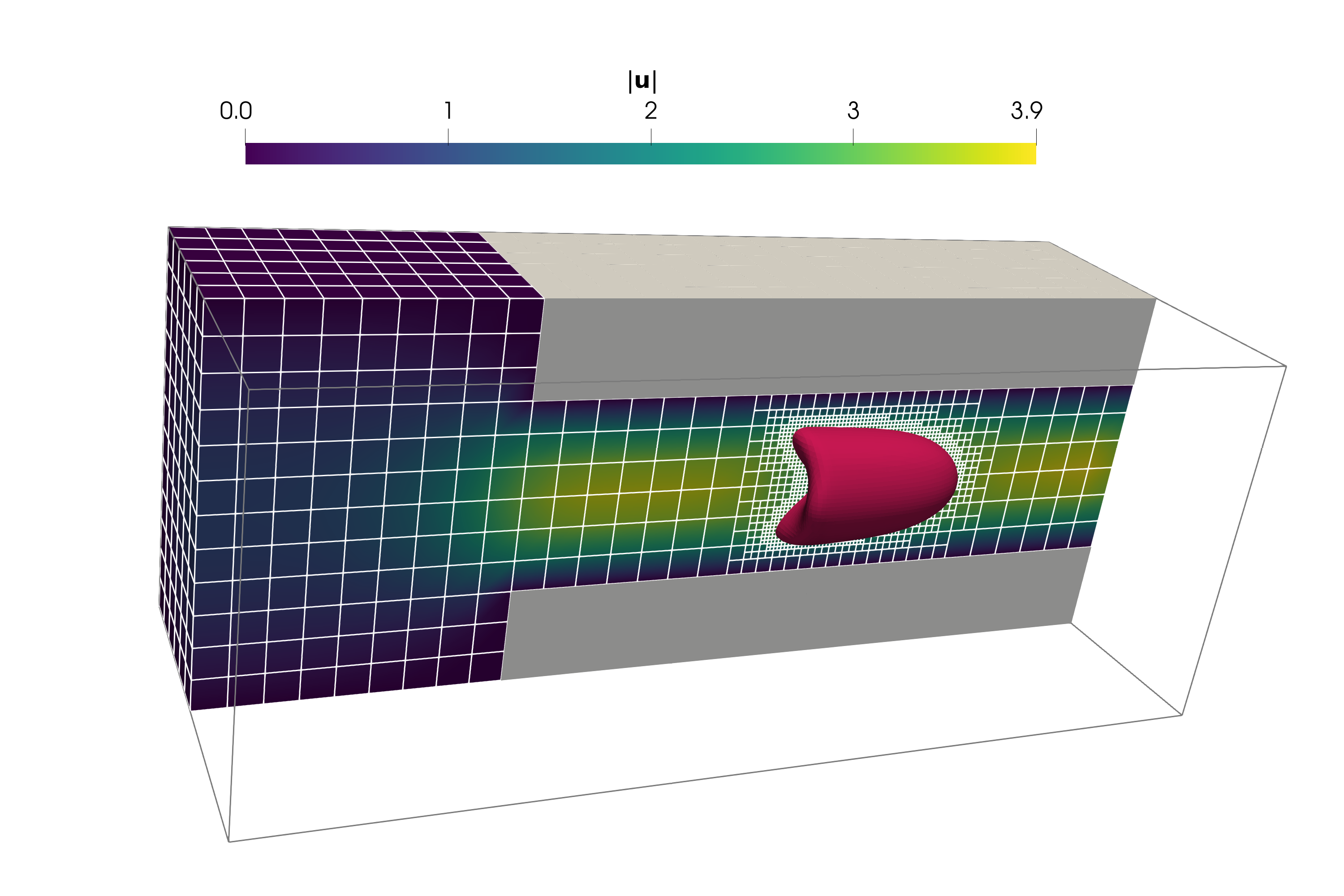}{fig:vesicle-parabolic-3d-400}
    \caption{Vesicle in parabolic flow through a constricted duct in 3D at (a) \(t = \Delta t = 0.0025\), (b) \(t = 0.5\) and (c) \(t = 1\). Left: the front half of the domain (\(z > 1\)) is cut away; the plane \(z = 1\) shows the adaptive mesh and the velocity magnitude \(|\bu|\). Right: a close-up of the vesicle colored by the surface tension \(-p_{\Gamma}\), with a different color range in (a). Note that the scale and viewing angle differ between the left and right panels.}
    \label{fig:vesicle-parabolic-3d}
\end{figure}

Finally, we consider a vesicle flowing into a constriction in 3D. In contrast to the 2D experiments, the duct is constricted to a quarter of the inlet cross-section and does not open again. The domain is
\begin{equation}
    \Omega = (0, 1.5) \times (0, 2)^2 \,\cup\, [1.5, 5) \times (0.5, 1.5)^2,
\end{equation}
so that the outflow boundary is the \(1 \times 1\) end of the duct at \(x = 5\). The initial shape is a biconcave disk, a Cassini oval of revolution about the \(x\)-axis, given by
\begin{equation}
    \phi^0(x, y, z) = \bigl(r^2 + (x - 0.9)^2 + a^2\bigr)^2 - 4a^2 r^2 - b^4,
    \qquad r^2 = (y - 1)^2 + (z - 1)^2,
\end{equation}
with \(a = 0.3178\) and \(b = 0.3531\). It is centered at \((0.9, 1, 1)\) with its axis of symmetry along the flow direction, and has reduced volume \(0.82\).
The densities are set to \(\rho_1 = \rho_2 = 1\), the viscosities to \(\mu_1 = \mu_2 = 100\), and the bending rigidity is \(K_b = 0.1\). On the left boundary the parabolic inflow \(\bu = \bigl((1 - (y - 1)^2)(1 - (z - 1)^2), 0, 0\bigr)\) is imposed, on the right boundary we use stress-free conditions, \(\bsigma \cdot \bn = 0\), and on all other boundaries, including the walls of the constriction, we impose no-slip conditions \(\bu = \mathbf{0}\). The fluid is initially at rest. The background mesh consists of \(30 \times 12 \times 12\) elements covering the box \((0,5) \times (0,2) \times (0,2)\); since the walls of the constriction coincide with element faces, the background mesh of \(\Omega\) is obtained by removing the elements outside \(\Omega\). The mesh is refined up to level \(\ell_{\max} = 3\). The time step is \(\Delta t = 2.5 \cdot 10^{-3}\), and the simulation is run until the final time \(T = 1.0\). A curvature reset is done every 25th time step, i.e.\ every \(0.0625\) time units. This is more frequent than in the 2D experiments, where the intervals are \(0.25\) and \(0.125\), and reflects the coarser mesh and the larger time step used here. This simulation is performed on MareNostrum 5 at the Barcelona Supercomputing Center, using one compute node and 16 MPI processes (one core per process, no threading).
The surface at \(t = 0.0025, 0.5, 1\), together with the adaptive mesh and the velocity magnitude \(|\bu|\) on the plane \(z = 1\), is shown in Figure~\ref{fig:vesicle-parabolic-3d}. The biconcave disk folds into a parachute as it approaches the entrance of the constriction. At \(t = 0.5\) the shape is bullet-like, with a rounded front and a shallow concave rear, and inside the constriction the rear widens into a cup. 

\FloatBarrier

\section{Conclusions and outlook}
\label{sec:conclusion-outlook}
We have presented an adaptive cut finite element method for two-phase
Navier--Stokes flow with surface tension and bending forces. The
scalar mean curvature is computed from an evolution equation on the
cut background mesh, and the bending force follows from one further
second-order equation, so that continuous finite element spaces suffice
and no surface mesh is needed. For vesicles, a Lagrange multiplier on the
interface enforces local inextensibility. The flow, the curvature and the
interface forces are computed from a single linear system in each time step,
and octree meshes can be refined and coarsened dynamically to keep the
finest resolution near the moving interface.
In the rising bubble benchmark, the adaptive meshes reach an accuracy
comparable to uniform meshes with far fewer unknowns, and the method
handles large deformations of vesicles in both 2D and 3D.
The implementation supports distributed-memory parallel computations,
and all simulations were run in parallel.

There are several directions for future work.
Although adaptivity and parallel computing have enabled
larger 3D simulations, we have not yet studied the parallel scalability
of our implementation. The main bottleneck is the linear solver: the
coupled systems are solved by GMRES preconditioned with a block low-rank
factorization, which becomes expensive for large 3D problems. Efficient
preconditioners designed for the coupled system, together with detailed
scaling studies, are left for future work.
In some experiments, the curvature is reset at regular intervals, and it
would be interesting to investigate how often this is needed depending on
the mesh size and the time step. Since the level set description allows
for topological changes, the method could also be extended to droplets or
vesicles that merge or split.
Finally, the viscosity of the membrane
itself~\cite{ArroyoDeSimone2009,BarrettGarckeNurnberg2016} is not
considered. A natural extension is to couple the bulk flow to the
surface Navier--Stokes equations on the membrane.

\section*{Acknowledgments}

The authors thankfully acknowledge the support provided by A.F.~Martín with \texttt{GridapP4est.jl} and the computer resources at MareNostrum 5
provided by the Barcelona Supercomputing Center through the EuroHPC Development Access Call EHPC-DEV-2026D03-167. E.N.~gratefully acknowledges support from the Ramón y Cajal programme funded by the Spanish Ministry of Science, Innovation and Universities (grant agreement No.~RYC2024-050687-I) and from the Åsgard Research Programme funded by the Research Council of Norway and the Department for scientific cooperation of the French Embassy in Norway.
A.~M.~thanks Padmini Rangamani for fruitful discussions on
the simulation of vesicle dynamics.

\section*{Declaration of generative AI use}

During this work the authors used Claude Code (Anthropic), an AI assistant. Starting from simulation code originally written by the authors, Claude Code was used to implement new functionality and to restructure the code, as well as to debug and build small diagnostic tests.
In preparing the manuscript, Claude was also used to draft and revise
parts of the introduction and conclusions, and to proofread the
language and the mathematical presentation throughout the paper. The
authors reviewed and revised all suggested changes.
The authors made all choices about the numerical method, its discretization and stabilization, the experiments, the parameters, and how results are interpreted.
Every reported result comes from simulations the authors ran and checked themselves. The authors take full responsibility for the code, the results, and the content of this publication.

\bibliographystyle{elsarticle-num}
\bibliography{bibliography}

\end{document}